\documentclass[11pt,a4paper,reqno]{amsart}

\usepackage[margin=2.7cm]{geometry}
\usepackage[T1]{fontenc}
\usepackage[utf8]{inputenc}
\usepackage{lmodern}
\usepackage{amsmath,amssymb,amsthm,enumitem}
\usepackage{booktabs}
\usepackage{xcolor}
\usepackage{etoolbox}
\usepackage[hypertexnames=false,colorlinks=true,linkcolor=blue,citecolor=blue,urlcolor=blue]{hyperref}
\usepackage{cleveref}

\theoremstyle{plain}
\newtheorem{thrm}{Theorem}[section]

\newtheorem{cor}[thrm]{Corollary}
\AtBeginEnvironment{cor}{\crefalias{thrm}{cor}}

\newtheorem{prop}[thrm]{Proposition}
\AtBeginEnvironment{prop}{\crefalias{thrm}{prop}}

\newtheorem{lem}[thrm]{Lemma}
\AtBeginEnvironment{lem}{\crefalias{thrm}{lem}}

\theoremstyle{definition}
\newtheorem{defn}[thrm]{Definition}
\AtBeginEnvironment{defn}{\crefalias{thrm}{defn}}

\newtheorem{rem}[thrm]{Remark}
\AtBeginEnvironment{rem}{\crefalias{thrm}{rem}}

\newtheorem{exm}[thrm]{Example}
\AtBeginEnvironment{exm}{\crefalias{thrm}{exm}}

\newtheorem{prob}[thrm]{Problem}
\AtBeginEnvironment{prob}{\crefalias{thrm}{prob}}

\crefrangeformat{equation}{#3(#1)#4--#5(#2)#6}

\crefname{thrm}{Theorem}{Theorems}
\crefname{lem}{Lemma}{Lemmas}
\crefname{cor}{Corollary}{Corollaries}
\crefname{prop}{Proposition}{Propositions}
\crefname{defn}{Definition}{Definitions}
\crefname{exm}{Example}{Examples}
\crefname{rem}{Remark}{Remarks}
\crefname{prob}{Problem}{Problems}
\crefname{section}{Section}{Sections}
\crefname{subsection}{Subsection}{Subsections}
\crefname{table}{Table}{Tables}
\crefname{equation}{\unskip}{\unskip}
\crefname{enumi}{\unskip}{\unskip}

\newcommand{\Z}{\mathbb{Z}}
\newcommand{\cM}{\mathcal{M}}
\newcommand{\cI}{\mathcal{I}}
\newcommand{\cT}{\mathcal{T}}
\newcommand{\g}{\mathfrak{g}}
\newcommand{\h}{\mathfrak{h}}
\newcommand{\s}{\mathfrak{s}}
\newcommand{\slt}{\mathfrak{sl}_2}
\newcommand{\id}{\mathrm{id}}
\newcommand{\vf}{\varphi}
\newcommand{\0}{\{0\}}
\newcommand{\ol}[1]{\overline{#1}}
\newcommand{\ot}{\otimes}

\DeclareMathOperator{\End}{End}
\DeclareMathOperator{\ad}{ad}
\DeclareMathOperator{\Hom}{Hom}
\DeclareMathOperator{\spn}{span}
\DeclareMathOperator{\diag}{diag}
\DeclareMathOperator{\cyc}{cyc}
\newcommand{\cycsum}{\sum_{\cyc}}

\title[Matching and totally compatible products on Lie algebras]{Matching, interchangeable and totally compatible products on Lie algebras}

\author{Mykola Khrypchenko}
\address{Departamento de Matem\'atica, Universidade Federal de Santa Catarina,  Campus Trindade, Florian\'opolis, SC, CEP: 88040--900, Brazil}
\email{nskhripchenko@gmail.com}

\subjclass[2020]{Primary 17B05, 17B20; secondary 17B65, 17B68, 17B40}
\keywords{Lie algebra, compatible products, matching products, interchangeable products, totally compatible products, centroid, Witt algebra}

\begin{document}

\begin{abstract}
	We propose two definitions of matching pairs of anti-commutative products depending on permutations of the two products, one based on the Jacobi identity and the other one on the Leibniz identity, which are Lie analogues of $\sigma$-matching associative products. We show that together they give rise to only two different notions: matching and total compatibility. We then study matching, interchangeable and totally compatible products on a Lie algebra $L$, treating separately the cases where $L$ is centerless and where $L$ is perfect. Whenever an inclusion between two of these classes is strict, we find the smallest dimension in which it is strict. We also show that all the matching products on a Lie algebra with trivial second scalar cohomology are Lie brackets determined by linear maps $[L,L]\to L$, and that in characteristic zero this remains true for perfect centerless Lie algebras of dimension at most $10$, while in dimension $11$ there is a matching product that is not determined by such a map. As a consequence, we describe all such products on finite-dimensional simple Lie algebras over an algebraically closed field of characteristic zero. We also give a complete description of matching, interchangeable and totally compatible products on the Witt algebra. Finally, for several classes of Lie algebras we classify the matching products up to isomorphism.
\end{abstract}

\maketitle

\tableofcontents

\section*{Introduction}

Two Lie brackets $[\cdot,\cdot]_1$ and $[\cdot,\cdot]_2$ on the same vector space $V$ are said to be \textit{compatible} if their sum (equivalently, any linear combination) is a Lie bracket. This is the same as to require that
\begin{align}\label{compatible}
	&[a,[b,c]_1]_2+[b,[c,a]_1]_2+[c,[a,b]_1]_2\notag\\
	&\quad+[a,[b,c]_2]_1+[b,[c,a]_2]_1+[c,[a,b]_2]_1=0
\end{align}
for all $a,b,c\in V$. Compatible Lie brackets originate from the theory of integrable systems~\cite{Magri78} and have been studied, for instance, in~\cite{Golubchik-Sokolov02,Golubchik-Sokolov05,Bolsinov91,Ladra-Cunha-Lopes24}.

As in the associative case~\cite{Odesskii-Sokolov06}, it is difficult to describe all the Lie brackets compatible with a given one, so it is reasonable to consider stronger conditions, under which \cref{compatible} splits into shorter identities. For two associative products this leads to the notions of $\sigma$-matching, interchangeable and totally compatible products~\cite{zgg23,zbg12,zbg13,Strohmayer08}. The corresponding structures on several classes of associative algebras were described in~\cite{Khr2024,Khr2024b,Khr2025}. The aim of this paper is to study their Lie analogues.

In \cref{sec-defs} we give two definitions of $\sigma$-matching anti-commutative products. The first one splits \cref{compatible} into two cyclic identities and depends on two permutations $\sigma,\tau\in S_2$. The second one uses the Jacobi identity in the Leibniz form, where a direct analogy with the associative law is available, and depends on one permutation. Although formally there are six notions, we show in \cref{two-notions} and \cref{relation} that only two of them are different: $(\id,\id)$-matching, which we simply call matching, and total compatibility.

In \cref{sec-general} we compare the classes $\cM(L)$, $\cI(L)$ and $\cT(L)$ of matching, interchangeable and totally compatible products on an arbitrary Lie algebra $L$. We always have $\cT(L)=\cM(L)\cap\cI(L)$. We prove in \cref{int-is-tot} that $\cI(L)=\cT(L)$, whenever $L$ is centerless or $\dim(L/(L^2+Z(L)))\le 2$. This makes it possible to find the smallest dimension in which an interchangeable product is not totally compatible: it is $5$ for products and $6$ for structures (see \cref{min-int-product,min-int-structure} and \cref{ex-h5,ex-6}).

We also prove in \cref{matching-H2} that, if $H^2(L,K)=\0$, then all the matching products on $L$ are of the form $a*b=N([a,b])$ for a linear map $N:L^2\to L$ and are automatically Lie brackets.

In \cref{sec-centerless} we describe $\cI(L)=\cT(L)$ for a centerless Lie algebra $L$ in terms of $L$-module homomorphisms $L^2\to L$, and in \cref{sec-perfect} for a perfect Lie algebra $L$ in terms of the centroid of $L/Z(L)$. In both cases we compare the result with the class of products determined by elements of the centroid of $L$. If $L$ is perfect and centerless, then all these classes coincide. As to matching products, we show that on a centerless Lie algebra they need not be Lie brackets (see \cref{min-non-Lie}), compare the matching products on a perfect Lie algebra $L$ with those on $L/Z(L)$ (see \cref{matching-mod-center}), and describe them on direct sums of perfect centerless Lie algebras (see \cref{matching-direct-sum}) and on semidirect products of a semisimple Lie algebra and a module without non-zero invariants (see \cref{matching-semidirect}). On perfect Lie algebras in characteristic zero all the matching products are Lie brackets in dimension at most $7$, but not in dimension $8$ (see \cref{min-non-Lie-perfect}). On perfect centerless Lie algebras in characteristic zero all the matching products are of the form $a*b=N([a,b])$ in dimension at most $10$, but not in dimension $11$ (see \cref{min-perfect-centerless}).

In \cref{sec-simple} we deal with finite-dimensional simple Lie algebras. For them $\cI(L)=\cT(L)$ consists of the multiples of the Lie bracket, provided that the field is algebraically closed. Our main result here is \cref{simple-matching}, which says that in characteristic zero the same holds for $\cM(L)$ unless $L\cong\slt$, in which case $\dim(\cM(L))=6$.

In \cref{sec-witt} we consider the Witt algebra, which is infinite-dimensional, perfect and centerless. We prove in \cref{witt-main} that the matching products on it are exactly the products $(a,b)\mapsto h\cdot[a,b]$, where $h$ is a Laurent polynomial acting on the Witt algebra in the natural way, while the interchangeable products are only the multiples of the Lie bracket. Block Lie algebras will be treated in a separate paper.

In \cref{sec-iso} we classify the matching products up to isomorphism, i.e. up to an automorphism of the Lie algebra that respects the second product. We do this for the non-abelian $2$-dimensional Lie algebra (see \cref{iso-dim-2}), for $\slt$, where the isomorphism classes correspond to the Jordan normal forms of $3\times 3$ matrices (see \cref{iso-sl2}), for the Lie algebra $K^3$ with the cross product (see \cref{iso-cross}), for semisimple Lie algebras (see \cref{iso-semisimple}), for the Witt algebra (see \cref{iso-witt}) and for the semidirect product of $\slt$ and its natural module, where the classification reduces to that of binary cubic forms (see \cref{iso-sl2-V}).

The smallest dimensions in which the inclusions between the classes above are strict are collected in \cref{table}.

\begin{table}[ht]
	\centering\small
	\begin{tabular}{@{}llcl@{}}
		\toprule
		class of $L$ & property that fails & dim & reference\\
		\midrule
		all & compatible $\Rightarrow$ matching & $3$ & \cref{min-compatible}\\
		all, centerless & matching $\Rightarrow$ interchangeable & $2$ & \cref{min-matching}\\
		all, centerless & matching $\Rightarrow$ Lie bracket & $3$ & \cref{min-non-Lie}\\
		perfect ($\operatorname{char}K=0$) & matching $\Rightarrow$ Lie bracket & $8$ & \cref{min-non-Lie-perfect}\\
		perfect centerless ($\operatorname{char}K=0$) & matching $\Rightarrow$ $a*b=N([a,b])$ & $11$ & \cref{min-perfect-centerless}\\
		perfect & matching $\Rightarrow$ interchangeable & $3$ & \cref{rem-dim-3}\\
		simple (\cref{sec-simple}) & matching $\Rightarrow$ interchangeable & $3$ & \cref{simple-converse}\\
		all & interchangeable $\Rightarrow$ matching (products) & $5$ & \cref{ex-h5}\\
		all & interchangeable $\Rightarrow$ matching (structures) & $6$ & \cref{ex-6}\\
		centerless & totally compatible $\Rightarrow$ determined by $\Gamma(L)$ & $3$ & \cref{min-centroid-centerless}\\
		perfect ($\operatorname{char}K=0$) & totally compatible $\Rightarrow$ determined by $\Gamma(L)$ & $11$ & \cref{min-centroid-perfect}\\
		\bottomrule
	\end{tabular}
	\caption{The smallest dimensions of $L$ in which the converse inclusions fail.}\label{table}
\end{table}

\section{Definitions and preliminaries}\label{sec-defs}

Throughout the paper $K$ will be an arbitrary field, unless otherwise stated. All the algebras and vector spaces will be over $K$ and all the products will be $K$-bilinear. A product $*$ on a vector space $V$ is \textit{anti-commutative} if $a*a=0$ for all $a\in V$. This implies $a*b=-b*a$ for all $a,b\in V$. We write $\cycsum f(a,b,c)$ for $f(a,b,c)+f(b,c,a)+f(c,a,b)$.

Let $(L,[\cdot,\cdot])$ be a Lie algebra. Given subspaces $B,C\subseteq L$, we denote $[B,C]=\spn_K\{[b,c]:b\in B,c\in C\}$, and we write $L^2$ for $[L,L]$. The center of $L$ is denoted by $Z(L)$. The Lie algebra $L$ is \textit{centerless} if $Z(L)=\0$, and \textit{perfect} if $L=L^2$. The \textit{centroid} $\Gamma(L)$ of $L$ is the space of linear maps $\vf:L\to L$ such that
\begin{align*}
	\vf([a,b])=[\vf(a),b]=[a,\vf(b)]
\end{align*}
for all $a,b\in L$.

\subsection{Matching compatibilities: the Jacobi form}

Let $[\cdot,\cdot]_1$ and $[\cdot,\cdot]_2$ be two anti-commutative products on the same vector space $V$. In each of the two lines of \cref{compatible} the inner and the outer products are fixed. We may permute them in some of the terms and require that each of the resulting two sums be zero.

\begin{defn}\label{def-jacobi}
	Let $\sigma,\tau\in S_2=\{\id,(12)\}$. We say that $[\cdot,\cdot]_1$ and $[\cdot,\cdot]_2$ are
	\begin{enumerate}
		\item\label{def-st} \textit{$(\sigma,\tau)$-matching}, if
		\begin{align}
			[a,[b,c]_1]_2+[b,[c,a]_{\sigma(1)}]_{\sigma(2)}+[c,[a,b]_{\tau(1)}]_{\tau(2)}&=0,\label{st-1}\\
			[a,[b,c]_2]_1+[b,[c,a]_{\sigma(2)}]_{\sigma(1)}+[c,[a,b]_{\tau(2)}]_{\tau(1)}&=0;\label{st-2}
		\end{align}
		\item\label{def-int} \textit{interchangeable}, if
		\begin{align}\label{int}
			[a,[b,c]_1]_2=[a,[b,c]_2]_1;
		\end{align}
		\item\label{def-tot} \textit{totally compatible}, if they are interchangeable and
		\begin{align}\label{split-jacobi}
			[a,[b,c]_1]_2+[b,[c,a]_1]_2+[c,[a,b]_1]_2=0,
		\end{align}
	\end{enumerate}
	for all $a,b,c\in V$.
\end{defn}

\begin{rem}\label{st-implies-compatible}
	The sum of \cref{st-1} and \cref{st-2} is \cref{compatible}. Hence, $(\sigma,\tau)$-matching products satisfy \cref{compatible} for all $\sigma,\tau\in S_2$. In particular, $(\sigma,\tau)$-matching Lie brackets are compatible.
\end{rem}

\begin{rem}\label{known-notions}
	Totally compatible Lie brackets are exactly the totally compatible Lie dialgebras of~\cite[Definition~5.3]{zbg13}. Furthermore, a matching Lie algebra in the sense of~\cite[Definition~4.8]{zgg20} with two brackets is a pair of $((12),(12))$-matching Lie brackets. Finally, two Lie brackets over a field of characteristic $0$ are $(\id,\id)$-matching if and only if they define an algebra over the leveled matching operad of the Lie operad with two parameters, see~\cite[Definition~2.20 and the proof of Proposition~3.7]{zgg23}.
\end{rem}

For any $a,b,c\in V$ denote
\begin{align*}
	A(a,b,c)=[a,[b,c]_1]_2\text{ and }B(a,b,c)=[a,[b,c]_2]_1.
\end{align*}
Write $A_0=A(a,b,c)$, $A_1=A(b,c,a)$, $A_2=A(c,a,b)$ and similarly for $B$, where the indices are taken modulo $3$. Moreover, let $S_A=A_0+A_1+A_2$ and $S_B=B_0+B_1+B_2$. Observe that $S_A$ and $S_B$ are invariant under the cyclic permutations of $a,b,c$.

\begin{thrm}\label{two-notions}
	Let $[\cdot,\cdot]_1$ and $[\cdot,\cdot]_2$ be anti-commutative products on $V$ and $(\sigma,\tau)\ne(\id,\id)$. Then $[\cdot,\cdot]_1$ and $[\cdot,\cdot]_2$ are $(\sigma,\tau)$-matching if and only if they are totally compatible.
\end{thrm}

\begin{proof}
	\textit{The ``if'' part.} If $[\cdot,\cdot]_1$ and $[\cdot,\cdot]_2$ are totally compatible, then $A_i=B_i$ for all $i$ and $S_A=S_B=0$. Hence, the left-hand sides of \cref{st-1} and \cref{st-2} are equal to $S_A=0$.

	\textit{The ``only if'' part.} We first show that
	\begin{align}\label{A-B}
		B_i-A_i=-S_A\text{ and }A_i-B_i=-S_B
	\end{align}
	for all $i\in\{0,1,2\}$.

	\textit{Case 1:} $\sigma=\id$ and $\tau=(12)$. Then \cref{st-1} is $A_0+A_1+B_2=0$, i.e. $B_2-A_2=-S_A$. Permuting $a,b,c$ cyclically, we get the first equality of \cref{A-B}. Similarly, \cref{st-2} is $B_0+B_1+A_2=0$, which gives the second equality of \cref{A-B}.

	\textit{Case 2:} $\sigma=(12)$ and $\tau=\id$. Then \cref{st-1} is $A_0+B_1+A_2=0$ and \cref{st-2} is $B_0+A_1+B_2=0$, so this case is similar to Case 1.

	\textit{Case 3:} $\sigma=\tau=(12)$. Then \cref{st-1} is $A_0+B_1+B_2=0$, i.e. $A_0-B_0=-S_B$, and \cref{st-2} is $B_0+A_1+A_2=0$, i.e. $B_0-A_0=-S_A$. So, \cref{A-B} again follows.

	Now, by \cref{A-B} we have $S_B=-S_A$. On the other hand, taking the sum of $B_i-A_i=-S_A$ over all $i\in\{0,1,2\}$, we obtain $S_B-S_A=-3S_A$, whence $S_B=-2S_A$. Consequently, $S_A=0$, and thus $A_i=B_i$ for all $i$ by \cref{A-B}. This means that $[\cdot,\cdot]_1$ and $[\cdot,\cdot]_2$ are totally compatible.
\end{proof}

\begin{cor}\label{tot-iff-all}
	For two anti-commutative products $[\cdot,\cdot]_1$ and $[\cdot,\cdot]_2$ on $V$ the following are equivalent:
	\begin{enumerate}
		\item\label{tot-item} $[\cdot,\cdot]_1$ and $[\cdot,\cdot]_2$ are totally compatible;
		\item\label{all-st-item} $[\cdot,\cdot]_1$ and $[\cdot,\cdot]_2$ are $(\sigma,\tau)$-matching for all $\sigma,\tau\in S_2$;
		\item\label{int-st-item} $[\cdot,\cdot]_1$ and $[\cdot,\cdot]_2$ are interchangeable and $(\sigma,\tau)$-matching for some $\sigma,\tau\in S_2$.
	\end{enumerate}
\end{cor}

\begin{proof}
	The implication ``\labelcref{tot-item}$\Rightarrow$\labelcref{all-st-item}'' is explained in the ``if'' part of the proof of \cref{two-notions}, which works for $(\sigma,\tau)=(\id,\id)$ as well. If \cref{all-st-item} holds, then \cref{tot-item} holds by \cref{two-notions}, whence \cref{int-st-item}. Finally, let \cref{int-st-item} hold. If $(\sigma,\tau)\ne(\id,\id)$, then we have \cref{tot-item} by \cref{two-notions}. Otherwise, \cref{split-jacobi} coincides with \cref{st-1}, and we again have \cref{tot-item}.
\end{proof}

\subsection{Matching compatibilities: the Leibniz form}

Recall from~\cite{Khr2024,Khr2025} that two products $\cdot_1$ and $\cdot_2$ on $V$ are \textit{$\sigma$-matching} (in the associative sense), where $\sigma\in S_2$, if
\begin{align*}
	(a\cdot_1 b)\cdot_2 c=a\cdot_{\sigma(1)}(b\cdot_{\sigma(2)}c)\text{ and }(a\cdot_2 b)\cdot_1 c=a\cdot_{\sigma(2)}(b\cdot_{\sigma(1)}c)
\end{align*}
for all $a,b,c\in V$. The Lie counterpart of the associative law $a\cdot(b\cdot c)=(a\cdot b)\cdot c$ is the Leibniz form
\begin{align}\label{leibniz}
	[a,[b,c]]=[[a,b],c]+[b,[a,c]]
\end{align}
of the Jacobi identity. This suggests the following.

\begin{defn}\label{def-leibniz}
	Let $\sigma\in S_2$. We say that $[\cdot,\cdot]_1$ and $[\cdot,\cdot]_2$ are \textit{$\sigma$-matching}, if
	\begin{align}
		[a,[b,c]_{\sigma(2)}]_{\sigma(1)}&=[[a,b]_1,c]_2+[b,[a,c]_1]_2,\label{s-1}\\
		[a,[b,c]_{\sigma(1)}]_{\sigma(2)}&=[[a,b]_2,c]_1+[b,[a,c]_2]_1\label{s-2}
	\end{align}
	for all $a,b,c\in V$.
\end{defn}

\begin{rem}
	The products $[\cdot,\cdot]_1$ and $[\cdot,\cdot]_2$ are $\id$-matching if and only if for any $a\in V$ the left multiplication by $a$ with respect to each of the two products is a derivation of the other product.
\end{rem}

The two definitions are related as follows.

\begin{prop}\label{relation}
	Let $[\cdot,\cdot]_1$ and $[\cdot,\cdot]_2$ be anti-commutative products on $V$. Then they are
	\begin{enumerate}
		\item\label{rel-12} $(12)$-matching if and only if they are $(\id,\id)$-matching;
		\item\label{rel-id} $\id$-matching if and only if they are $((12),(12))$-matching.
	\end{enumerate}
	Consequently, $[\cdot,\cdot]_1$ and $[\cdot,\cdot]_2$ are $\id$-matching if and only if they are totally compatible.
\end{prop}

\begin{proof}
	By anti-commutativity we have
	\begin{align*}
		[[a,b]_1,c]_2+[b,[a,c]_1]_2=-[c,[a,b]_1]_2-[b,[c,a]_1]_2=-A_2-A_1
	\end{align*}
	and similarly $[[a,b]_2,c]_1+[b,[a,c]_2]_1=-B_2-B_1$. If $\sigma=(12)$, then the left-hand sides of \cref{s-1} and \cref{s-2} are $A_0$ and $B_0$, respectively. So, \cref{s-1} and \cref{s-2} are equivalent to $S_A=0$ and $S_B=0$, which are exactly \cref{st-1} and \cref{st-2} with $\sigma=\tau=\id$, respectively. If $\sigma=\id$, then the left-hand sides of \cref{s-1} and \cref{s-2} are $B_0$ and $A_0$, respectively. So, \cref{s-1} and \cref{s-2} are equivalent to $B_0+A_1+A_2=0$ and $A_0+B_1+B_2=0$, which are exactly \cref{st-2} and \cref{st-1} with $\sigma=\tau=(12)$. The last statement follows from \cref{two-notions}.
\end{proof}

\begin{rem}
	Thus, $\id$-matching and totally compatible anti-commutative products are the same. In the associative case this is not true, even for the products on a unital algebra (see~\cite{Khr2024}).
\end{rem}

In view of \cref{two-notions} and \cref{relation}, it remains to consider only three classes of pairs of products: $(\id,\id)$-matching, interchangeable and totally compatible ones. From now on we say \textit{matching} instead of $(\id,\id)$-matching. Observe that this differs from the terminology of~\cite{zgg20}, whose matching Lie algebras with two brackets are totally compatible in our sense (see \cref{known-notions,two-notions}), but agrees with that of~\cite{zgg23}, if one considers the leveled matching compatibility.

\subsection{Products and structures on a Lie algebra}

From now on, $[\cdot,\cdot]_1$ will be the Lie bracket $[\cdot,\cdot]$ of a Lie algebra $L$ and $[\cdot,\cdot]_2$ will be an anti-commutative product $*$ on $L$.

\begin{defn}
	Let $(L,[\cdot,\cdot])$ be a Lie algebra. An anti-commutative product $*$ on $L$ is called a \textit{matching} (resp. \textit{interchangeable} or \textit{totally compatible}) \textit{product} on $L$, if $[\cdot,\cdot]$ and $*$ are matching (resp. interchangeable or totally compatible). If, moreover, $*$ is a Lie bracket, then it is called a \textit{matching} (resp. \textit{interchangeable} or \textit{totally compatible}) \textit{structure} on $L$.
\end{defn}

We denote by $\cM(L)$, $\cI(L)$ and $\cT(L)$ the sets of matching, interchangeable and totally compatible products on $L$, respectively. These are vector spaces, since the corresponding identities are linear in $*$. By \cref{int}, $*\in\cI(L)$ if and only if
\begin{align}\label{I'}
	a*[b,c]=[a,b*c]
\end{align}
for all $a,b,c\in L$. By anti-commutativity this is equivalent to
\begin{align}\label{I}
	[a,b]*c=[a*b,c]
\end{align}
for all $a,b,c\in L$. Again by anti-commutativity, $*\in\cM(L)$ if and only if
\begin{align}
	[a,b]*c+[b,c]*a+[c,a]*b&=0,\label{M1}\\
	[a*b,c]+[b*c,a]+[c*a,b]&=0\label{M2}
\end{align}
for all $a,b,c\in L$. Finally, $*\in\cT(L)$ if and only if \cref{I} and \cref{M1} hold. By \cref{tot-iff-all} we have
\begin{align}\label{T=M-cap-I}
	\cT(L)=\cM(L)\cap\cI(L).
\end{align}
Clearly, the Lie bracket $[\cdot,\cdot]$ belongs to $\cT(L)$. Hence, so do all its scalar multiples.

\begin{rem}\label{derivation}
	If $*\in\cT(L)$, then $[\cdot,\cdot]$ and $*$ are $\id$-matching by \cref{relation}, so that
	\begin{align}
		[a,b*c]&=[a,b]*c+b*[a,c],\label{D1}\\
		a*[b,c]&=[a*b,c]+[b,a*c]\label{D2}
	\end{align}
	for all $a,b,c\in L$.
\end{rem}

\section{Products on an arbitrary Lie algebra}\label{sec-general}

\subsection{Products determined by the centroid and center-valued products}

The following two classes of products are the Lie analogues of those from~\cite{Khr2024,Khr2025}.

\begin{defn}
	Let $L$ be a Lie algebra.
	\begin{enumerate}
		\item\label{def-determined} Given $\vf\in\Gamma(L)$, the product $*_\vf$ on $L$, such that $a*_\vf b=\vf([a,b])$ for all $a,b\in L$, is said to be \textit{determined} by $\vf$.
		\item\label{def-center-valued} An anti-commutative product $\bullet$ on $L$ is said to be \textit{center-valued}, if $L\bullet L\subseteq Z(L)$ and $L^2\bullet L=\0$.
		\item\label{def-proper} A totally compatible product on $L$ is said to be \textit{proper}, if it is of the form $*_\vf+\bullet$, where $\vf\in\Gamma(L)$ and $\bullet$ is center-valued.
	\end{enumerate}
\end{defn}

\begin{lem}\label{hom-product}
	Let $P:L^2\to L$ be a linear map such that
	\begin{align}\label{hom}
		P([a,b])=[P(a),b]
	\end{align}
	for all $a\in L^2$ and $b\in L$. Then the product $*$ given by
	\begin{align}\label{star-P}
		a*b=P([a,b])
	\end{align}
	for all $a,b\in L$, is a totally compatible structure on $L$.
\end{lem}

\begin{proof}
	Obviously, $*$ is bilinear and anti-commutative. For all $a,b,c\in L$ we have $[a,b]*c=P([[a,b],c])=[P([a,b]),c]=[a*b,c]$, so \cref{I} holds. Moreover,
	\begin{align*}
		\cycsum[a,b]*c=P\left(\cycsum[[a,b],c]\right)=0,
	\end{align*}
	which is \cref{M1}. Thus, $*\in\cT(L)$. Now, for all $a,b,c\in L$ we have $[[a,b],c]\in L^2$ and $P([[a,b],c])=[P([a,b]),c]\in L^2$, so that
	\begin{align*}
		(a*b)*c=P([P([a,b]),c])=P(P([[a,b],c])),
	\end{align*}
	and hence $*$ satisfies the Jacobi identity.
\end{proof}

Observe that $L^2$ and $L$ are $L$-modules via the adjoint action. A linear map $P:L^2\to L$ is a homomorphism of $L$-modules if and only if it satisfies \cref{hom}. The space of all such homomorphisms will be denoted by $\Hom_L(L^2,L)$.

\begin{cor}\label{proper-are-tot}
	Let $\vf\in\Gamma(L)$. Then $*_\vf$ is a totally compatible structure on $L$.
\end{cor}

\begin{rem}\label{center-valued-are-tot}
	Any center-valued product $\bullet$ belongs to $\cT(L)$, since all the terms of \cref{I} and \cref{M1} with $*=\bullet$ are zero.
\end{rem}

\subsection{Compatible and matching products}

As we know from \cref{st-implies-compatible}, any matching structure on $L$ is compatible with the Lie bracket of $L$. The converse is not true in general. To find the smallest counterexample, we will use the following fact.

\begin{rem}\label{alternating}
	Let $*$ be an anti-commutative product on $L$. Then the left-hand sides of \cref{M1} and \cref{M2} are alternating trilinear maps of $(a,b,c)\in L^3$. Indeed, if $a=b$, then they are $[a,c]*a+[c,a]*a=0$ and $[a*c,a]+[c*a,a]=0$, respectively, and the other cases follow because both of the expressions are invariant under the cyclic permutations of $a,b,c$. In particular, they are zero, if $\dim(L)\le 2$.
\end{rem}

\begin{prop}\label{min-compatible}
	If $\dim(L)\le 2$, then any anti-commutative product on $L$ is matching. On the other hand, there exist a $3$-dimensional Lie algebra $L$ and a Lie bracket on $L$ which is compatible with $[\cdot,\cdot]$, but is not a matching structure on $L$.
\end{prop}

\begin{proof}
	The first statement follows from \cref{alternating}. For the second one, let $L$ be the Lie algebra with a basis $\{e_1,e_2,e_3\}$, whose only non-zero product of basis elements is $[e_1,e_2]=e_2$ (up to anti-commutativity). Consider the multiplication $*$ on $L$ whose only non-zero product of basis elements is $e_2*e_3=e_2$ (up to anti-commutativity). Clearly, $*$ is a Lie bracket. For $(a,b,c)=(e_1,e_2,e_3)$ the left-hand side of \cref{M1} is
	\begin{align*}
		[e_1,e_2]*e_3+[e_2,e_3]*e_1+[e_3,e_1]*e_2=e_2*e_3=e_2,
	\end{align*}
	and the left-hand side of \cref{M2} is
	\begin{align*}
		[e_1*e_2,e_3]+[e_2*e_3,e_1]+[e_3*e_1,e_2]=[e_2,e_1]=-e_2.
	\end{align*}
	Hence, \cref{compatible} holds, while \cref{M1} does not.
\end{proof}

\subsection{Matching products need not be interchangeable}

\begin{prop}\label{min-matching}
	If $\dim(L)\le 1$, then $\cM(L)=\cI(L)=\cT(L)=\0$. If $L$ is a non-abelian $2$-dimensional Lie algebra, then $\cI(L)=\cT(L)=K[\cdot,\cdot]$, while $\dim(\cM(L))=2$. Moreover, in the latter case there exists a matching structure on $L$ that is not interchangeable.
\end{prop}

\begin{proof}
	The case $\dim(L)\le 1$ is trivial. Let $L$ be non-abelian of dimension $2$. Then $L$ has a basis $\{e_1,e_2\}$ with $[e_1,e_2]=e_2$. By \cref{min-compatible} any anti-commutative product on $L$ is matching, so $\dim(\cM(L))=2$ and $\cI(L)=\cT(L)$ by \cref{T=M-cap-I}. Let $*\in\cI(L)$ and write $e_1*e_2=\alpha e_1+\beta e_2$, where $\alpha,\beta\in K$. Then taking $a=e_1$ and $b=c=e_2$ in \cref{I}, we obtain
	\begin{align*}
		0=e_2*e_2=[e_1,e_2]*e_2=[e_1*e_2,e_2]=[\alpha e_1+\beta e_2,e_2]=\alpha e_2,
	\end{align*}
	whence $\alpha=0$, i.e. $*=\beta[\cdot,\cdot]$. In particular, the product $*$ such that $e_1*e_2=e_1$ is a matching structure on $L$, which is not interchangeable.
\end{proof}

\subsection{Matching products and \texorpdfstring{$2$}{2}-cocycles}

By a \textit{$2$-cocycle} of a Lie algebra $L$ we mean an alternating bilinear form $\omega$ on $L$ such that $\cycsum\omega([a,b],c)=0$ for all $a,b,c\in L$. For any $\xi\in L^*$ the form $(a,b)\mapsto\xi([a,b])$ is a $2$-cocycle of $L$. The $2$-cocycles of this form are called \textit{$2$-coboundaries}. As usual, $H^2(L,K)$ is the quotient of the space of $2$-cocycles by the space of $2$-coboundaries.

\begin{rem}\label{M1-cocycle}
	An anti-commutative product $*$ on $L$ satisfies \cref{M1} if and only if for any $\xi\in L^*$ the form $(a,b)\mapsto\xi(a*b)$ is a $2$-cocycle of $L$. In other words, \cref{M1} means that $*$ is a $2$-cocycle of $L$ with values in $L$ regarded as a trivial $L$-module. On the other hand, $*$ is a $2$-cocycle of $L$ with values in the adjoint module if and only if
	\begin{align*}
		\cycsum[a,b]*c+\cycsum[a*b,c]=0
	\end{align*}
	for all $a,b,c\in L$, which is the sum of \cref{M1} and \cref{M2}. Therefore,
	\begin{align*}
		\cM(L)=Z^2(L,L_{\mathrm{triv}})\cap Z^2(L,L_{\ad}),
	\end{align*}
	where $L_{\mathrm{triv}}$ and $L_{\ad}$ are the trivial and the adjoint $L$-modules on the space $L$.
\end{rem}

\begin{lem}\label{N-product-lemma}
	Let $N:L^2\to L$ be a linear map. Then the product $*$ given by $a*b=N([a,b])$ for all $a,b\in L$ is matching if and only if
	\begin{align}\label{N-condition}
		[a,N([b,c])]+[b,N([c,a])]+[c,N([a,b])]=0
	\end{align}
	for all $a,b,c\in L$. In this case $*$ is a Lie bracket. Moreover, $*$ is interchangeable if and only if $N\in\Hom_L(L^2,L)$.
\end{lem}
\begin{proof}
	Equality \cref{M1} follows from the Jacobi identity, and \cref{M2} is equivalent to \cref{N-condition}. All the terms of \cref{N-condition} belong to $L^2$, so applying $N$, we obtain the Jacobi identity for $*$. Finally, \cref{I} means that $N([[a,b],c])=[N([a,b]),c]$ for all $a,b,c\in L$, i.e. that $N$ is a homomorphism of $L$-modules.
\end{proof}

\begin{thrm}\label{matching-H2}
	Let $L$ be a Lie algebra with $H^2(L,K)=\0$. Then the matching products on $L$ are exactly the products $a*b=N([a,b])$, where $N:L^2\to L$ is a linear map satisfying \cref{N-condition}. In particular, all the matching products on $L$ are Lie brackets.
\end{thrm}
\begin{proof}
	In view of \cref{N-product-lemma} we only need to prove that any $*\in\cM(L)$ is of the desired form. Let $\xi\in L^*$. By \cref{M1-cocycle} the form $(a,b)\mapsto\xi(a*b)$ is a $2$-cocycle of $L$. Since $H^2(L,K)=\0$, there is $\eta\in L^*$ such that $\xi(a*b)=\eta([a,b])$ for all $a,b\in L$. Hence, if $\sum_i[a_i,b_i]=0$ for some $a_i,b_i\in L$, then $\xi(\sum_i a_i*b_i)=0$. Since $\xi$ is arbitrary, $\sum_i a_i*b_i=0$. Thus, the linear map $N:L^2\to L$, such that $N(\sum_i[a_i,b_i])=\sum_i a_i*b_i$, is well defined.
\end{proof}

\begin{rem}\label{rem-Hom-Lie}
	Condition \cref{N-condition} has already appeared in the literature in a different context. Namely, extend $N$ to a linear map $L\to L$ in an arbitrary way. Since \cref{N-condition} involves only the values of $N$ on $L^2$, it means exactly that $(L,[\cdot,\cdot],N)$ is a Hom-Lie algebra of type II in the sense of~\cite[Definition~2.4]{Fregier-Gohr10}. This is different from the usual definition of a Hom-Lie algebra, in which $\cycsum[N(a),[b,c]]=0$.
\end{rem}

The next lemma will be used for centerless and perfect Lie algebras.

\begin{lem}\label{annihilators}
	Let $*\in\cM(L)$ and $z\in L$.
	\begin{enumerate}
		\item\label{z-central} If $[z,L]=\0$, then $z*L^2=\0$.
		\item\label{z-ann} If $z*L=\0$, then $[z,L*L]=\0$.
	\end{enumerate}
\end{lem}
\begin{proof}
	Take $c=z$ in \cref{M1} and \cref{M2}, respectively.
\end{proof}

\subsection{Interchangeable products need not be totally compatible}

Given $*\in\cI(L)$ and $a,b,c\in L$, denote
\begin{align}\label{s}
	s(a,b,c)=[a,b]*c+[b,c]*a+[c,a]*b.
\end{align}
By \cref{I} we also have
\begin{align}\label{s'}
	s(a,b,c)=[a*b,c]+[b*c,a]+[c*a,b].
\end{align}
Thus, $*$ is totally compatible if and only if $s=0$.

\begin{lem}\label{s-properties}
	Let $*\in\cI(L)$. Then $s$ is an alternating trilinear map such that
	\begin{enumerate}
		\item\label{s-in-center} $s(a,b,c)\in L^2\cap Z(L)$ for all $a,b,c\in L$;
		\item\label{s-zero} $s(a,b,c)=0$, whenever $a\in L^2+Z(L)$.
	\end{enumerate}
	If, moreover, $*$ is a Lie bracket, then $s(a,b,c)*d=0$ for all $a,b,c,d\in L$.
\end{lem}

\begin{proof}
	The map $s$ is alternating by \cref{alternating}, and $s(a,b,c)\in L^2$ by \cref{s'}.

	Let $a,b,c,d\in L$. Then using \cref{I} with $[a,b]$ and $c$ in place of $a$ and $b$, we obtain
	\begin{align*}
		[s(a,b,c),d]=\cycsum[[a,b]*c,d]=\left(\cycsum[[a,b],c]\right)*d=0
	\end{align*}
	by the Jacobi identity. Hence, $s(a,b,c)\in Z(L)$, which completes the proof of \cref{s-in-center}.

	Let us now prove \cref{s-zero}. If $a\in Z(L)$, then $s(a,b,c)=[b,c]*a=[b*c,a]=0$. By linearity it remains to consider $a=[x,y]$, where $x,y\in L$. Denote $m=x*y$. Applying \cref{I} and \cref{I'}, we have
	\begin{align*}
		[a,b]*c&=[a*b,c]=[[x,y]*b,c]=[[m,b],c],\\
		[b,c]*a&=[b,c]*[x,y]=[[b,c],m],\\
		[c,a]*b&=[c*a,b]=[c*[x,y],b]=[[c,m],b].
	\end{align*}
	The sum of the right-hand sides is zero by the Jacobi identity, so $s(a,b,c)=0$.

	Finally, assume that $*$ is a Lie bracket. Then by \cref{s'} and \cref{I} we have
	\begin{align*}
		s(a,b,c)*d=\cycsum[a*b,c]*d=\left[\cycsum(a*b)*c,d\right]=0,
	\end{align*}
	as needed.
\end{proof}

\begin{thrm}\label{int-is-tot}
	Let $L$ be a Lie algebra such that at least one of the following two conditions holds:
	\begin{enumerate}
		\item\label{cond-center} $L^2\cap Z(L)=\0$;
		\item\label{cond-dim} $\dim(L/(L^2+Z(L)))\le 2$.
	\end{enumerate}
	Then $\cI(L)=\cT(L)$. In particular, $\cI(L)=\cT(L)\subseteq\cM(L)$, if $L$ is centerless or perfect.
\end{thrm}

\begin{proof}
	Let $*\in\cI(L)$. If \cref{cond-center} holds, then $s=0$ by \cref{s-properties}\cref{s-in-center}. By \cref{s-properties}\cref{s-zero} the map $s$ induces an alternating trilinear map on $L/(L^2+Z(L))$. If \cref{cond-dim} holds, then this map is zero. Thus, in both of the cases $*\in\cT(L)$. The last statement is due to \cref{T=M-cap-I}.
\end{proof}

We are going to show that \cref{int-is-tot} does not hold for all Lie algebras.

\begin{prop}\label{min-int-product}
	If $\dim(L)\le 4$, then $\cI(L)=\cT(L)$.
\end{prop}

\begin{proof}
	Assume that $\cI(L)\ne\cT(L)$. By \cref{int-is-tot} we have $L^2\cap Z(L)\ne\0$ and $\dim(L/(L^2+Z(L)))\ge 3$. Therefore, $\dim(L)=4$ and $L^2=Z(L)$ is $1$-dimensional. Then $[\cdot,\cdot]$ induces a non-degenerate alternating bilinear form on the $3$-dimensional space $L/Z(L)$, which is impossible.
\end{proof}

The following example shows that the bound in \cref{min-int-product} is sharp.

\begin{exm}\label{ex-h5}
	Let $L$ be the $5$-dimensional Heisenberg algebra, i.e. the Lie algebra with a basis $\{e_1,\dots,e_5\}$ and the non-zero products $[e_1,e_2]=[e_3,e_4]=e_5$ of basis elements (up to anti-commutativity). Consider the anti-commutative multiplication $*$ on $L$, whose non-zero products of basis elements are (up to anti-commutativity)
	\begin{align}\label{h5-product}
		e_1*e_2=e_3*e_4=e_1,\ e_5*e_2=e_5.
	\end{align}
	Then $*\in\cI(L)\setminus\cT(L)$.

	Indeed, let us verify \cref{I} for basis elements. If $(a,b)\in\{(e_1,e_2),(e_3,e_4)\}$, then $[a,b]*c=e_5*c$ and $[a*b,c]=[e_1,c]$. Both of them are $e_5$, if $c=e_2$, and $0$, if $c$ is any other basis element. For the remaining pairs of basis elements (up to the order) we have $[a,b]=0$ and $a*b\in\{0,\pm e_5\}\subseteq Z(L)$, so both sides of \cref{I} are zero. Thus, $*\in\cI(L)$. However,
	\begin{align*}
		s(e_3,e_4,e_2)=[e_3,e_4]*e_2+[e_4,e_2]*e_3+[e_2,e_3]*e_4=e_5*e_2=e_5\ne 0,
	\end{align*}
	so that $*\not\in\cT(L)$.
\end{exm}

Observe that \cref{h5-product} is not a Lie bracket, since $(e_3*e_4)*e_2+(e_4*e_2)*e_3+(e_2*e_3)*e_4=e_1*e_2=e_1$. We are going to show that for structures the smallest example appears one dimension later.

\begin{lem}\label{dim-5}
	Let $\dim(L)\le 5$ and $*$ be an interchangeable structure on $L$ that is not totally compatible. Then $\dim(L)=5$, $\dim(L^2)=2$, $Z(L)\subseteq L^2$, and there is a non-zero value $z_0$ of $s$ such that $z_0\in L^2\cap Z(L)$ and
	\begin{align}\label{z_0*L=0}
		z_0*L=\0.
	\end{align}
\end{lem}

\begin{proof}
	Since $s\ne 0$, the existence of $z_0$ follows from \cref{s-properties}. If $L^2=Kz_0$, then \cref{s} and \cref{z_0*L=0} imply $s=0$, a contradiction. So, $\dim(L^2)\ge 2$. It remains to use $\dim(L/(L^2+Z(L)))\ge 3$, which holds by \cref{int-is-tot}.
\end{proof}

Under the conditions of \cref{dim-5} choose $f\in L^2$ such that $L^2=\spn_K\{f,z_0\}$. Then there are alternating bilinear forms $\alpha$ and $\beta$ on $L$ such that
\begin{align}\label{alpha-beta}
	[a,b]=\alpha(a,b)f+\beta(a,b)z_0
\end{align}
for all $a,b\in L$.

\begin{lem}\label{p-exists}
	There is $p\in L$ such that for all $a,b,c\in L$
	\begin{align}
		f*a&=[p,a],\label{f*a}\\
		s(a,b,c)&=\alpha(a,b)[p,c]+\alpha(b,c)[p,a]+\alpha(c,a)[p,b],\label{s-alpha}\\
		\alpha(p,a)[p,b]&=\alpha(p,b)[p,a].\label{alpha-p}
	\end{align}
\end{lem}

\begin{proof}
	Write $f=\sum_i[a_i,b_i]$ and define $p=\sum_i a_i*b_i$. Then \cref{f*a} follows from \cref{I}. Now, \cref{s-alpha} is \cref{s} combined with \crefrange{z_0*L=0}{f*a}.

	To prove \cref{alpha-p}, we will use the Jacobi identity for $*$. By \cref{I} and \crefrange{z_0*L=0}{f*a} we have $[a*b,c]=[a,b]*c=\alpha(a,b)[p,c]$, whence $a*b\in\alpha(a,b)p+Z(L)$. Consequently, using \cref{f*a}, we get $(a*b)*f=-[p,a*b]=0$. Moreover, by \cref{f*a,alpha-beta,z_0*L=0}
	\begin{align*}
		(f*a)*b=[p,a]*b=\alpha(p,a)f*b=\alpha(p,a)[p,b],
	\end{align*}
	and similarly $(b*f)*a=-(f*b)*a=-\alpha(p,b)[p,a]$. The sum of the three products is zero, which is \cref{alpha-p}.
\end{proof}

\begin{prop}\label{min-int-structure}
	If $\dim(L)\le 5$, then any interchangeable structure on $L$ is totally compatible.
\end{prop}

\begin{proof}
	Assume that $*$ is an interchangeable structure on $L$ that is not totally compatible. Let $p$ be as in \cref{p-exists}.

	\textit{Case 1:} $\alpha(p,a)\ne 0$ for some $a\in L$. We may assume that $\alpha(p,a)=1$. Then $[p,b]=\alpha(p,b)[p,a]$ for all $b\in L$ by \cref{alpha-p}, so all the values of $s$ belong to $K[p,a]$ by \cref{s-alpha}. But $[p,a]=f+\beta(p,a)z_0\not\in Kz_0$, which contradicts the fact that $z_0$ is a value of $s$.

	\textit{Case 2:} $\alpha(p,a)=0$ for all $a\in L$.

	\textit{Case 2.1:} $p\in L^2$. Then $p\in\lambda f+Kz_0$ for some $\lambda\in K$, so $[p,a]=\lambda[f,a]$ for all $a\in L$. Hence, \cref{s-alpha} becomes
	\begin{align*}
		s(a,b,c)=\lambda\cycsum\alpha(a,b)[f,c]=\lambda\cycsum[[a,b],c]=0
	\end{align*}
	by \cref{alpha-beta}, a contradiction.

	\textit{Case 2.2:} $p\not\in L^2$. It follows from \cref{s-alpha} that $s(p,a,b)=0$ for all $a,b\in L$. On the other hand, by \cref{s-properties}\cref{s-zero} the map $s$ induces an alternating trilinear map on the $3$-dimensional space $L/L^2$, and the class of $p$ can be included in a basis of $L/L^2$. So, $s=0$, a contradiction.
\end{proof}

\begin{exm}\label{ex-6}
	Let $L$ be the direct sum of two $3$-dimensional Heisenberg algebras, i.e. the Lie algebra with a basis $\{e_1,\dots,e_6\}$ and the non-zero products
	\begin{align*}
		[e_2,e_3]=e_5,\ [e_1,e_4]=e_6
	\end{align*}
	of basis elements (up to anti-commutativity). Consider the anti-commutative multiplication $*$ on $L$ given by
	\begin{align*}
		e_2*e_3=e_1,\ e_5*e_4=e_6,
	\end{align*}
	where the remaining products of basis elements are zero (up to anti-commutativity). Then $*$ is an interchangeable structure on $L$ that is not totally compatible.

	Indeed, $(L*L)*L=\spn_K\{e_1,e_6\}*L=\0$, so $*$ is a Lie bracket. We have $[e_2,e_3]*c=e_5*c$ and $[e_2*e_3,c]=[e_1,c]$, both of which are $e_6$, if $c=e_4$, and $0$, if $c$ is any other basis element. Moreover, $[e_1,e_4]*c=e_6*c=0=[e_1*e_4,c]$ and $[e_5,e_4]*c=0=[e_6,c]=[e_5*e_4,c]$ for all $c\in L$. For the remaining pairs of basis elements $a,b$ (up to the order) we have $[a,b]=a*b=0$. Thus, $*\in\cI(L)$. However, $s(e_2,e_3,e_4)=[e_2,e_3]*e_4=e_6\ne 0$, so $*\not\in\cT(L)$.
\end{exm}

\begin{rem}
	Let $\operatorname{char}K\ne 2$ and let $*$ be an interchangeable structure on $L$. By \cref{s} and \cref{s'} the left-hand side of \cref{compatible} equals $-2s(a,b,c)$. Hence, $*$ is compatible with $[\cdot,\cdot]$ if and only if it is totally compatible. So, the structure from \cref{ex-6} is not compatible with $[\cdot,\cdot]$. If $\operatorname{char}K=2$, then any interchangeable structure is compatible with $[\cdot,\cdot]$.
\end{rem}

\section{Products on a centerless Lie algebra}\label{sec-centerless}

\subsection{Interchangeable and totally compatible products}

\begin{thrm}\label{centerless-main}
	Let $L$ be a centerless Lie algebra and $*$ an anti-commutative product on $L$. Then the following are equivalent:
	\begin{enumerate}
		\item\label{cl-int} $*$ is interchangeable;
		\item\label{cl-tot} $*$ is totally compatible;
		\item\label{cl-hom} there exists $P\in\Hom_L(L^2,L)$ such that $a*b=P([a,b])$ for all $a,b\in L$.
	\end{enumerate}
	In this case $P$ is unique and $*$ is a Lie bracket.
\end{thrm}

\begin{proof}
	The implication ``\labelcref{cl-hom}$\Rightarrow$\labelcref{cl-tot}'' and the fact that $*$ is a Lie bracket were proved in \cref{hom-product}, and ``\labelcref{cl-tot}$\Rightarrow$\labelcref{cl-int}'' is trivial.

	Let us prove ``\labelcref{cl-int}$\Rightarrow$\labelcref{cl-hom}''. Let $*\in\cI(L)$. Assume that $\sum_i[a_i,b_i]=0$ for some $a_i,b_i\in L$. Then by \cref{I} for all $c\in L$ we have
	\begin{align*}
		\left[\sum_i a_i*b_i,c\right]=\left(\sum_i[a_i,b_i]\right)*c=0,
	\end{align*}
	so that $\sum_i a_i*b_i\in Z(L)=\0$. Hence, there is a well-defined linear map $P:L^2\to L$ given by
	\begin{align*}
		P\left(\sum_i[a_i,b_i]\right)=\sum_i a_i*b_i.
	\end{align*}
	By definition $a*b=P([a,b])$ for all $a,b\in L$. Now, if $a=\sum_i[a_i,b_i]\in L^2$ and $c\in L$, then
	\begin{align*}
		P([a,c])=a*c=\left(\sum_i[a_i,b_i]\right)*c=\left[\sum_i a_i*b_i,c\right]=[P(a),c],
	\end{align*}
	i.e. $P\in\Hom_L(L^2,L)$. The uniqueness of $P$ is obvious.
\end{proof}

\begin{rem}
	By \cref{centerless-main}, $\cI(L)\subseteq\cM(L)$ for a centerless Lie algebra $L$. The converse inclusion does not hold in general. The smallest counterexample is the $2$-dimensional non-abelian Lie algebra from \cref{min-matching}, which is centerless.
\end{rem}

If $\vf\in\Gamma(L)$, then the restriction of $\vf$ to $L^2$ belongs to $\Hom_L(L^2,L)$. However, not every $P\in\Hom_L(L^2,L)$ can be extended to an element of $\Gamma(L)$.

\begin{prop}\label{min-centroid-centerless}
	If $\dim(L)\le 2$, then any totally compatible product on $L$ is proper. On the other hand, there exists a $3$-dimensional centerless Lie algebra $L$ with a totally compatible structure that is not proper, in particular, is not determined by an element of $\Gamma(L)$.
\end{prop}

\begin{proof}
	Let $\dim(L)\le 2$. If $L$ is abelian, then any product on $L$ is center-valued. Otherwise, $\cT(L)=K[\cdot,\cdot]$ by \cref{min-matching}. In both of the cases all the totally compatible products are proper.

	Let $L$ be the Lie algebra with a basis $\{e_1,e_2,e_3\}$ and the non-zero products $[e_1,e_2]=e_2$ and $[e_1,e_3]=e_3$ (up to anti-commutativity). It is centerless and $L^2=\spn_K\{e_2,e_3\}$. The linear map $P:L^2\to L$, such that $P(e_2)=e_2$ and $P(e_3)=0$, satisfies \cref{hom}. Hence, the multiplication $*$, whose only non-zero product of basis elements is $e_1*e_2=e_2$ (up to anti-commutativity), is a totally compatible structure on $L$ by \cref{hom-product}. Assume that $*$ is proper. Since $Z(L)=\0$, then $*=*_\vf$ for some $\vf\in\Gamma(L)$. We have $\vf(e_2)=\vf([e_1,e_2])=e_1*e_2=e_2$ and $\vf(e_3)=\vf([e_1,e_3])=e_1*e_3=0$. Write $\vf(e_1)=\alpha e_1+\beta e_2+\gamma e_3$. Then $e_2=\vf([e_1,e_2])=[\vf(e_1),e_2]=\alpha e_2$ and $0=\vf([e_1,e_3])=[\vf(e_1),e_3]=\alpha e_3$, a contradiction.
\end{proof}

\subsection{Matching products}

If $L$ is centerless and $H^2(L,K)=\0$, then by \cref{centerless-main,matching-H2} we have
\begin{align*}
	\cM(L)&\cong\{N\in\Hom_K(L^2,L):N\text{ satisfies \cref{N-condition}}\},\\
	\cI(L)=\cT(L)&\cong\Hom_L(L^2,L).
\end{align*}
We are going to show that the condition $H^2(L,K)=\0$ cannot be omitted.

\begin{prop}\label{min-non-Lie}
	If $\dim(L)\le 2$, then any matching product on $L$ is a Lie bracket. On the other hand, there exist a $3$-dimensional centerless Lie algebra $L$ and a matching product on $L$ that is not a Lie bracket, in particular, is not of the form $a*b=N([a,b])$.
\end{prop}
\begin{proof}
	The first statement is obvious, because any anti-commutative product on a vector space of dimension at most $2$ is a Lie bracket. Let $L$ be the Lie algebra with a basis $\{e_1,e_2,e_3\}$ and the non-zero products $[e_1,e_2]=e_2$ and $[e_1,e_3]=-e_3$ (up to anti-commutativity). Clearly, $L$ is centerless. Consider the anti-commutative multiplication $*$ on $L$, whose non-zero products of basis elements are (up to anti-commutativity)
	\begin{align*}
		e_1*e_2=e_2,\ e_2*e_3=e_1.
	\end{align*}
	By \cref{alternating} it suffices to verify \cref{M1} and \cref{M2} for $(a,b,c)=(e_1,e_2,e_3)$. We have
	\begin{align*}
		[e_1,e_2]*e_3+[e_2,e_3]*e_1+[e_3,e_1]*e_2&=e_2*e_3+e_3*e_2=0,\\
		[e_1*e_2,e_3]+[e_2*e_3,e_1]+[e_3*e_1,e_2]&=[e_2,e_3]+[e_1,e_1]=0,
	\end{align*}
	so $*\in\cM(L)$. However, $(e_1*e_2)*e_3+(e_2*e_3)*e_1+(e_3*e_1)*e_2=e_2*e_3=e_1\ne 0$, so $*$ is not a Lie bracket. The last statement follows from \cref{N-product-lemma}.
\end{proof}

\section{Products on a perfect Lie algebra}\label{sec-perfect}

\subsection{Interchangeable and totally compatible products}

Let $L$ be a perfect Lie algebra. Denote $\ol L=L/Z(L)$ and $\ol a=a+Z(L)\in\ol L$ for all $a\in L$. The bracket of $L$ induces the bilinear map $\{\cdot,\cdot\}:\ol L\times\ol L\to L$ given by
\begin{align*}
	\{\ol a,\ol b\}=[a,b].
\end{align*}
The following fact is well known.

\begin{lem}\label{gruen}
	If $L$ is perfect, then $\ol L$ is perfect and centerless.
\end{lem}

\begin{proof}
	Clearly, $\ol L$ is perfect. If $\ol a\in Z(\ol L)$, then $[a,L]\subseteq Z(L)$, whence $[a,[b,c]]=[[a,b],c]+[b,[a,c]]=0$ for all $b,c\in L$. Since $L=L^2$, we conclude that $a\in Z(L)$, i.e. $\ol a=0$.
\end{proof}

\begin{thrm}\label{perfect-main}
	Let $L$ be a perfect Lie algebra and $*$ an anti-commutative product on $L$. Then the following are equivalent:
	\begin{enumerate}
		\item\label{perf-int} $*$ is interchangeable;
		\item\label{perf-tot} $*$ is totally compatible;
		\item\label{perf-centroid} there exists $\vf\in\Gamma(\ol L)$ such that $\{u,\vf(u)\}=0$ for all $u\in\ol L$ and
		\begin{align}\label{star-perfect}
			a*b=\{\ol a,\vf(\ol b)\}
		\end{align}
		for all $a,b\in L$.
	\end{enumerate}
	In this case $\vf$ is unique and $*$ is a Lie bracket.
\end{thrm}

\begin{proof}
	The equivalence ``\labelcref{perf-int}$\Leftrightarrow$\labelcref{perf-tot}'' is a part of \cref{int-is-tot}.

	``\labelcref{perf-int}$\Rightarrow$\labelcref{perf-centroid}''. Let $*\in\cI(L)$. If $a\in Z(L)$, then $a*[b,c]=[a,b*c]=0$ for all $b,c\in L$ by \cref{I'}, whence $a*L=\0$ because $L=L^2$. Therefore, $\ol a\,\ol *\,\ol b=\ol{a*b}$ is a well-defined anti-commutative product on $\ol L$, and it is clearly interchangeable. By \cref{gruen} and \cref{centerless-main} there is $\vf\in\Hom_{\ol L}(\ol L,\ol L)=\Gamma(\ol L)$ such that $\ol{a*b}=\vf([\ol a,\ol b])$ for all $a,b\in L$. Now, let $a,b\in L$ and write $b=\sum_i[b_i,c_i]$, where $b_i,c_i\in L$. Then by \cref{I'}
	\begin{align*}
		a*b=\sum_i a*[b_i,c_i]=\left[a,\sum_i b_i*c_i\right]=\left\{\ol a,\sum_i\vf([\ol{b_i},\ol{c_i}])\right\}=\{\ol a,\vf(\ol b)\}.
	\end{align*}
	Since $a*a=0$, then $\{\ol a,\vf(\ol a)\}=0$ for all $a\in L$.

	``\labelcref{perf-centroid}$\Rightarrow$\labelcref{perf-int}''. Let $\vf$ be as in \cref{perf-centroid}. The product \cref{star-perfect} is anti-commutative by assumption. In particular,
	\begin{align}\label{vf-symmetric}
		\{u,\vf(v)\}=-\{v,\vf(u)\}=\{\vf(u),v\}
	\end{align}
	for all $u,v\in\ol L$. Furthermore, $\ol{a*b}=[\ol a,\vf(\ol b)]=\vf([\ol a,\ol b])$ for all $a,b\in L$. Consequently, using \cref{vf-symmetric}, for all $a,b,c\in L$ we have
	\begin{align*}
		[a,b]*c=\{[\ol a,\ol b],\vf(\ol c)\}=\{\vf([\ol a,\ol b]),\ol c\}=\{\ol{a*b},\ol c\}=[a*b,c],
	\end{align*}
	so that $*\in\cI(L)$.

	Let us prove that $*$ is a Lie bracket. By \cref{vf-symmetric} we have $\{u,\vf^2(u)\}=\{\vf(u),\vf(u)\}=0$ for all $u\in\ol L$, where $\vf^2=\vf\circ\vf\in\Gamma(\ol L)$. Hence, the product $\star$ given by $a\star b=\{\ol a,\vf^2(\ol b)\}$ belongs to $\cI(L)=\cT(L)$ by what we have already proved. Moreover,
	\begin{align*}
		(a*b)*c=\{\vf([\ol a,\ol b]),\vf(\ol c)\}=\{[\ol a,\ol b],\vf^2(\ol c)\}=[a,b]\star c
	\end{align*}
	for all $a,b,c\in L$. Therefore, the Jacobi identity for $*$ follows from \cref{M1} for $\star$.

	Finally, $\vf$ is unique, because $\ol{a*b}=\vf([\ol a,\ol b])$ for all $a,b\in L$ and $\ol L$ is perfect.
\end{proof}

\begin{rem}
	It follows from \cref{star-perfect} that $\cT(L)$ embeds into $\Gamma(\ol L)$ for a perfect Lie algebra $L$. In general, not every $\vf\in\Gamma(\ol L)$ satisfies $\{u,\vf(u)\}=0$ for all $u\in\ol L$. For example, let $\operatorname{char}K=0$ and $L=\slt\oplus\slt'\oplus\slt''\oplus Kc$, where $\slt'$ and $\slt''$ are two copies of the vector space $\slt$, the subalgebra $\slt$ acts on them by the adjoint action and trivially on $c$, and the remaining non-zero products are $[x',y'']=\kappa(x,y)c$ for $x,y\in\slt$ up to anti-commutativity, where $\kappa$ is the Killing form of $\slt$. Then $L$ is perfect and $Z(L)=Kc$. The linear map $\vf$ on $\ol L$, which sends $x$ to $x'$ and annihilates $\slt'$ and $\slt''$, belongs to $\Gamma(\ol L)$, but $\{x+y'',\vf(x+y'')\}=\{y'',x'\}=-\kappa(x,y)c$, which is non-zero for $x=y=h$.
\end{rem}

\subsection{Matching products}

We first show that any matching product on a perfect Lie algebra $L$ induces a matching product on the perfect centerless Lie algebra $\ol L=L/Z(L)$, and we find out which matching products on $\ol L$ arise in this way.

\begin{lem}\label{central-matching}
	Let $L$ be a Lie algebra and $\bullet$ an anti-commutative product on $L$ such that $L\bullet L\subseteq Z(L)$. Then $\bullet\in\cM(L)$ if and only if $\cycsum[a,b]\bullet c=0$ for all $a,b,c\in L$. In particular, if $\xi:L\to Z(L)$ is a linear map, then the product $a\bullet b=\xi([a,b])$ belongs to $\cM(L)$.
\end{lem}
\begin{proof}
	All the terms of \cref{M2} with $*=\bullet$ are zero, while \cref{M1} is exactly $\cycsum[a,b]\bullet c=0$. If $a\bullet b=\xi([a,b])$, then the latter follows from the Jacobi identity.
\end{proof}

\begin{prop}\label{matching-mod-center}
	Let $L$ be a perfect Lie algebra and $*\in\cM(L)$. Then $Z(L)*L=\0$, and the product $\ol *$ on $\ol L$ given by $\ol a\,\ol *\,\ol b=\ol{a*b}$ for all $a,b\in L$ is a well-defined matching product on $\ol L$. Moreover, $\ol *=0$ if and only if $*$ is one of the products from \cref{central-matching}.

	Conversely, let $\diamond\in\cM(\ol L)$. Then $\diamond=\ol *$ for some $*\in\cM(L)$ if and only if
	\begin{align}\label{lifting}
		\{u\diamond v,w\}+\{v\diamond w,u\}+\{w\diamond u,v\}=0
	\end{align}
	for all $u,v,w\in\ol L$. In this case $*$ is unique up to adding a product from \cref{central-matching}.
\end{prop}
\begin{proof}
	We have $Z(L)*L=Z(L)*L^2=\0$ by \cref{annihilators}\cref{z-central}, so $\ol *$ is well defined. It is matching, because \cref{M1} and \cref{M2} for $\ol *$ are the images of \cref{M1} and \cref{M2} for $*$ in $\ol L$. The statement about $\ol *=0$ is obvious.

	Let $\diamond=\ol *$, where $*\in\cM(L)$. For all $a,b,c\in L$ we have $\{\ol a\diamond\ol b,\ol c\}=\{\ol{a*b},\ol c\}=[a*b,c]$, so \cref{lifting} is exactly \cref{M2} for $*$. Conversely, let $\diamond\in\cM(\ol L)$ satisfy \cref{lifting}. Choose a linear map $s:\ol L\to L$ such that $\ol{s(u)}=u$ for all $u\in\ol L$, and define $a*b=s(\ol a\diamond\ol b)$ for all $a,b\in L$. Then $*$ is anti-commutative and $\ol *=\diamond$. As above, \cref{M2} for $*$ is \cref{lifting}. Moreover,
	\begin{align*}
		\cycsum[a,b]*c=s\left(\cycsum[\ol a,\ol b]\diamond\ol c\right)=s(0)=0
	\end{align*}
	by \cref{M1} for $\diamond$. Thus, $*\in\cM(L)$. Finally, if $\ol *=\ol{*'}$ for some $*,*'\in\cM(L)$, then the difference of $*$ and $*'$ belongs to $\cM(L)$ and has values in $Z(L)$, so it is one of the products from \cref{central-matching}.
\end{proof}

In general, not every matching product on $\ol L$ satisfies \cref{lifting}, as the following example shows.

\begin{exm}\label{exm-lifting}
	Let $\operatorname{char}K=0$ and $L=\slt\ltimes\h_3$ be the $6$-dimensional Lie algebra with a basis $\{e,f,h,p,q,z\}$ and the products
	\begin{align*}
		&[e,f]=h,\ [h,e]=2e,\ [h,f]=-2f,\\
		&[h,p]=p,\ [h,q]=-q,\ [e,q]=p,\ [f,p]=q,\ [p,q]=z,
	\end{align*}
	where the remaining products of basis elements are zero (up to anti-commutativity). It is perfect with $Z(L)=Kz$ (see \cref{ex-11} below), and $\ol L$ is the semidirect product of $\slt$ and its natural module $V=\spn_K\{\ol p,\ol q\}$. We will show in \cref{matching-sl2-V} that $\dim(\cM(\ol L))=5$ and that any $\diamond\in\cM(\ol L)$ is of the form $u\diamond v=\lambda[u,v]+T([u,v])$, where $\lambda\in K$ and $T:\ol L\to\ol L$ is a linear map such that $T(\ol L)\subseteq V$, $T(V)=\0$, and $T=0$ whenever $T(\ol e)=T(\ol f)=0$. Let $\diamond$ satisfy \cref{lifting}. The product $\lambda[\cdot,\cdot]$ satisfies it by the Jacobi identity in $L$, so we may assume that $\lambda=0$. Taking $u=\ol h$, $v=\ol e$ and $w\in V$, we have $v\diamond w=w\diamond u=0$, because $[v,w],[w,u]\in V$. Hence, \cref{lifting} becomes $2\{T(\ol e),w\}=0$ for all $w\in V$. Since $\{\ol p,\ol q\}=z\ne 0$, we obtain $T(\ol e)=0$. Similarly, $u=\ol h$ and $v=\ol f$ give $T(\ol f)=0$. Consequently, $T=0$. Thus, only the multiples of the Lie bracket of $\ol L$ are of the form $\ol *$ with $*\in\cM(L)$.

	Moreover, $H^2(L,K)=\0$ (see Case 2 of the proof of \cref{min-non-Lie-perfect} below), so by \cref{matching-H2} the products from \cref{central-matching} are exactly the products $a\bullet b=\xi([a,b])$, where $\xi:L\to Z(L)$ is a linear map. Since $L$ is perfect, they form a space of dimension $\dim(\Hom_K(L,Z(L)))=6$. Hence, $\dim(\cM(L))=1+6=7$ by \cref{matching-mod-center}.
\end{exm}

For perfect centerless Lie algebras matching products are compatible with direct sums.

\begin{prop}\label{matching-direct-sum}
	Let $L=\bigoplus_{i\in I}L_i$ be a direct sum of perfect centerless Lie algebras. Then a product $*$ on $L$ is matching if and only if $L_i*L_i\subseteq L_i$, $L_i*L_j=\0$ for all $i\ne j$, and the restriction of $*$ to $L_i$ is a matching product on $L_i$ for all $i\in I$.
\end{prop}
\begin{proof}
	\textit{The ``if'' part.} By linearity it suffices to verify \cref{M1} and \cref{M2} for $a,b,c\in\bigcup_{i\in I}L_i$. If $a,b,c$ belong to the same $L_i$, then they hold by assumption, and otherwise all their terms are zero.

	\textit{The ``only if'' part.} Let $*\in\cM(L)$, $a,b\in L_i$ and $c\in L_j$, where $i\ne j$. Since $[b,c]=[c,a]=0$, then $[a,b]*c=0$ by \cref{M1}. Hence, $L_i*L_j=L_i^2*L_j=\0$. In particular, $b*c=c*a=0$, so $[a*b,c]=0$ by \cref{M2}. This means that the component of $a*b$ in $L_j$ belongs to $Z(L_j)=\0$ for all $j\ne i$. Thus, $a*b\in L_i$.
\end{proof}

\begin{rem}
	\cref{matching-direct-sum} does not hold for centerless Lie algebras that are not perfect. For example, let $L_1$ and $L_2$ be two copies of the $2$-dimensional Lie algebra from \cref{min-matching} with the bases $\{e_1,e_2\}$ and $\{f_1,f_2\}$, where $[e_1,e_2]=e_2$ and $[f_1,f_2]=f_2$. Then the multiplication $*$ on $L=L_1\oplus L_2$, whose only non-zero product of basis elements is $e_1*f_1=e_2$ (up to anti-commutativity), is matching. Indeed, $L^2=\spn_K\{e_2,f_2\}$ annihilates $L$ with respect to $*$, so \cref{M1} holds, and \cref{M2} follows from $[e_2,e_2]=[e_2,f_2]=0$.
\end{rem}

We now consider perfect Lie algebras with a non-trivial radical. Until the end of the proof of \cref{min-non-Lie-perfect} we assume that $\operatorname{char}K=0$ and that $L=S\ltimes R$, where $S$ is a finite-dimensional semisimple subalgebra of $L$ and $R$ is a finite-dimensional ideal of $L$. In particular, $R$ is an $S$-module via $x\cdot r=[x,r]$, and we denote $R^S=\{r\in R:[S,r]=\0\}$.

We will use the following classical facts on a finite-dimensional $S$-module $U$. By Weyl's theorem \cite[Theorem 7.8.11]{Weibel} $U$ is a direct sum of irreducible submodules $U_i$. If $U_i$ is trivial, then $S\cdot U_i=\0$. Otherwise, $S\cdot U_i$ and $U_i^S$ are submodules of $U_i$ different from $\0$ and $U_i$, respectively, so that $S\cdot U_i=U_i$ and $U_i^S=\0$. Consequently,
\begin{align}\label{U=U^S+SU}
	U=U^S\oplus (S\cdot U).
\end{align}
Observe also that any $1$-dimensional $S$-module is trivial, because $S=[S,S]$. The first Whitehead lemma \cite[Corollary 7.8.10]{Weibel} says that any derivation $f:S\to U$, i.e. a linear map such that
\begin{align}\label{derivation-S-U}
	f([x,y])=x\cdot f(y)-y\cdot f(x)
\end{align}
for all $x,y\in S$, is of the form $f(x)=x\cdot u$ for some $u\in U$. The second Whitehead lemma \cite[Corollary 7.8.12]{Weibel} implies that $H^2(S,K)=\0$.

\begin{lem}\label{cocycle-invariant}
	Any $2$-cocycle of $L$ is a sum of a $2$-coboundary and a $2$-cocycle $\omega$ such that $\omega(S,L)=\0$ and
	\begin{align}\label{omega-invariant}
		\omega([x,r],s)+\omega(r,[x,s])=0
	\end{align}
	for all $x\in S$ and $r,s\in R$.
\end{lem}
\begin{proof}
	Let $\omega$ be a $2$-cocycle of $L$. The restriction of $\omega$ to $S$ is a $2$-cocycle of $S$. So, by the second Whitehead lemma there is $\eta\in S^*$ such that $\omega(x,y)=\eta([x,y])$ for all $x,y\in S$. Extending $\eta$ to $L$ by zero on $R$ and subtracting the corresponding $2$-coboundary from $\omega$, we may assume that $\omega(S,S)=\0$. 

	Recall that $R^*$ is an $S$-module via
	\begin{align}\label{R-dual}
		(x\cdot\vf)(r)=-\vf([x,r])
	\end{align}
	for all $x\in S$, $\vf\in R^*$ and $r\in R$. For any $x\in S$ define $f(x)\in R^*$ by $f(x)(r)=\omega(x,r)$. Then for all $x,y\in S$ and $r\in R$ by the cocycle identity and \cref{R-dual} we have
	\begin{align*}
		f([x,y])(r)&=\omega([x,y],r)=-\omega([y,r],x)-\omega([r,x],y)=\omega(x,[y,r])-\omega(y,[x,r])\\
		&=f(x)([y,r])-f(y)([x,r])=(x\cdot f(y))(r)-(y\cdot f(x))(r),
	\end{align*}
	so $f$ is a derivation of $S$ with values in the $S$-module $R^*$, i.e. \cref{derivation-S-U} holds. By the first Whitehead lemma there is $\zeta'\in R^*$ such that $f(x)=x\cdot\zeta'$ for all $x\in S$. In view of \cref{R-dual} this means that $\omega(x,r)=\zeta([x,r])$ for all $x\in S$ and $r\in R$, where $\zeta=-\zeta'$. Let us extend $\zeta$ to $L$ by zero on $S$. The corresponding $2$-coboundary $(a,b)\mapsto\zeta([a,b])$ is zero on $S\times S$ and coincides with $\omega$ on $S\times R$. Hence, subtracting it from $\omega$, we may assume that $\omega(S,L)=\0$. Then for all $x\in S$ and $r,s\in R$ the cocycle identity becomes
	\begin{align*}
		0=\omega([x,r],s)+\omega([r,s],x)+\omega([s,x],r)=\omega([x,r],s)+\omega(r,[x,s]),
	\end{align*}
	which is exactly \cref{omega-invariant}.
\end{proof}

\begin{lem}\label{G-is-zero}
	Let $G:S\to S$ be a linear map such that $[G(x),y]=[G(y),x]$ for all $x,y\in S$. Then $G=0$.
\end{lem}
\begin{proof}
	Let $\kappa$ be the Killing form of $S$ and $T(x,y,z)=\kappa([G(x),y],z)=\kappa(G(x),[y,z])$ for all $x,y,z\in S$, where the second equality is the invariance of $\kappa$. Then $T(x,y,z)=T(y,x,z)$ by assumption, and clearly $T(x,y,z)=-T(x,z,y)$. Hence,
	\begin{align*}
		T(x,y,z)=-T(x,z,y)=-T(z,x,y)=T(z,y,x)=T(y,z,x)=-T(y,x,z)=-T(x,y,z),
	\end{align*}
	so $T=0$. This means that $\kappa(G(x),[y,z])=0$ for all $x,y,z\in S$. Since $S=[S,S]$ and $\kappa$ is non-degenerate, $G=0$.
\end{proof}

\begin{thrm}\label{matching-semidirect}
	Let $\operatorname{char}K=0$ and $L=S\ltimes V$, where $S$ is a finite-dimensional semisimple Lie algebra and $V$ is a finite-dimensional $S$-module with $V^S=\0$, regarded as an abelian ideal of $L$. Then $L$ is perfect and centerless, and the matching products on $L$ are exactly the products $a*b=N([a,b])$, where $N:L\to L$ is a linear map satisfying \cref{N-condition}. In particular, all of them are Lie brackets.
\end{thrm}
\begin{proof}
	Since $V^S=\0$, we have $[S,V]=V$ by \cref{U=U^S+SU}. Therefore, $[L,L]\supseteq[S,S]+[S,V]=S+V=L$, and $L$ is perfect.

	We will use twice the following observation:
	\begin{align}\label{commutes-with-S}
		\text{if }a\in L\text{ and }[S,a]=\0,\text{ then }a=0.
	\end{align}
	Indeed, write $a=x+v$, where $x\in S$ and $v\in V$. For any $y\in S$ we have $0=[y,a]=[y,x]+[y,v]$, where $[y,x]\in S$ and $[y,v]\in V$. Hence, $[y,x]=[y,v]=0$ for all $y\in S$, so that $x\in Z(S)=\0$ and $v\in V^S=\0$. In particular, $L$ is centerless.

	Let $*\in\cM(L)$. Choose a basis $\{u_1,\dots,u_m\}$ of $L$ and write $a*b=\sum_i\omega_i(a,b)u_i$ for all $a,b\in L$. By \cref{M1-cocycle} each $\omega_i$ is a $2$-cocycle of $L$, so by \cref{cocycle-invariant} there are $\eta_i\in L^*$ and $2$-cocycles $\beta_i$ of $L$ such that $\omega_i(a,b)=\eta_i([a,b])+\beta_i(a,b)$ for all $a,b\in L$ and $\beta_i(S,L)=\0$. Setting $N(a)=\sum_i\eta_i(a)u_i$ and $\beta(a,b)=\sum_i\beta_i(a,b)u_i$, we obtain a linear map $N:L\to L$ and an alternating bilinear map $\beta:L\times L\to L$ such that $\beta(S,L)=\0$ and
	\begin{align}\label{a*b=N+beta}
		a*b=N([a,b])+\beta(a,b)
	\end{align}
	for all $a,b\in L$. We are going to prove that $\beta=0$.

	For any $v\in V$ let $g(v)$ be the component of $N(v)$ in $S$. Take $x,y\in S$ and $v\in V$. Since $\beta(S,L)=\0$, by \cref{M2} and \cref{a*b=N+beta} we have
	\begin{align*}
		0=[x*y,v]+[y*v,x]+[v*x,y]=[N([x,y]),v]+[N([y,v]),x]-[N([x,v]),y].
	\end{align*}
	The first term belongs to $V$, because $V$ is an ideal. For the same reason the components of the second and the third terms in $S$ are $[g([y,v]),x]$ and $-[g([x,v]),y]$, respectively. So, comparing the components in $S$, we obtain $[g([y,v]),x]=[g([x,v]),y]$. Thus, the linear map $G:S\to S$ given by $G(x)=g([x,v])$ satisfies the condition of \cref{G-is-zero}, and hence $g([x,v])=0$ for all $x\in S$ and $v\in V$. Since $[S,V]=V$, we conclude that $g=0$, i.e. $N(V)\subseteq V$.

	Now take $x\in S$ and $v,w\in V$. Since $[v,w]=0$, by \cref{M2} for $(x,v,w)$ and \cref{a*b=N+beta} we have
	\begin{align*}
		[N([x,v]),w]+[\beta(v,w),x]+[N([w,x]),v]=0.
	\end{align*}
	The first and the last terms belong to $[V,V]=\0$, because $N(V)\subseteq V$. Therefore, $\beta(v,w)$ commutes with $S$, and thus $\beta(v,w)=0$ by \cref{commutes-with-S}. Together with $\beta(S,L)=\0$ this gives $\beta=0$. The rest follows from \cref{N-product-lemma}.
\end{proof}

\begin{rem}\label{rem-H2-semidirect}
	In \cref{matching-semidirect} we have $H^2(L,K)\ne\0$, whenever $V$ admits a non-zero $S$-invariant alternating bilinear form. Indeed, extend such a form to a bilinear form $\omega$ on $L$ by $\omega(S,L)=\omega(L,S)=\0$. The cocycle identity for $\omega$ and $(x,v,w)$, where $x\in S$ and $v,w\in V$, is the invariance of $\omega$, and for the triples of any other type all its terms are zero. So, $\omega$ is a $2$-cocycle. It is not a $2$-coboundary, because $\omega(V,V)\ne\0$, while $\xi([V,V])=\0$ for all $\xi\in L^*$. Thus, \cref{matching-semidirect} does not follow from \cref{matching-H2}.
\end{rem}

We now show that perfect Lie algebras with non-zero center may have matching products that are not Lie brackets.

\begin{exm}\label{exm-non-Lie-perfect}
	Let $\operatorname{char}K\ne 2$ and $L$ be the $8$-dimensional Lie algebra with a basis $\{e,f,h,p,q,z,p',q'\}$ and the products
	\begin{align*}
		&[e,f]=h,\ [h,e]=2e,\ [h,f]=-2f,\\
		&[h,p]=p,\ [h,q]=-q,\ [e,q]=p,\ [f,p]=q,\ [p,q]=z,\\
		&[h,p']=p',\ [h,q']=-q',\ [e,q']=p',\ [f,p']=q',
	\end{align*}
	where the remaining products of basis elements are zero (up to anti-commutativity).

	Let us explain why the Jacobi identity holds. Denote $S=\spn_K\{e,f,h\}\cong\slt$ and $R=\spn_K\{p,q,z,p',q'\}$. The Jacobi identity holds on $S$. It holds on $R$, because $[R,R]=Kz$ and $[z,R]=\0$, so that $[[R,R],R]=\0$. For two elements of $S$ and one element of $R$ it means that $R$ is an $S$-module, which is true, since $\spn_K\{p,q\}$ and $\spn_K\{p',q'\}$ are copies of the natural $2$-dimensional $\slt$-module and $Kz$ is a trivial module. Finally, for $x\in S$ and $r,s\in R$ it means that $[x,[r,s]]=[[x,r],s]+[r,[x,s]]$. By anti-commutativity we may take distinct basis elements $r$ and $s$ of $R$. If $\{r,s\}\ne\{p,q\}$, then both sides are zero, because $[p',R]=[q',R]=[z,R]=\0$ and the submodules above are $S$-invariant. If $r=p$ and $s=q$, then the left-hand side is $[x,z]=0$, and the right-hand side is the trace of $x$ on $\spn_K\{p,q\}$ multiplied by $z$, which is also zero.

	We have $L^2=L$. Indeed, $e,f,h\in[S,S]$ because $\operatorname{char}K\ne 2$, the elements $p,q,p',q'$ are, up to the sign, their own products with $h$, and $z=[p,q]$. So, $L$ is perfect. Clearly, $z\in Z(L)$. Conversely, let $a\in Z(L)$. The basis elements are eigenvectors of $b\mapsto[h,b]$ with the eigenvalues $2,-2,0,1,-1,0,1,-1$, respectively. Since $\operatorname{char}K\ne 2$, it follows from $[h,a]=0$ that $a\in\spn_K\{h,z\}$, and then $[e,a]=0$ implies $a\in Kz$, because $[e,h]=-2e\ne 0$. Thus, $Z(L)=Kz$.

	Consider the anti-commutative multiplication $*$ on $L$, whose non-zero products of basis elements are (up to anti-commutativity)
	\begin{align*}
		e*h=q',\ p'*q'=z.
	\end{align*}
	We claim that $*\in\cM(L)$. By \cref{alternating} it suffices to verify \cref{M1} and \cref{M2} for distinct basis elements $a,b,c$. As $z\in Z(L)$, a term of \cref{M2} can be non-zero only if it is $\pm[e*h,c]=\pm[q',c]$. Since $a,b,c$ are distinct, $c\not\in\{e,h\}$, and $q'$ commutes with all the other basis elements. Hence, \cref{M2} holds. Now, the form $\omega$, such that $\omega(e,h)=1$ and $\omega$ is zero on the remaining pairs of basis elements, is a $2$-cocycle, because it is of the form $\omega(a,b)=\xi([a,b])$, where $\xi(e)=-\frac 12$ and $\xi$ is zero on the remaining basis elements. The form $\omega'$, such that $\omega'(p',q')=1$ and $\omega'$ is zero on the remaining pairs of basis elements, is also a $2$-cocycle, because the terms of the cocycle identity can be non-zero only for the triples $(x,p',q')$ with $x\in\{e,f,h\}$, for which it follows from $\omega'([x,p'],q')+\omega'(p',[x,q'])=0$. Since $a*b=\omega(a,b)q'+\omega'(a,b)z$ for all $a,b\in L$, \cref{M1} holds by \cref{M1-cocycle}. However,
	\begin{align*}
		(e*h)*p'+(h*p')*e+(p'*e)*h=q'*p'=-z\ne 0,
	\end{align*}
	so $*$ is not a Lie bracket.
\end{exm}

To find the smallest dimension in which this happens, we need some properties of the radical of a perfect Lie algebra.

The facts collected in the next lemma are well known, but we give a short proof for the reader's convenience.

\begin{lem}\label{nil-radical}
	Let $\operatorname{char}K=0$, $L$ be a non-zero finite-dimensional perfect Lie algebra and $L=S\ltimes R$ the Levi decomposition of $L$, where $R$ is the radical of $L$. Then
	\begin{enumerate}
		\item\label{nil-S} $S\ne\0$;
		\item\label{nil-R} $R=[L,R]$ and $R$ is nilpotent;
		\item\label{nil-W} $(R/[R,R])^S=\0$.
	\end{enumerate}
	In particular, if $R\ne\0$, then $\dim(R/[R,R])\ge 2$.
\end{lem}
\begin{proof}
	\cref{nil-S} If $S=\0$, then $L=R$ is solvable, so $L^2\ne L$, a contradiction.

	\cref{nil-R} Since $L=L^2=[S,S]+[S,R]+[R,R]\subseteq S+[L,R]$, where $[L,R]\subseteq R$ and $S\cap R=\0$, we have $R=[L,R]$. Since $\operatorname{char}K=0$, the ideal $[L,R]$ is contained in the nil radical of $L$ by~\cite[p.~51, Theorem~13]{Jacobson}. Thus, $R$ is nilpotent.

	\cref{nil-W} Denote $W=R/[R,R]$. By the Jacobi identity $[R,R]$ is an ideal of $L$, so we can consider the Lie algebra $L'=L/[R,R]$. It is perfect, being a quotient of a perfect Lie algebra. Since $S\cap[R,R]=\0$, we may identify $S$ with its image in $L'$. Then $L'=S\oplus W$ as a vector space, and $W$ is an ideal of $L'$ with $[W,W]=\0$. The action of $S$ on $W$ by the commutators in $L'$ is the one induced by the action of $S$ on $R$. We have
	\begin{align*}
		L'=[L',L']=[S,S]+[S,W]+[W,W]=S\oplus[S,W],
	\end{align*}
	where $[S,W]\subseteq W$. Comparing this with $L'=S\oplus W$, we conclude that $[S,W]=W$. But $W=W^S\oplus[S,W]$ by \cref{U=U^S+SU}, so $W^S=\0$.

	Finally, let $R\ne\0$. Since $R$ is nilpotent, $[R,R]\ne R$, so $W\ne\0$. If $\dim(W)=1$, then the $S$-module $W$ is trivial, i.e. $W^S=W\ne\0$, which contradicts \cref{nil-W}. Thus, $\dim(W)\ge 2$.
\end{proof}

For the radical $R$ of $L$ denote $R^1=R$ and $R^{k+1}=[R,R^k]$ for all $k\ge 1$. All $R^k$ are ideals of $L$, and by \cref{nil-radical} they form a strictly decreasing sequence up to the first zero term. Let $W=R/R^2$. It follows from the Jacobi identity that $[R^2,R^k]\subseteq R^{k+2}$, so the maps
\begin{align}\label{quotients-Rk}
	W\wedge W\to R^2/R^3\text{ and }W\ot(R^k/R^{k+1})\to R^{k+1}/R^{k+2},
\end{align}
induced by the commutator in $R$, are well defined. They are surjective homomorphisms of $S$-modules.

\begin{prop}\label{min-non-Lie-perfect}
	Let $\operatorname{char}K=0$. If $L$ is a perfect Lie algebra of dimension at most $7$, then any matching product on $L$ is of the form $a*b=N([a,b])$ and is a Lie bracket. Thus, $8$ is the smallest dimension of a perfect Lie algebra admitting a matching product that is not a Lie bracket.
\end{prop}
\begin{proof}
	Let $L\ne\0$ and $L=S\ltimes R$ be the Levi decomposition of $L$, where $R$ is the radical of $L$. By \cref{nil-radical} we have $S\ne\0$, the ideal $R$ is nilpotent and
	\begin{align}\label{(R/R^2)^S=0}
		(R/[R,R])^S=\0.
	\end{align}
	Since $\dim(S)\le 7$, we have $\dim(S)\in\{3,6\}$, because over an algebraic closure of $K$ the algebra $S$ is a direct sum of simple Lie algebras, whose dimensions are $3$ or at least $8$.

	If $R$ is abelian, then the result follows from \cref{(R/R^2)^S=0,matching-semidirect}. This includes the case $\dim(S)=6$, in which $\dim(R)\le 1$. Assume that $R$ is not abelian. Then $\dim(S)=3$ and $\dim(R)\le 4$. Denote $W=R/[R,R]$. We have $\dim(W)\ge 2$ by \cref{nil-radical} and $\dim(W)\le 3$ because $[R,R]\ne\0$.

	\textit{Case 1:} $\dim(W)=3$. Since $[R,R]\ne\0$ and $\dim(R)\le 4$, we have $\dim(R)=4$ and $[R,R]=Kz$ for some non-zero $z\in R$. The $S$-module $[R,R]$ is trivial, being $1$-dimensional, so $[S,z]=\0$. Moreover, $[R,[R,R]]$ is a proper subspace of $[R,R]$ by the nilpotency of $R$, whence $[R,[R,R]]=\0$. For $r\in R$ denote by $\ol r$ its image in $W$. Then the bilinear form $\beta:W\times W\to K$, such that
	\begin{align*}
		[r,s]=\beta(\ol r,\ol s)z
	\end{align*}
	for all $r,s\in R$, is well defined, because $[r,s]$ does not change if we add elements of $[R,R]$ to $r$ and $s$. It is alternating and non-zero, since $[R,R]\ne\0$. For all $x\in S$ and $r,s\in R$ by the Jacobi identity we have
	\begin{align*}
		0=[x,[r,s]]=[[x,r],s]+[r,[x,s]]=(\beta(x\cdot\ol r,\ol s)+\beta(\ol r,x\cdot\ol s))z,
	\end{align*}
	i.e. $\beta(x\cdot u,w)=-\beta(u,x\cdot w)$ for all $x\in S$ and $u,w\in W$. Consider the kernel
	\begin{align*}
		U=\{u\in W:\beta(u,w)=0\text{ for all }w\in W\}
	\end{align*}
	of $\beta$. If $u\in U$ and $x\in S$, then $\beta(x\cdot u,w)=-\beta(u,x\cdot w)=0$ for all $w\in W$, so $x\cdot u\in U$. Thus, $U$ is an $S$-submodule of $W$. Now, $\beta$ induces a non-degenerate alternating form on $W/U$, so $\dim(W/U)$ is even. It is non-zero because $\beta\ne 0$, and it is at most $\dim(W)=3$. Hence, $\dim(W/U)=2$ and $\dim(U)=1$. But then $U$ is a trivial $S$-module, i.e. $\0\ne U\subseteq W^S$, which contradicts \cref{(R/R^2)^S=0}. So, this case is impossible.

	\textit{Case 2:} $\dim(W)=2$. The $S$-module $W$ is irreducible, since otherwise it would have a $1$-dimensional submodule, which would be trivial, contradicting \cref{(R/R^2)^S=0}.

	We first show that $R^3=\0$ and $\dim(R^2)=1$. Since $R$ is nilpotent and $R^2=[R,R]\ne\0$, we have $R^2/R^3\ne\0$. By \cref{quotients-Rk} the module $R^2/R^3$ is a quotient of $W\wedge W$, and $\dim(W\wedge W)=1$. Hence, $\dim(R^2/R^3)=1$, so that $R^2/R^3$ is a trivial $S$-module. Again by \cref{quotients-Rk} the module $R^3/R^4$ is a quotient of $W\ot(R^2/R^3)\cong W$. As $W$ is irreducible, $R^3/R^4$ is either zero or isomorphic to $W$. In the latter case
	\begin{align*}
		\dim(R)\ge\dim(R/R^2)+\dim(R^2/R^3)+\dim(R^3/R^4)=2+1+2=5,
	\end{align*}
	which contradicts $\dim(R)\le 4$. So, $R^3=R^4$, and the nilpotency of $R$ implies $R^3=\0$. Consequently, $\dim(R^2)=\dim(R^2/R^3)=1$.

	Now we describe $L$. Let $R^2=Kz$. Then $[S,z]=\0$, because $R^2$ is a $1$-dimensional $S$-module, and $[R,z]\subseteq[R,R^2]=R^3=\0$. Thus, $z\in Z(L)$. By Weyl's theorem the submodule $Kz$ of $R$ has a complement, i.e. $R=V\oplus Kz$ for some $S$-submodule $V$ of $R$. We have $V\cong R/Kz=W$ as $S$-modules, so $\dim(V)=2$ and $V^S=\0$ by \cref{(R/R^2)^S=0}. Hence, $[S,V]=V$ by \cref{U=U^S+SU}. Furthermore, $[V,V]=[V+Kz,V+Kz]=[R,R]=Kz$, because $z\in Z(L)$. Let $\{v_1,v_2\}$ be a basis of $V$. Then $[V,V]=K[v_1,v_2]$, so, multiplying $z$ by a non-zero scalar, we may assume that $[v_1,v_2]=z$.

	It remains to prove that $H^2(L,K)=\0$, since then the result follows from \cref{matching-H2}. By \cref{cocycle-invariant} it suffices to show that any $2$-cocycle $\omega$ of $L$, such that $\omega(S,L)=\0$ and \cref{omega-invariant} holds, is a $2$-coboundary. Applying \cref{omega-invariant} with $r=z$ and $s=v\in V$, for all $x\in S$ we obtain
	\begin{align*}
		\omega(z,[x,v])=-\omega([x,z],v)=0.
	\end{align*}
	Since $[S,V]=V$, this means that $\omega(z,V)=\0$. Together with $\omega(z,S)=\0$ and $\omega(z,z)=0$ this gives $\omega(z,L)=\0$. Let $\alpha=\omega(v_1,v_2)$ and let $\xi\in L^*$ be such that $\xi(z)=1$ and $\xi(S+V)=\0$. We claim that
	\begin{align}\label{omega-is-coboundary}
		\omega(a,b)=\alpha\xi([a,b])
	\end{align}
	for all $a,b\in L$. Both sides of \cref{omega-is-coboundary} are alternating bilinear forms on $L=S\oplus V\oplus Kz$, so it suffices to consider the following cases.
	\begin{itemize}
		\item If $a\in S$ and $b\in L$, then $\omega(a,b)=0$. On the other hand, $[a,b]\in[S,S]+[S,V]+[S,z]\subseteq S+V$, so $\xi([a,b])=0$.
		\item If $a=z$ and $b\in L$, then $\omega(a,b)=0$ and $[a,b]=0$.
		\item If $a=v_1$ and $b=v_2$, then $\omega(a,b)=\alpha$ and $\xi([a,b])=\xi(z)=1$.
	\end{itemize}
	Thus, \cref{omega-is-coboundary} holds, i.e. $\omega$ is a $2$-coboundary.

	The last statement now follows from \cref{exm-non-Lie-perfect}.
\end{proof}

By \cref{perfect-main} we have $\cI(L)\subseteq\cM(L)$ for a perfect Lie algebra $L$. We are going to show that the converse inclusion does not hold in general. Observe that there are no non-zero perfect Lie algebras of dimension less than $3$.

\begin{prop}\label{min-matching-perfect}
	Let $L=K^3$ be the Lie algebra with the standard basis $\{e_1,e_2,e_3\}$ and the products
	\begin{align}\label{cross}
		[e_1,e_2]=e_3,\ [e_2,e_3]=e_1,\ [e_3,e_1]=e_2.
	\end{align}
	Then $L$ is perfect and centerless, $\cM(L)$ consists of the products
	\begin{align}\label{N-product}
		a*b=N([a,b]),
	\end{align}
	where $N:L\to L$ is a linear map whose matrix in the standard basis is symmetric, and $\cI(L)=\cT(L)=K[\cdot,\cdot]$. Moreover, all the products from $\cM(L)$ are Lie brackets.
\end{prop}

\begin{proof}
	Obviously, $L$ is perfect. If $a=\sum_i\alpha_ie_i\in Z(L)$, then $[a,e_1]=\alpha_3e_2-\alpha_2e_3=0$ and $[a,e_2]=\alpha_1e_3-\alpha_3e_1=0$ imply $a=0$. So, $L$ is centerless.

	Let $*$ be an anti-commutative product on $L$. Define $N(e_1)=e_2*e_3$, $N(e_2)=e_3*e_1$ and $N(e_3)=e_1*e_2$. Then \cref{N-product} holds. Hence, \cref{M1} is satisfied by the Jacobi identity. By \cref{alternating} equality \cref{M2} is equivalent to
	\begin{align}\label{M2-cross}
		[N(e_3),e_3]+[N(e_1),e_1]+[N(e_2),e_2]=0.
	\end{align}
	Writing $N(e_j)=\sum_i n_{ij}e_i$, by \cref{cross} the left-hand side of \cref{M2-cross} equals
	\begin{align*}
		(n_{23}-n_{32})e_1+(n_{31}-n_{13})e_2+(n_{12}-n_{21})e_3.
	\end{align*}
	Thus, $*\in\cM(L)$ if and only if the matrix of $N$ is symmetric. In this case, applying $N$ to \cref{M2}, we obtain $\cycsum N([N([a,b]),c])=0$, which is the Jacobi identity for $*$.

	Now let $*\in\cI(L)$. Then $*\in\cM(L)$ by \cref{int-is-tot}, so \cref{N-product} holds with $n_{ij}=n_{ji}$. Let $\{i,j,k\}=\{1,2,3\}$ with $[e_i,e_j]=e_k$. By \cref{I} we have $[N(e_k),e_k]=[e_i*e_j,e_k]=[e_i,e_j]*e_k=e_k*e_k=0$. So, $N(e_k)=n_{kk}e_k$ for all $k$. Moreover, $n_{kk}e_j=[N(e_k),e_i]=[e_i*e_j,e_i]=[e_i,e_j]*e_i=e_k*e_i=N(e_j)=n_{jj}e_j$, so that $n_{kk}=n_{jj}$. Thus, $N$ is a multiple of $\id$.
\end{proof}

\begin{rem}\label{rem-dim-3}
	By \cref{min-matching-perfect} the multiplication on $K^3$ with the only non-zero product $e_2*e_3=e_1$ of basis elements (up to anti-commutativity), which corresponds to $N=\diag(1,0,0)$, is a matching structure that is not interchangeable. Since there are no non-zero perfect Lie algebras of dimension less than $3$, this is the smallest dimension of a perfect Lie algebra with such a structure.
\end{rem}

\subsection{Products determined by the centroid}

Let $L$ be perfect. If $\bullet$ is a center-valued product on $L$, then $L\bullet L=L^2\bullet L=\0$. Hence, a totally compatible product on $L$ is proper if and only if it is determined by some $\vf\in\Gamma(L)$. We now show that this is not always the case.

\begin{lem}\label{centroid-criterion}
	Let $L$ be perfect and $*\in\cT(L)$. Then $*$ is determined by an element of $\Gamma(L)$ if and only if for all $a_i,b_i\in L$
	\begin{align}\label{criterion}
		\sum_i[a_i,b_i]=0\Rightarrow\sum_i a_i*b_i=0.
	\end{align}
\end{lem}

\begin{proof}
	The ``only if'' part is obvious. If \cref{criterion} holds, then, as in the proof of \cref{centerless-main}, the linear map $\vf:L\to L$, such that $\vf(\sum_i[a_i,b_i])=\sum_i a_i*b_i$, is well defined and determines $*$. If $a=\sum_i[a_i,b_i]$ and $c\in L$, then by \cref{I} we have $\vf([a,c])=a*c=\sum_i[a_i*b_i,c]=[\vf(a),c]$, and by anti-commutativity $\vf([c,a])=[c,\vf(a)]$. Thus, $\vf\in\Gamma(L)$.
\end{proof}

\begin{exm}\label{ex-11}
	Let $\operatorname{char}K\ne 2$ and $S=\slt\ltimes\h_3$ be the $6$-dimensional Lie algebra with a basis $\{e,f,h,p,q,z\}$ and the products
	\begin{align*}
		&[e,f]=h,\ [h,e]=2e,\ [h,f]=-2f,\\
		&[h,p]=p,\ [h,q]=-q,\ [e,q]=p,\ [f,p]=q,\ [p,q]=z,
	\end{align*}
	where the remaining products of basis elements are zero (up to anti-commutativity). This is a subalgebra of the Lie algebra from \cref{exm-non-Lie-perfect}, and as in \cref{exm-non-Lie-perfect} one sees that it is perfect and $Z(S)=Kz$. Let $S_1$ and $S_2$ be two copies of $S$. We denote the copy of $x\in S$ in $S_i$ by $x_i$. Consider
	\begin{align*}
		L=(S_1\oplus S_2)/K(z_1-z_2),
	\end{align*}
	which is a perfect Lie algebra of dimension $11$. We identify $S_1$ and $S_2$ with their images in $L$, so that $L=S_1+S_2$, $[S_1,S_2]=\0$ and $S_1\cap S_2=Kz_1$, where $z_1=z_2$. Define the product $*$ on $L$ by
	\begin{align*}
		(a_1+b_2)*(c_1+d_2)=[a_1,c_1]
	\end{align*}
	for all $a,b,c,d\in S$. It is well defined because the component $a_1$ of $a_1+b_2$ is determined up to a multiple of $z_1$ and $z_1\in Z(L)$. For all $a,b,c,d,u,v\in S$ we have
	\begin{align*}
		[a_1+b_2,c_1+d_2]*(u_1+v_2)=([a_1,c_1]+[b_2,d_2])*(u_1+v_2)=[[a_1,c_1],u_1]=[[a_1,c_1],u_1+v_2],
	\end{align*}
	which is $[(a_1+b_2)*(c_1+d_2),u_1+v_2]$. So, \cref{I} holds, and thus $*\in\cI(L)=\cT(L)$ by \cref{int-is-tot}. However,
	\begin{align*}
		[p_1,q_1]-[p_2,q_2]=z_1-z_2=0,\text{ while }p_1*q_1-p_2*q_2=z_1\ne 0.
	\end{align*}
	By \cref{centroid-criterion} the structure $*$ is not determined by an element of $\Gamma(L)$.
\end{exm}

We will prove that in characteristic $0$ the dimension of $L$ in \cref{ex-11} is the smallest possible. In the next lemmas $K$ is an algebraically closed field of characteristic $0$, $L$ is a finite-dimensional perfect Lie algebra, $*\in\cT(L)$ and $\vf\in\Gamma(\ol L)$ is the corresponding map from \cref{perfect-main}.

\begin{lem}\label{two-eigenvalues}
	Assume that $\vf$ has at least two distinct eigenvalues. Then there are non-zero perfect ideals $M$ and $N$ of $L$ such that $L=M+N$, $[M,N]=M*N=\0$, $M\cap N\subseteq Z(L)$, $M*M\subseteq M$ and $N*N\subseteq N$.
\end{lem}

\begin{proof}
	For any eigenvalue $\lambda$ of $\vf$ the corresponding generalized eigenspace is an ideal of $\ol L$, because $(\vf-\lambda\,\id)^n([u,v])=[(\vf-\lambda\,\id)^n(u),v]$ for all $u,v\in\ol L$ and $n\ge 1$. Hence, $\ol L=U\oplus V$, where $U$ is the generalized eigenspace for one of the eigenvalues and $V$ is the sum of the remaining ones, so that $U$ and $V$ are non-zero $\vf$-invariant ideals. Clearly, $[U,V]\subseteq U\cap V=\0$. They are perfect, since $U\oplus V=\ol L=\ol L^2=U^2\oplus V^2$. Let $\widehat U$ and $\widehat V$ be the preimages of $U$ and $V$ in $L$ and put $M=\widehat U^2$, $N=\widehat V^2$. These are ideals of $L$. The image of $M$ in $\ol L$ is $U^2=U$, so $\widehat U=M+Z(L)$, whence $M=\widehat U^2=M^2$, and similarly $N=N^2$. Since $[U,V]=\0$, we have $[M,N]\subseteq Z(L)$, and then $[M,N]=[M^2,N]\subseteq[M,[M,N]]=\0$ by the Jacobi identity. Now, $L=\widehat U+\widehat V=M+N+Z(L)$ implies $L=L^2=M^2+N^2=M+N$. Consequently, an element of $M\cap N$ commutes with $N$ and $M$, i.e. $M\cap N\subseteq Z(L)$. Finally, let $a\in M$. If $b\in N$, then $\vf(\ol b)\in V$, so $a*b=\{\ol a,\vf(\ol b)\}\in[\widehat U,\widehat V]=[M,N]=\0$ by \cref{star-perfect}. If $b\in M$, then $\vf(\ol b)\in U$, so $a*b\in[\widehat U,\widehat U]=M$. Similarly, $N*N\subseteq N$.
\end{proof}

\begin{lem}\label{dim-11}
	Let $M$ and $N$ be as in \cref{two-eigenvalues}. If $M\cap N\ne\0$, then $\dim(L)\ge 11$.
\end{lem}

\begin{proof}
	We first show that
	\begin{align}\label{Z(M)=M-cap-Z(L)}
		Z(M)=M\cap Z(L)\ne\0.
	\end{align}
	The inclusion $M\cap Z(L)\subseteq Z(M)$ is obvious. Conversely, let $a\in Z(M)$. By \cref{two-eigenvalues} we have $L=M+N$ and $[M,N]=\0$, so $[a,L]\subseteq[a,M]+[a,N]=\0$, i.e. $a\in Z(L)$. This proves the equality in \cref{Z(M)=M-cap-Z(L)}. Furthermore, $M\cap N\subseteq Z(L)$ by \cref{two-eigenvalues}, so $\0\ne M\cap N\subseteq M\cap Z(L)=Z(M)$.

	Let $U=M/(M\cap Z(L))=M/Z(M)$. Since $M$ is perfect, $U$ is also perfect. Moreover, $U\ne\0$, since otherwise $M$ would be abelian, and then $M=M^2=\0$, a contradiction.

	We now prove that $U$ is not semisimple. Suppose that it is, and let $Q$ be the radical of $M$. The image of $Q$ under the natural epimorphism $M\to U$ is a solvable ideal of $U$, so it is zero, i.e. $Q\subseteq Z(M)$. On the other hand, $Z(M)$ is an abelian, and hence solvable, ideal of $M$, so $Z(M)\subseteq Q$. Thus, $Z(M)=Q$ is the radical of $M$, and the Levi decomposition of $M$ is a direct sum $M=\s\oplus Z(M)$. Then $M=M^2=\s$, so $Z(M)=\0$, a contradiction. Hence, $U=\s\ltimes R$, where $\s$ is semisimple and $R\ne\0$ is the radical of $U$. Since $U$ is perfect, then by \cref{nil-radical} we have $\s\ne\0$ and $\dim(R)\ge\dim(R/R^2)\ge 2$. Therefore, $\dim(U)\ge 3+2=5$. Similarly, $\dim(N/(N\cap Z(L)))\ge 5$. Since $\ol L$ is the direct sum of the images of $M$ and $N$, we conclude that $\dim(L)\ge 5+5+\dim(Z(L))\ge 11$.
\end{proof}

We now pass to the case where $\vf$ is nilpotent. Let $R$ be the radical of $L$ and $\s$ a Levi subalgebra of $L$, so that $L=\s\ltimes R$. The center $Z(L)$ is an abelian ideal of $L$, so $Z(L)\subseteq R$. Denote by $\ol R=R/Z(L)$ the image of $R$ in $\ol L$. It is a solvable ideal of $\ol L$, and $\ol L/\ol R\cong L/R\cong\s$ is semisimple. Hence, $\ol R$ is the radical of $\ol L$. Furthermore, $\s\cap Z(L)\subseteq\s\cap R=\0$, so the restriction of the natural epimorphism $L\to\ol L$, $a\mapsto\ol a$, to $\s$ is injective. Its image is a subalgebra of $\ol L$ isomorphic to $\s$. This subalgebra and $\ol R$ span $\ol L$, because $L=\s+R$, and their intersection is zero: if $x\in\s$ and $\ol x\in\ol R$, then $x\in R+Z(L)=R$, so $x=0$. Thus, the image of $\s$ is a Levi subalgebra of $\ol L$. From now on we identify $x\in\s$ with $\ol x\in\ol L$, so that $\ol L=\s\ltimes\ol R$.

\begin{lem}\label{nilpotent-vf}
	Let $\vf$ be nilpotent and non-zero. Then $\vf(\ol L)\subseteq\ol R$, and there is a simple ideal $\g$ of $\s$ such that $\g'=\vf(\g)$ is a $\g$-submodule of $\ol R$ isomorphic to the adjoint module.
\end{lem}

\begin{proof}
	Recall that $\vf\in\Gamma(\ol L)$, i.e.
	\begin{align}\label{vf-in-centroid}
		\vf([u,v])=[\vf(u),v]=[u,\vf(v)]
	\end{align}
	for all $u,v\in\ol L$. In particular, $\vf$ maps ideals of $\ol L$ to ideals of $\ol L$, and $\ker(\vf)$ is an ideal of $\ol L$.

	\textit{Step 1:} $\vf(\ol R)\subseteq\ol R$. As we have just observed, $\vf(\ol R)$ is an ideal of $\ol L$, so it suffices to show that it is solvable. Applying \cref{vf-in-centroid} several times, we have
	\begin{align*}
		[\vf^m(u),\vf^m(v)]=\vf^{2m}([u,v])
	\end{align*}
	for all $u,v\in\ol L$ and $m\ge 1$. Let $D_0=\ol R$ and $D_{i+1}=[D_i,D_i]$ for all $i\ge 0$. Then $[\vf(D_0),\vf(D_0)]=\vf^2(D_1)$, $[\vf^2(D_1),\vf^2(D_1)]=\vf^4(D_2)$ and so on. Hence, the $i$-th term of the derived series of $\vf(\ol R)$ is $\vf^{2^i}(D_i)$. Since $\ol R$ is solvable, $D_i=\0$ for some $i$, and thus $\vf(\ol R)$ is solvable. Being a solvable ideal of $\ol L$, it is contained in the radical $\ol R$.

	\textit{Step 2:} $\vf(\ol L)\subseteq\ol R$. Denote $T=\ol L/\ol R$. By Step 1 the linear map
	\begin{align*}
		\theta:T\to T,\ \theta(u+\ol R)=\vf(u)+\ol R,
	\end{align*}
	is well defined. It follows from \cref{vf-in-centroid} that $\theta\in\Gamma(T)$, and $\theta$ is nilpotent, because $\vf$ is. We need to prove that $\theta=0$. Since $T$ is semisimple, it is a direct sum of simple ideals, so it suffices to show that $\theta(\mathfrak a)=\0$ for any simple ideal $\mathfrak a$ of $T$. We have $\mathfrak a=[\mathfrak a,\mathfrak a]$, whence
	\begin{align*}
		\theta(\mathfrak a)=\theta([\mathfrak a,\mathfrak a])=[\theta(\mathfrak a),\mathfrak a]\subseteq\mathfrak a.
	\end{align*}
	So, $\theta$ restricts to a nilpotent linear map $\mathfrak a\to\mathfrak a$, whose kernel is non-zero, since a nilpotent map on a non-zero space is not injective. This kernel is an ideal of $\mathfrak a$, because $\theta([x,y])=[\theta(x),y]=0$ for all $x\in\mathfrak a$ with $\theta(x)=0$ and $y\in\mathfrak a$. As $\mathfrak a$ is simple, the kernel coincides with $\mathfrak a$, i.e. $\theta(\mathfrak a)=\0$.

	\textit{Step 3:} $\vf(\g)\ne\0$ for some simple ideal $\g$ of $\s$. Since $\s$ is the direct sum of its simple ideals, we only need to prove that $\vf(\s)\ne\0$. Assume that $\vf(\s)=\0$, i.e. $\s\subseteq\ker(\vf)$. Then $\ol L=\s+\ol R=\ker(\vf)+\ol R$, so
	\begin{align*}
		\ol L/\ker(\vf)\cong\ol R/(\ol R\cap\ker(\vf)).
	\end{align*}
	The right-hand side is solvable as a quotient of the solvable Lie algebra $\ol R$. On the other hand, $\ol L$ is perfect by \cref{gruen}, so its quotient $\ol L/\ker(\vf)$ is also perfect. But a Lie algebra that is both solvable and perfect is zero. Hence, $\ker(\vf)=\ol L$, i.e. $\vf=0$, a contradiction.

	\textit{Step 4:} $\g'=\vf(\g)$ is a $\g$-submodule of $\ol R$ isomorphic to the adjoint module. By Step 2 we have $\g'\subseteq\ol R$. The ideal $\ol R$ is a $\g$-module via $x\cdot u=[x,u]$ for all $x\in\g$ and $u\in\ol R$. By \cref{vf-in-centroid}
	\begin{align*}
		\vf([x,y])=[x,\vf(y)]=x\cdot\vf(y)
	\end{align*}
	for all $x,y\in\g$. This means that the restriction $\vf|_\g:\g\to\ol R$ is a homomorphism of $\g$-modules, where $\g$ is considered as the adjoint module. Therefore, its image $\g'$ is a submodule of $\ol R$. The kernel of $\vf|_\g$ is a submodule of the adjoint module, i.e. an ideal of $\g$. It is different from $\g$ by Step 3, so it is zero, because $\g$ is simple. Thus, $\vf|_\g$ is an isomorphism of $\g$-modules between $\g$ and $\g'$.
\end{proof}

We now describe the products $\{u,v\}$ for $u,v\in\ol R$. Since $[\s,Z(L)]=\0$, the center $Z(L)$ is a (trivial) $\s$-submodule of $R$. By Weyl's theorem it has a complement, i.e. there is an $\s$-submodule $R_0$ of $R$ such that $R=R_0\oplus Z(L)$. The map $a\mapsto\ol a$ restricts to an isomorphism of $\s$-modules $R_0\to\ol R$. For any $u\in\ol R$ denote by $u_0$ the element of $R_0$ which is mapped to $u$ under this isomorphism. In particular,
\begin{align}\label{u_0-module}
	[x,u_0]=[x,u]_0
\end{align}
for all $x\in\s$ and $u\in\ol R$. Let $u,v\in\ol R$. Then $\{u,v\}=[u_0,v_0]$ by the definition of $\{\cdot,\cdot\}$, and this element belongs to $R=R_0\oplus Z(L)$. Its image in $\ol R$ is $[u,v]$, so its component in $R_0$ is $[u,v]_0$. Denoting its component in $Z(L)$ by $\psi(u,v)$, we have
\begin{align}\label{psi-0}
	\{u,v\}=[u_0,v_0]=[u,v]_0+\psi(u,v).
\end{align}
From now on we identify $R_0$ with $\ol R$ by means of $u_0\mapsto u$, so that \cref{psi-0} becomes
\begin{align}\label{psi}
	\{u,v\}=[u,v]+\psi(u,v),
\end{align}
where $[u,v]\in\ol R$ is the product in $\ol L$ and $\psi:\ol R\times\ol R\to Z(L)$ is a bilinear map. It is alternating, because $\{u,u\}=0$ and $[u,u]=0$.

The map $\psi$ is $\s$-invariant, i.e.
\begin{align}\label{psi-invariant}
	\psi([x,u],v)+\psi(u,[x,v])=0
\end{align}
for all $x\in\s$ and $u,v\in\ol R$. Indeed, by the Jacobi identity in $L$ and \cref{u_0-module} we have
\begin{align*}
	[x,[u_0,v_0]]=[[x,u_0],v_0]+[u_0,[x,v_0]]=[[x,u]_0,v_0]+[u_0,[x,v]_0].
\end{align*}
By \cref{psi-0} the component of the right-hand side in $Z(L)$ is $\psi([x,u],v)+\psi(u,[x,v])$. On the other hand, the left-hand side equals $[x,[u,v]_0]+[x,\psi(u,v)]=[x,[u,v]_0]$, which belongs to $R_0$, so its component in $Z(L)$ is zero.

Finally, $Z(L)$ is spanned by the values of $\psi$. To prove this, denote by $Z'\subseteq Z(L)$ the span of these values. Since $L=\s\oplus R_0\oplus Z(L)$ is perfect and $[Z(L),L]=\0$, we have
\begin{align*}
	L=[L,L]=[\s,\s]+[\s,R_0]+[R_0,R_0]\subseteq\s+R_0+Z',
\end{align*}
because $[\s,R_0]\subseteq R_0$ and $[R_0,R_0]\subseteq R_0+Z'$ by \cref{psi-0}. Hence, $Z'=Z(L)$. In particular, if $\psi=0$, then $Z(L)=\0$.

We will also need some facts on modules over $\slt=\spn_K\{e,f,h\}$, where $[e,f]=h$, $[h,e]=2e$ and $[h,f]=-2f$. All the modules below are finite-dimensional. We denote by $V_k$ the irreducible $\slt$-module of dimension $k+1$, i.e. of highest weight $k$, and by $\kappa$ the Killing form of $\slt$. In particular, $V_0$ is trivial and $V_2$ is the adjoint module. For all $m\ge n\ge 0$ we have
\begin{align}\label{sl2-modules}
	V_m\ot V_n\cong V_{m+n}\oplus V_{m+n-2}\oplus\dots\oplus V_{m-n}\text{ and }V_n\wedge V_n\cong V_{2n-2}\oplus V_{2n-6}\oplus\cdots,
\end{align}
where the last sum is over the non-negative indices. For example, $V_2\wedge V_2\cong V_2$, $V_1\wedge V_1\cong V_0$ and $V_2\ot V_1\cong V_3\oplus V_1$.

Let us recall how \cref{sl2-modules} is proved. The eigenvalues of $h$ on $V_k$ are $k,k-2,\dots,-k$, each of multiplicity $1$ (see~\cite[Theorem 7.2]{Humphreys}). So, if $d_i$ is the multiplicity of the eigenvalue $i$ of $h$ on an $\slt$-module $U$, then for any $k\ge 0$ the number of the summands $V_k$ in the decomposition of $U$ into irreducible modules is $d_k-d_{k+2}$. Let $v_0,\dots,v_n$ be a basis of $V_n$ such that $h\cdot v_i=(n-2i)v_i$, and let $w_0,\dots,w_m$ be a similar basis of $V_m$. The eigenvalue $m+n-2s\ge 0$ of $h$ on $V_m\ot V_n$ corresponds to the elements $w_i\ot v_j$ with $i+j=s$. Since $s\le m$, their number is $s+1$ for $s\le n$ and $n+1$ for $s\ge n$. Hence, $V_{m+n-2s}$ occurs once for $0\le s\le n$ and does not occur for $s>n$. Similarly, the eigenvalue $2n-2s\ge 0$ of $h$ on $V_n\wedge V_n$ corresponds to the elements $v_i\wedge v_j$ with $i<j$ and $i+j=s$. Since $s\le n$, their number is $\lfloor\frac{s+1}2\rfloor$. It is greater by $1$ than the number for $s-1$, if $s$ is odd, and equal to it, if $s$ is even. Hence, $V_{2n-2s}$ occurs once for odd $s$ and does not occur for even $s$.

We will often use Schur's lemma: the image of an irreducible module under a homomorphism is either zero or isomorphic to this module, and any endomorphism of $V_k$ is a scalar.

Now, let $U$ and $U'$ be $\slt$-modules and $Z$ a trivial $\slt$-module. A bilinear map $\beta:U\times U'\to Z$ is \textit{invariant}, if $\beta(x\cdot u,u')+\beta(u,x\cdot u')=0$ for all $x\in\slt$, $u\in U$ and $u'\in U'$. This is the same as a homomorphism of $\slt$-modules $U\ot U'\to Z$. By Schur's lemma such a homomorphism is zero on all the non-trivial irreducible submodules of $U\ot U'$. By \cref{sl2-modules} the module $V_m\ot V_n$ has a trivial irreducible summand only for $m=n$, and in this case the summand is unique. We thus obtain the following two facts.
\begin{enumerate}
	\item\label{no-invariant-maps} If $m\ne n$, then any invariant bilinear map $V_m\times V_n\to Z$ is zero.
	\item\label{invariant-on-V2} The invariant bilinear forms $V_2\times V_2\to K$ form a $1$-dimensional space. As $\kappa$ is a non-zero invariant form on the adjoint module $V_2$, they are exactly the multiples of $\kappa$. In particular, they are symmetric. Consequently, any alternating invariant bilinear map $V_2\times V_2\to Z$ is zero, because its coordinates with respect to a basis of $Z$ are both alternating and symmetric, and $\operatorname{char}K=0$.
\end{enumerate}

\begin{lem}\label{radical-dim-le-10}
	Let $\vf$ be nilpotent and non-zero, $Z(L)\ne\0$ and $\dim(L)\le 10$. Then $\s=\g\cong\slt$ and $\ol R=\g'\oplus M$, where $M$ is isomorphic to $V_0^k$ with $1\le k\le 3$, $V_1\oplus V_0$, $V_1$ or $V_2$.
\end{lem}

\begin{proof}
	By \cref{nilpotent-vf} we have $2\dim(\g)\le\dim(\ol L)\le 9$, because $\g\cap\g'\subseteq\s\cap\ol R=\0$. So, $\dim(\g)\le 4$, and thus $\g\cong\slt$. If $\ol R=\g'$, then $\psi$ is zero as an alternating invariant map on $V_2$, whence $Z(L)=\0$, a contradiction. Thus, $\dim(\ol R)>3$. It follows that $\dim(\s)\le 9-4<6$, so $\s=\g$ and $\ol R=\g'\oplus M$, where $1\le\dim(M)\le 9-6=3$. It remains to list the $\slt$-modules of dimension at most $3$.
\end{proof}

\begin{lem}\label{M-is-V1}
	Under the conditions of \cref{radical-dim-le-10} we have $M\cong V_1$.
\end{lem}

\begin{proof}
	By \cref{radical-dim-le-10} we have $\ol L=\g\ltimes\ol R$ and $\ol R=\g'\oplus M$, where $\g\cong\slt$ and $\g'\cong V_2$ as $\g$-modules. We will show that all the possibilities for $M$ listed in \cref{radical-dim-le-10}, except $M\cong V_1$, lead to a contradiction. We will use the following facts.
	\begin{itemize}
		\item The Lie algebra $\ol L$ is perfect and centerless by \cref{gruen}. So, by \cref{nil-radical} applied to $\ol L$ the ideal $\ol R$ is nilpotent, and the $\g$-module $\ol R/\ol R^2$ has no non-zero trivial submodules.
		\item If $I$ is a non-zero ideal of $\ol L$ contained in $\ol R$, then $[\ol R,I]$ is a proper subspace of $I$. Otherwise, $I=[\ol R,I]=[\ol R,[\ol R,I]]=\dots$, which contradicts the nilpotency of $\ol R$. In particular, $\ol R^2\ne\ol R$.
		\item If $A$ and $B$ are $\g$-submodules of $\ol R$, then the map $A\ot B\to[A,B]$, $u\ot v\mapsto[u,v]$, is a surjective homomorphism of $\g$-modules, because $[x,[u,v]]=[[x,u],v]+[u,[x,v]]$ for all $x\in\g$. For $A=B$ it induces a surjective homomorphism $A\wedge A\to[A,A]$.
	\end{itemize}

	\textit{Case 1:} $M\cong V_0^k$, where $1\le k\le 3$. We first show that $\ol R^2=M$. The image of $M$ in $\ol R/\ol R^2$ is a trivial submodule, so it is zero, i.e. $M\subseteq\ol R^2$. Hence, $\ol R^2/M$ is a proper submodule of $\ol R/M\cong\g'\cong V_2$. Since $V_2$ is irreducible, $\ol R^2/M=\0$, i.e. $\ol R^2=M$.

	The space $[\g',\g']$ is a homomorphic image of $V_2\wedge V_2\cong V_2$, so it is either zero or isomorphic to $V_2$. But it is contained in the trivial module $\ol R^2=M$, so $[\g',\g']=\0$. Similarly, $[\g',M]$ is a homomorphic image of $V_2\ot V_0^k\cong V_2^k$ contained in the trivial module $M$, so $[\g',M]=\0$ by Schur's lemma. Consequently,
	\begin{align*}
		M=\ol R^2=[\g'+M,\g'+M]=[M,M]\subseteq[\ol R,M].
	\end{align*}
	Since $M$ is a non-zero ideal of $\ol L$, this contradicts the second fact above.

	\textit{Case 2:} $M\cong V_1\oplus V_0$. Let $t$ be a non-zero element of the trivial submodule of $M$, i.e. $[\g,t]=\0$. Consider the linear map $\theta:\ol R\to\ol R$, $\theta(u)=[t,u]$. For all $x\in\g$ and $u\in\ol R$ by the Jacobi identity
	\begin{align*}
		[x,\theta(u)]=[x,[t,u]]=[[x,t],u]+[t,[x,u]]=[t,[x,u]]=\theta([x,u]),
	\end{align*}
	so $\theta$ is an endomorphism of the $\g$-module $\ol R\cong V_2\oplus V_1\oplus V_0$. The three summands are irreducible and pairwise non-isomorphic. So, by Schur's lemma $\theta$ maps each of them to itself and acts on it as a scalar. On the other hand, $\theta$ is nilpotent, because $\ol R$ is a nilpotent Lie algebra. Hence, all the three scalars are zero, i.e. $\theta=0$. Thus, $[t,\ol R]=\0$. Together with $[t,\g]=\0$ this means that $t\in Z(\ol L)$, which contradicts the fact that $\ol L$ is centerless.

	\textit{Case 3:} $M\cong V_2$ and $\ol R^2\ne\0$. We have $\ol R\cong V_2\oplus V_2$, so any submodule of $\ol R$ different from $\0$ and $\ol R$ is isomorphic to $V_2$. In particular, $\ol R^2\cong V_2$, because $\ol R^2\ne\ol R$. Furthermore, $[\ol R,\ol R^2]$ is a proper submodule of the irreducible module $\ol R^2$, so
	\begin{align}\label{R-R^2-zero}
		[\ol R,\ol R^2]=\0.
	\end{align}

	We now choose convenient notations for the elements of $\ol R$. By Weyl's theorem $\ol R=C\oplus\ol R^2$ for some submodule $C\cong V_2$. As $\g\cong V_2$ too, there is an isomorphism of $\g$-modules $\g\to C$, which we denote by $x\mapsto x'$. By \cref{R-R^2-zero} we have $\ol R^2=[C+\ol R^2,C+\ol R^2]=[C,C]$, so the map
	\begin{align*}
		\g\wedge\g\to\ol R^2,\ x\wedge y\mapsto[x',y'],
	\end{align*}
	is a surjective homomorphism of $\g$-modules. It is an isomorphism, since $\dim(\g\wedge\g)=3=\dim(\ol R^2)$. For the same reason the map $\g\wedge\g\to\g$, $x\wedge y\mapsto[x,y]$, is an isomorphism of $\g$-modules. Composing the inverse of the second isomorphism with the first one, we obtain an isomorphism of $\g$-modules $\g\to\ol R^2$, which we denote by $x\mapsto x''$. By construction
	\begin{align}\label{commutator-x'-y'}
		[x',y']=[x,y]''
	\end{align}
	for all $x,y\in\g$. Thus, $C=\{x':x\in\g\}$ and $\ol R^2=\{x'':x\in\g\}$.

	Let us find $\psi$. Since $x\mapsto x'$ and $x\mapsto x''$ are homomorphisms of $\g$-modules, it follows from \cref{psi-invariant} that the bilinear maps $\g\times\g\to Z(L)$ sending $(x,y)$ to $\psi(x',y')$, $\psi(x'',y'')$ and $\psi(x'',y')$ are invariant. The first two of them are alternating, so they are zero by fact \cref{invariant-on-V2} before \cref{radical-dim-le-10}. By the same fact all the coordinates of the third one with respect to a basis of $Z(L)$ are multiples of the Killing form $\kappa$ of $\g$. So, there is $c\in Z(L)$ such that
	\begin{align}\label{psi-kappa}
		\psi(x',y')=\psi(x'',y'')=0\text{ and }\psi(x'',y')=\kappa(x,y)c
	\end{align}
	for all $x,y\in\g$. We are going to prove that $c=0$. Let $x,y,w\in\g$. Recall that the product of $u,v\in\ol R=R_0$ in $L$ is $\{u,v\}=[u,v]+\psi(u,v)$. By \cref{commutator-x'-y'} and \cref{psi-kappa} the product of $x'$ and $y'$ in $L$ is $\{x',y'\}=[x,y]''$. By \cref{R-R^2-zero} and \cref{psi-kappa} the product of this element and $w'$ in $L$ is
	\begin{align*}
		\{[x,y]'',w'\}=[[x,y]'',w']+\psi([x,y]'',w')=\kappa([x,y],w)c.
	\end{align*}
	Hence, the Jacobi identity in $L$ for $x',y',w'$ becomes
	\begin{align*}
		0=\kappa([x,y],w)c+\kappa([y,w],x)c+\kappa([w,x],y)c=3\kappa([x,y],w)c,
	\end{align*}
	because $\kappa([x,y],w)=\kappa(x,[y,w])=\kappa([y,w],x)$, and similarly $\kappa([y,w],x)=\kappa([w,x],y)$. Taking $x=e$, $y=f$ and $w=h$, we have $\kappa([x,y],w)=\kappa(h,h)=8$, so $24c=0$, i.e. $c=0$. Then $\psi=0$ by \cref{psi-kappa}, because $\ol R=C\oplus\ol R^2$. But $Z(L)$ is spanned by the values of $\psi$, so $Z(L)=\0$, a contradiction.

	\textit{Case 4:} $M\cong V_2$ and $\ol R^2=\0$. We first show that $\vf(\ol R)=\0$. Let $x\in\g$ and $u\in\ol R$. Since $\vf(x)\in\g'\subseteq\ol R$, by \cref{vf-in-centroid} we have
	\begin{align*}
		\vf([x,u])=[\vf(x),u]\in[\ol R,\ol R]=\ol R^2=\0.
	\end{align*}
	But $\ol R\cong V_2\oplus V_2$ has no non-zero trivial submodules, so $\ol R=[\g,\ol R]$ by \cref{U=U^S+SU}. Thus, $\vf(\ol R)=\0$.

	We now prove that $\psi=0$. Since $\ol R=\g'\oplus M$, it suffices to show that $\psi$ is zero on $\g'\times\g'$, $M\times M$ and $\g'\times M$. The first two restrictions are alternating invariant bilinear maps, and $\g'\cong M\cong V_2$, so they are zero by fact \cref{invariant-on-V2} before \cref{radical-dim-le-10}. Now, let $u\in\g'$ and $v\in M$. Then $u=\vf(x)$ for some $x\in\g$. Since $[u,v]\in\ol R^2=\0$, by \cref{psi} and \cref{vf-symmetric} we have
	\begin{align*}
		\psi(u,v)=\{u,v\}=\{\vf(x),v\}=\{x,\vf(v)\}=0,
	\end{align*}
	because $\vf(v)\in\vf(\ol R)=\0$. So, $\psi=0$, and again $Z(L)=\0$, a contradiction.

	Thus, the only remaining possibility is $M\cong V_1$.
\end{proof}

\begin{lem}\label{V2-determined}
	Under the conditions of \cref{radical-dim-le-10} the product $*$ is determined by an element of $\Gamma(L)$.
\end{lem}

\begin{proof}
	By \cref{radical-dim-le-10,M-is-V1} we have $\ol L=\g\ltimes\ol R$ and $\ol R=\g'\oplus M$, where $\g\cong\slt$, $\g'=\vf(\g)\cong V_2$ and $M\cong V_1$ as $\g$-modules. Since $V_2\not\cong V_1$, by Schur's lemma $\g'$ is the only submodule of $\ol R$ isomorphic to $V_2$, and $M$ is the only submodule of $\ol R$ isomorphic to $V_1$. As in the proof of \cref{M-is-V1}, $\ol R$ is nilpotent, and for any submodules $A$ and $B$ of $\ol R$ the space $[A,B]$ is a homomorphic image of $A\ot B$, and $[A,A]$ is a homomorphic image of $A\wedge A$.

	\textit{Step 1:} $[\g',\ol R]=\0$. By \cref{sl2-modules} the space $[\g',\g']$ is a homomorphic image of $V_2\wedge V_2\cong V_2$. So, it is either zero or a submodule of $\ol R$ isomorphic to $V_2$, i.e. $[\g',\g']\in\{\0,\g'\}$. But $[\g',\g']=\g'$ is impossible, since otherwise $\g'$ would be a non-zero perfect subalgebra of the nilpotent Lie algebra $\ol R$. Hence, $[\g',\g']=\0$. Similarly, $[\g',M]$ is a homomorphic image of $V_2\ot V_1\cong V_3\oplus V_1$. The image of $V_3$ is zero, because $\ol R$ has no submodules isomorphic to $V_3$, and the image of $V_1$ is either zero or $M$. So, $[\g',M]\in\{\0,M\}$. If $[\g',M]=M$, then $M=[\g',[\g',M]]=[\g',[\g',[\g',M]]]=\dots$, which contradicts the nilpotency of $\ol R$. Hence, $[\g',M]=\0$.

	\textit{Step 2:} $\{\g',\ol R\}=\0$. By Step 1 and \cref{psi} we have $\{u,v\}=\psi(u,v)$ for all $u\in\g'$ and $v\in\ol R$, so we need to prove that $\psi$ is zero on $\g'\times\g'$ and $\g'\times M$. The restriction of $\psi$ to $\g'\times\g'$ is an alternating invariant bilinear map, and $\g'\cong V_2$, so it is zero by fact \cref{invariant-on-V2} before \cref{radical-dim-le-10}. The restriction of $\psi$ to $\g'\times M$ is an invariant bilinear map, where $\g'\cong V_2$ and $M\cong V_1$, so it is zero by fact \cref{no-invariant-maps} before \cref{radical-dim-le-10}.

	\textit{Step 3:} $\vf(\ol R)=\0$. We have $\vf(\ol R)\subseteq\ol R$ by \cref{nilpotent-vf}, and $\vf([x,u])=[x,\vf(u)]$ for all $x\in\g$ and $u\in\ol R$ by \cref{vf-in-centroid}. So, the restriction of $\vf$ to $\ol R$ is an endomorphism of the $\g$-module $\ol R=\g'\oplus M$. By Schur's lemma it maps each of the submodules $\g'$ and $M$ to itself and acts on it as a scalar. Both of the scalars are zero, because $\vf$ is nilpotent.

	\textit{Step 4:} the definition of $\widehat\vf$. Since $\s=\g$, we have $L=\g\oplus R$ as a vector space. Recall that $R=R_0\oplus Z(L)$ and that $u_0\in R_0$ is the preimage of $u\in\ol R$. For any $y\in\g$ we have $\vf(y)\in\g'\subseteq\ol R$, so we can define the linear map $\widehat\vf:L\to L$ by
	\begin{align*}
		\widehat\vf(y+r)=\vf(y)_0
	\end{align*}
	for all $y\in\g$ and $r\in R$. In particular, $\widehat\vf(R)=\0$. We are going to prove that
	\begin{align}\label{star-hat-vf}
		a*b=\widehat\vf([a,b])
	\end{align}
	for all $a,b\in L$. Both sides of \cref{star-hat-vf} are bilinear and anti-commutative, so it suffices to consider the following cases. Recall that $a*b=\{\ol a,\vf(\ol b)\}$ by \cref{star-perfect}, and that $x\in\g$ is identified with $\ol x\in\ol L$.
	\begin{itemize}
		\item Let $a=x\in\g$ and $b=y\in\g$. The element $\vf(y)_0\in L$ is a preimage of $\vf(y)\in\ol L$, so $x*y=\{x,\vf(y)\}=[x,\vf(y)_0]$ by the definition of $\{\cdot,\cdot\}$. Using \cref{u_0-module} and \cref{vf-in-centroid}, we obtain
		\begin{align*}
			x*y=[x,\vf(y)_0]=[x,\vf(y)]_0=\vf([x,y])_0=\widehat\vf([x,y]).
		\end{align*}
		\item Let $a=u\in R$ and $b=x\in\g$. Then $u*x=\{\ol u,\vf(x)\}\in\{\ol R,\g'\}=\0$ by Step 2. On the other hand, $[u,x]\in R$, so $\widehat\vf([u,x])=0$.
		\item Let $a=u\in R$ and $b=v\in R$. Then $\vf(\ol v)=0$ by Step 3, so $u*v=\{\ol u,\vf(\ol v)\}=0$. On the other hand, $[u,v]\in R$, so $\widehat\vf([u,v])=0$.
	\end{itemize}
	Thus, \cref{star-hat-vf} holds. Now, if $\sum_i[a_i,b_i]=0$ for some $a_i,b_i\in L$, then $\sum_i a_i*b_i=\widehat\vf\left(\sum_i[a_i,b_i]\right)=0$, i.e. \cref{criterion} is satisfied. By \cref{centroid-criterion} the product $*$ is determined by an element of $\Gamma(L)$.
\end{proof}

\begin{prop}\label{min-centroid-perfect}
	Let $\operatorname{char}K=0$ and $L$ be a perfect Lie algebra with $\dim(L)\le 10$. Then any totally compatible product on $L$ is determined by an element of $\Gamma(L)$.
\end{prop}

\begin{proof}
	Condition \cref{criterion} means that the kernel of the linear map $L\ot L\to L$ induced by $[\cdot,\cdot]$ is contained in the kernel of the one induced by $*$. This does not depend on extensions of the field, so we may assume that $K$ is algebraically closed. We use induction on $\dim(L)$. Let $*\in\cT(L)$ and $\vf\in\Gamma(\ol L)$ be the corresponding map. If $Z(L)=\0$, then the statement follows from \cref{centerless-main}. So, let $Z(L)\ne\0$.

	\textit{Case 1:} $\vf$ has at least two distinct eigenvalues. Let $M$ and $N$ be as in \cref{two-eigenvalues}. By \cref{dim-11} we have $M\cap N=\0$, so $L=M\oplus N$. By the induction hypothesis the restrictions of $*$ to $M$ and $N$ are determined by elements of $\Gamma(M)$ and $\Gamma(N)$. Since $[M,N]=M*N=\0$, then $*$ is determined by the direct sum of these elements, which belongs to $\Gamma(L)$.

	\textit{Case 2:} $\vf$ has only one eigenvalue $\lambda$. Replacing $*$ by $*-\lambda[\cdot,\cdot]$, which corresponds to $\vf-\lambda\,\id$, we may assume that $\vf$ is nilpotent. If $\vf=0$, then $*=0$. Otherwise, the result follows from \cref{V2-determined}.
\end{proof}

\subsection{Perfect centerless Lie algebras}

\begin{cor}\label{perfect-centerless}
	Let $L$ be a perfect centerless Lie algebra and $*$ an anti-commutative product on $L$. Then the following are equivalent:
	\begin{enumerate}
		\item\label{pc-int} $*$ is interchangeable;
		\item\label{pc-tot} $*$ is totally compatible;
		\item\label{pc-centroid} $*$ is determined by an element of $\Gamma(L)$.
	\end{enumerate}
	In this case $*$ is a Lie bracket. In particular, if $\Gamma(L)=K\,\id$, then $\cI(L)=\cT(L)=K[\cdot,\cdot]$.
\end{cor}

\begin{proof}
	This follows from \cref{centerless-main}, since $\Hom_L(L,L)=\Gamma(L)$.
\end{proof}

So, for a perfect centerless Lie algebra $L$ we have $\cI(L)=\cT(L)\subseteq\cM(L)$. By \cref{rem-dim-3} the inclusion may be strict, and the smallest dimension in which it is strict is $3$. For matching products we have the following.

\begin{cor}\label{perfect-centerless-matching}
	Let $L$ be a perfect centerless Lie algebra with $H^2(L,K)=\0$. Then the matching products on $L$ are exactly the products $a*b=N([a,b])$, where $N:L\to L$ is a linear map satisfying \cref{N-condition}. All of them are Lie brackets, and such a product is interchangeable if and only if $N\in\Gamma(L)$.
\end{cor}
\begin{proof}
	A consequence of \cref{N-product-lemma,matching-H2}.
\end{proof}

Observe that by \cref{matching-semidirect} the same holds for $L=S\ltimes V$, although $H^2(L,K)$ may be non-zero in this case (see \cref{rem-H2-semidirect}). However, the condition $H^2(L,K)=\0$ cannot be omitted in general.

\begin{exm}\label{exm-11}
	Let $\operatorname{char}K=0$ and $L$ be the $11$-dimensional vector space with a basis
	\begin{align*}
		\{e,f,h,c_1,c_2,p,a_1,a_2,q,y_1,y_2\}
	\end{align*}
	and the products
	\begin{align*}
		&[e,f]=h,\ [h,e]=2e,\ [h,f]=-2f,\\
		&[h,x_1]=x_1,\ [h,x_2]=-x_2,\ [e,x_2]=x_1,\ [f,x_1]=x_2,\text{ where }x\in\{c,a,y\},\\
		&[c_1,c_2]=p,\ [c_1,a_2]=q,\ [c_2,a_1]=-q,\ [c_i,q]=y_i,\ [a_i,p]=y_i,\text{ where }i\in\{1,2\},
	\end{align*}
	the remaining products of basis elements being zero (up to anti-commutativity).

	We will use the following notation. Let $S=\spn_K\{e,f,h\}\cong\slt$, $H=\spn_K\{c_1,c_2,p\}$, $A=\spn_K\{a_1,a_2,q,y_1,y_2\}$ and $R=H\oplus A$. For any $x\in\{c,a,y\}$ the space $\spn_K\{x_1,x_2\}$ is a copy of the natural $2$-dimensional $\slt$-module $V_1$, while $[S,p]=[S,q]=\0$. So, as an $S$-module
	\begin{align}\label{R-as-S-module}
		R=\spn_K\{c_1,c_2\}\oplus Kp\oplus\spn_K\{a_1,a_2\}\oplus Kq\oplus\spn_K\{y_1,y_2\}.
	\end{align}
	Moreover, let $\varepsilon_{12}=1$, $\varepsilon_{21}=-1$ and $\varepsilon_{11}=\varepsilon_{22}=0$. Then the non-zero products of the basis elements of $R$ can be written (up to anti-commutativity) as
	\begin{align}\label{R-products}
		[c_i,c_j]=\varepsilon_{ij}p,\ [c_i,a_j]=\varepsilon_{ij}q,\ [c_i,q]=y_i,\ [a_i,p]=y_i,\text{ where }i,j\in\{1,2\}.
	\end{align}

	\textit{$L$ is a Lie algebra.} The Jacobi identity holds on $S$, and for two elements of $S$ and one element of $R$ it means that $R$ is an $S$-module, which is true by \cref{R-as-S-module}. It remains to consider the triples with at least two elements of $R$.

	We first show that the Jacobi identity holds on $R$. By \cref{R-products} we have $[H,H]=Kp$, $[p,H]=\0$, $[H,A]\subseteq A$ and $[A,A]=\0$. So, for three elements of $H$ all the terms of the Jacobi identity are zero. The same is true, if at least two of the three elements belong to $A$, because then each term belongs to $[A,A]$ or to $[[A,A],R]$. For $u,v\in H$ and $b\in A$ the Jacobi identity becomes
	\begin{align*}
		[[u,v],b]=[u,[v,b]]-[v,[u,b]].
	\end{align*}
	Denote by $C_1$, $C_2$ and $P$ the linear maps $A\to A$ sending $b$ to $[c_1,b]$, $[c_2,b]$ and $[p,b]$, respectively. We need to verify that
	\begin{align}\label{A-is-H-module}
		P=C_1C_2-C_2C_1\text{ and }PC_i=C_iP\text{ for }i\in\{1,2\}.
	\end{align}
	By \cref{R-products} the maps $C_1$, $C_2$ and $P$ are given by the following table.
	\begin{center}
		\begin{tabular}{c|ccccc}
			& $a_1$ & $a_2$ & $q$ & $y_1$ & $y_2$\\
			\hline
			$C_1$ & $0$ & $q$ & $y_1$ & $0$ & $0$\\
			$C_2$ & $-q$ & $0$ & $y_2$ & $0$ & $0$\\
			$P$ & $-y_1$ & $-y_2$ & $0$ & $0$ & $0$
		\end{tabular}
	\end{center}
	Hence,
	\begin{align*}
		(C_1C_2-C_2C_1)(a_1)&=C_1(-q)-C_2(0)=-y_1=P(a_1),\\
		(C_1C_2-C_2C_1)(a_2)&=C_1(0)-C_2(q)=-y_2=P(a_2),
	\end{align*}
	and both $C_1C_2-C_2C_1$ and $P$ are zero on $q,y_1,y_2$. This proves the first equality of \cref{A-is-H-module}. Furthermore, the image of $C_i$ is contained in $\spn_K\{q,y_1,y_2\}$, which is annihilated by $P$, so $PC_i=0$. Similarly, the image of $P$ is $\spn_K\{y_1,y_2\}$, which is annihilated by $C_i$, so $C_iP=0$. Thus, \cref{A-is-H-module} holds, and $R$ is a Lie algebra.

	Finally, for $x\in S$ and $r,s\in R$ the Jacobi identity becomes
	\begin{align}\label{S-acts-by-derivations}
		[x,[r,s]]=[[x,r],s]+[r,[x,s]].
	\end{align}
	By linearity and anti-commutativity we may assume that each of the elements $r$ and $s$ belongs to one of the summands in \cref{R-as-S-module}. As these summands are $S$-invariant, both sides of \cref{S-acts-by-derivations} are zero, whenever the commutator of the two summands containing $r$ and $s$ is zero. By \cref{R-products} the following cases remain.
	\begin{itemize}
		\item Let $r=c_i$, and let $s=c_j$ or $s=a_j$. Then $[r,s]\in\{\varepsilon_{ij}p,\varepsilon_{ij}q\}$, so the left-hand side of \cref{S-acts-by-derivations} is zero. The numbers $\varepsilon_{ij}$ are the values of the determinant form $\varepsilon$ on the pairs of elements of the standard basis of $V_1$. This form is $S$-invariant, because $\varepsilon(x\cdot u,v)+\varepsilon(u,x\cdot v)=\operatorname{tr}(x)\varepsilon(u,v)=0$ for all $u,v\in V_1$, where $\operatorname{tr}(x)$ is the trace of $x$ on $V_1$. Hence, the right-hand side of \cref{S-acts-by-derivations} is also zero.
		\item Let $r=c_i$ and $s=q$. As $[x,q]=0$, equality \cref{S-acts-by-derivations} becomes $[x,y_i]=[[x,c_i],q]$. It holds, because the linear map $\spn_K\{c_1,c_2\}\to\spn_K\{y_1,y_2\}$, $c_i\mapsto[c_i,q]=y_i$, is a homomorphism of $S$-modules.
		\item Let $r=a_i$ and $s=p$. This case is similar to the previous one with the homomorphism $a_i\mapsto[a_i,p]=y_i$.
	\end{itemize}
	Thus, $L=S\ltimes R$ is a Lie algebra.

	\textit{$L$ is perfect.} We have $S=[S,S]\subseteq L^2$, $x_1=[h,x_1]\in L^2$ and $x_2=-[h,x_2]\in L^2$ for all $x\in\{c,a,y\}$, $p=[c_1,c_2]\in L^2$ and $q=[c_1,a_2]\in L^2$. So, $L^2=L$.

	\textit{$L$ is centerless.} Let $z\in Z(L)$. In particular, $[S,z]=\0$. As an $S$-module, $L$ is the direct sum of $S\cong V_2$ and the summands in \cref{R-as-S-module}, among which only $Kp$ and $Kq$ have non-zero elements commuting with $S$. Hence, $z=\alpha p+\beta q$ for some $\alpha,\beta\in K$. Since $[a_1,p]=y_1$, $[a_1,q]=0$, $[c_1,p]=0$ and $[c_1,q]=y_1$, we have $0=[a_1,z]=\alpha y_1$ and $0=[c_1,z]=\beta y_1$. So, $\alpha=\beta=0$, i.e. $z=0$.

	\textit{The product $*$.} Consider the anti-commutative multiplication $*$ on $L$, whose non-zero products of basis elements are (up to anti-commutativity)
	\begin{align}\label{star-dim-11}
		f*a_1=p,\ h*a_2=-p,\ a_1*a_2=-y_1.
	\end{align}
	We are going to show that $*\in\cM(L)$.

	Let us verify \cref{M1}. By \cref{star-dim-11} there are alternating bilinear forms $\omega_1$ and $\omega_2$ on $L$ such that
	\begin{align*}
		a*b=\omega_1(a,b)p-\omega_2(a,b)y_1
	\end{align*}
	for all $a,b\in L$. Namely, the only non-zero values of $\omega_1$ and $\omega_2$ on the pairs of basis elements are, up to the order, $\omega_1(f,a_1)=1$, $\omega_1(h,a_2)=-1$ and $\omega_2(a_1,a_2)=1$. By \cref{M1-cocycle} it suffices to prove that $\omega_1$ and $\omega_2$ are $2$-cocycles of $L$.

	Let $\xi\in L^*$ be such that $\xi(a_2)=1$ and $\xi$ is zero on the remaining basis elements. The only commutators of basis elements in which $a_2$ occurs are, up to the order, $[f,a_1]=a_2$ and $[h,a_2]=-a_2$. Hence, $\omega_1(a,b)=\xi([a,b])$ for all $a,b\in L$, so $\omega_1$ is a $2$-coboundary, and in particular a $2$-cocycle.

	The left-hand side of the cocycle identity $\cycsum\omega_2([a,b],c)=0$ is an alternating trilinear form, so we may assume that $a,b,c$ are distinct basis elements. If $\omega_2([a,b],c)\ne 0$, then $c\in\{a_1,a_2\}$, and $a_1$ or $a_2$ occurs in $[a,b]$. The latter is possible only if one of the elements $a,b$ belongs to $\{e,f,h\}$ and the other one to $\{a_1,a_2\}$. So, we only need to consider the triples $(x,a_1,a_2)$ with $x\in\{e,f,h\}$. As $[a_1,a_2]=0$, the cocycle identity for such a triple is
	\begin{align*}
		\omega_2([x,a_1],a_2)+\omega_2([a_2,x],a_1)=\omega_2([x,a_1],a_2)+\omega_2(a_1,[x,a_2])=0.
	\end{align*}
	It holds, because $\omega_2$ coincides on $\spn_K\{a_1,a_2\}\cong V_1$ with the $S$-invariant form $\varepsilon$ from above. Thus, $\omega_2$ is a $2$-cocycle, and \cref{M1} is proved.

	Let us verify \cref{M2}. By \cref{alternating} we may assume that $a,b,c$ are distinct basis elements. By the definition of $L$ the only non-zero commutators of $p$ and $y_1$ with basis elements are, up to anti-commutativity,
	\begin{align*}
		[p,a_1]=-y_1,\ [p,a_2]=-y_2,\ [y_1,h]=-y_1,\ [y_1,f]=-y_2.
	\end{align*}
	Hence, if $[a*b,c]\ne 0$, then by \cref{star-dim-11} we have, up to the order of $a$ and $b$, one of the following possibilities:
	\begin{itemize}
		\item $(a,b)=(f,a_1)$ and $c=a_2$;
		\item $(a,b)=(h,a_2)$ and $c=a_1$;
		\item $(a,b)=(a_1,a_2)$ and $c\in\{h,f\}$.
	\end{itemize}
	So, it suffices to consider the triples $(f,a_1,a_2)$ and $(h,a_2,a_1)$, for which we have
	\begin{align*}
		[f*a_1,a_2]+[a_1*a_2,f]+[a_2*f,a_1]&=[p,a_2]-[y_1,f]+0=-y_2+y_2=0,\\
		[h*a_2,a_1]+[a_2*a_1,h]+[a_1*h,a_2]&=-[p,a_1]+[y_1,h]+0=y_1-y_1=0.
	\end{align*}
	Thus, $*\in\cM(L)$.

	\textit{The product $*$ is not of the form $a*b=N([a,b])$.} Indeed, $[a_1,a_2]=0$, while $a_1*a_2=-y_1\ne 0$. Observe that $*$ is still a Lie bracket, because $L*L=\spn_K\{p,y_1\}$ and $p*L=y_1*L=\0$ by \cref{star-dim-11}, so that $(L*L)*L=\0$.
\end{exm}

\begin{rem}\label{dim(M(L))-and-dim-products-N([a_b])}
	A computer calculation shows that for the Lie algebra $L$ from \cref{exm-11} we have $\dim(\cM(L))=21$, while the products of the form $a*b=N([a,b])$ form a subspace of $\cM(L)$ of dimension $17$. Moreover, all the matching products on $L$ are Lie brackets.
\end{rem}

We are going to prove that $11$ is the smallest possible dimension in \cref{exm-11}. We begin with the following observation. For any $*\in\cM(L)$ and $x\in L$ define
\begin{align}\label{x-dot-star}
	a*_xb=[x,a*b]-[x,a]*b-a*[x,b]
\end{align}
for all $a,b\in L$. By \cref{M1} and \cref{M2} for $(x,a,b)$ we also have
\begin{align}
	a*_xb&=[x,a*b]-x*[a,b],\label{x-dot-M1}\\
	[x,a*b]&=[x*a,b]+[a,x*b].\label{x-dot-M2}
\end{align}

\begin{lem}\label{values-ideal}
	Let $L$ be a Lie algebra. Then $\cM(L)$ is an $L$-module via $x\cdot *=*_x$. Moreover, if $\sum_i[a_i,b_i]=0$ for some $a_i,b_i\in L$, then the map $\cM(L)\to L$, $*\mapsto\sum_i a_i*b_i$, is a homomorphism of $L$-modules. In particular, its image is an ideal of $L$.
\end{lem}
\begin{proof}
	We first show that the space of all bilinear products on $L$ is an $L$-module. For any bilinear product $*$ on $L$ and $x\in L$ define the product $*_x$ on $L$ by \cref{x-dot-star}. It is bilinear, and the map $(x,*)\mapsto *_x$ is linear in both $x$ and $*$. So, we only need to prove that $[x,y]\cdot *=x\cdot(y\cdot *)-y\cdot(x\cdot *)$, i.e. that
	\begin{align}\label{module-axiom}
		a*_{[x,y]}b=a(*_y)_xb-a(*_x)_yb
	\end{align}
	for all $x,y,a,b\in L$. Applying \cref{x-dot-star} first to $*_y$ and then to $*$, we have
	\begin{align*}
		a(*_y)_xb&=[x,a*_yb]-[x,a]*_yb-a*_y[x,b]\\
		&=[x,[y,a*b]]-[x,[y,a]*b]-[x,a*[y,b]]\\
		&\quad-[y,[x,a]*b]+[y,[x,a]]*b+[x,a]*[y,b]\\
		&\quad-[y,a*[x,b]]+[y,a]*[x,b]+a*[y,[x,b]].
	\end{align*}
	The sum $[x,[y,a]*b]+[y,[x,a]*b]$ does not change if we interchange $x$ and $y$, and the same is true for $[x,a*[y,b]]+[y,a*[x,b]]$ and $[x,a]*[y,b]+[y,a]*[x,b]$. Hence, all these terms cancel in the right-hand side of \cref{module-axiom}, which thus equals
	\begin{align*}
		&\big([x,[y,a*b]]-[y,[x,a*b]]\big)-\big([x,[y,a]]-[y,[x,a]]\big)*b-a*\big([x,[y,b]]-[y,[x,b]]\big)\\
		&\quad=[[x,y],a*b]-[[x,y],a]*b-a*[[x,y],b]=a*_{[x,y]}b
	\end{align*}
	by the Jacobi identity in $L$.

	It remains to show that $\cM(L)$ is a submodule of this module. Let $*\in\cM(L)$ and $x\in L$. Clearly, $*_x$ is anti-commutative. Let $F(a,b,c)$ and $F_x(a,b,c)$ be the left-hand sides of \cref{M1} for $*$ and $*_x$, respectively. Since $b\mapsto[x,b]$ is a derivation of $L$, we have
	\begin{align*}
		[a,b]*_xc&=[x,[a,b]*c]-[x,[a,b]]*c-[a,b]*[x,c]\\
		&=[x,[a,b]*c]-[[x,a],b]*c-[a,[x,b]]*c-[a,b]*[x,c].
	\end{align*}
	Taking the sum over the cyclic permutations of $a,b,c$, we obtain
	\begin{align*}
		F_x(a,b,c)=[x,F(a,b,c)]-F([x,a],b,c)-F(a,[x,b],c)-F(a,b,[x,c])=0.
	\end{align*}
	The same argument works for \cref{M2}, so $*_x\in\cM(L)$. The second statement follows from \cref{x-dot-M1}, because
	\begin{align*}
		\sum_i a_i*_xb_i=\left[x,\sum_i a_i*b_i\right]-x*\sum_i[a_i,b_i]=\left[x,\sum_i a_i*b_i\right].
	\end{align*}
\end{proof}

From now on until the end of the subsection $\operatorname{char}K=0$, and in the next three lemmas $K$ is also algebraically closed. As above, $V_k$ is the irreducible $\slt$-module of dimension $k+1$. We will need a more detailed description of $V_k$ (see~\cite[Lemma and Theorem 7.2]{Humphreys}, where the basis $\{\frac 1{j!}v_j:0\le j\le k\}$ is used): it has a basis $\{v_0,\dots,v_k\}$ such that
\begin{align}\label{V_k-basis}
	h\cdot v_j=(k-2j)v_j,\ f\cdot v_j=v_{j+1},\ e\cdot v_j=j(k-j+1)v_{j-1}
\end{align}
for all $0\le j\le k$, where $v_{-1}=v_{k+1}=0$. In particular, the eigenvalues of $h$ on $V_k$ are the integers $k,k-2,\dots,-k$. Moreover, since $j(k-j+1)\ne 0$ for $1\le j\le k$, it follows from \cref{V_k-basis} that
\begin{align}\label{V_k-kernels}
	\{v\in V_k:e\cdot v=0\}=Kv_0,\ \{v\in V_k:f\cdot v=0\}=Kv_k\text{ and }e\cdot V_k=\spn_K\{v_0,\dots,v_{k-1}\}.
\end{align}

Let $L=S\ltimes R$ be a finite-dimensional Lie algebra, where $S=\spn_K\{e,f,h\}\cong\slt$ with $[e,f]=h$, $[h,e]=2e$, $[h,f]=-2f$. We consider $L$ as an $S$-module via $x\cdot a=[x,a]$ for all $x\in S$ and $a\in L$. Denote
\begin{align*}
	L_i=\{a\in L:[h,a]=ia\}\text{ and }L^S=\{a\in L:[S,a]=\0\}
\end{align*}
for all $i\in\Z$. For example, $e\in L_2$, $h\in L_0$, $f\in L_{-2}$ and $L^S\subseteq L_0$. By the Jacobi identity $[L_i,L_j]\subseteq L_{i+j}$ for all $i,j\in\Z$. In particular, $[e,L_i]\subseteq L_{i+2}$ and $[f,L_i]\subseteq L_{i-2}$.

By Weyl's theorem
\begin{align*}
	L=U_1\oplus\dots\oplus U_l,
\end{align*}
where each $U_m$ is an $S$-submodule of $L$ isomorphic to $V_{k_m}$ for some $k_m\ge 0$. Each $U_m$ has a basis consisting of eigenvectors of $h$ with integer eigenvalues, so $L=\bigoplus_{i\in\Z}L_i$. We will use the following properties.
\begin{enumerate}
	\item\label{ker-e} If $a\in L_i$ is non-zero and $[e,a]=0$, then $i\ge 0$.
	\item\label{ker-f} If $a\in L_i$ is non-zero and $[f,a]=0$, then $i\le 0$.
	\item\label{ker-e-L_0} If $a\in L_0$ and $[e,a]=0$, then $a\in L^S$.
	\item\label{L-eL-ker-f} $L=[e,L]+\{a\in L:[f,a]=0\}$.
\end{enumerate}
To prove the first three of them, take $a\in L_i$ and write $a=a_1+\dots+a_l$, where $a_m\in U_m$. For any $x\in S$ the element $[x,a_m]$ is the component of $[x,a]$ in $U_m$. Hence, $[h,a_m]=ia_m$ for all $m$. Moreover, if $[e,a]=0$, then $[e,a_m]=0$ for all $m$, and similarly for $f$.

Let $[e,a]=0$ and $a_m\ne 0$ for some $m$. By \cref{V_k-kernels} the element $a_m$ corresponds to a multiple of $v_0\in V_{k_m}$, so its eigenvalue is $k_m$, i.e. $i=k_m\ge 0$. This proves \cref{ker-e}. If, moreover, $i=0$, then $k_m=0$, so $U_m\cong V_0$ is trivial and $a_m\in L^S$. Since this holds for all $m$ with $a_m\ne 0$, we have $a\in L^S$, which proves \cref{ker-e-L_0}.

Let $[f,a]=0$ and $a_m\ne 0$ for some $m$. By \cref{V_k-kernels} the element $a_m$ corresponds to a multiple of $v_{k_m}\in V_{k_m}$, whose eigenvalue is $-k_m$, so $i=-k_m\le 0$. This proves \cref{ker-f}.

Finally, by \cref{V_k-kernels} each $V_k$ is the sum of $e\cdot V_k=\spn_K\{v_0,\dots,v_{k-1}\}$ and $Kv_k=\{v\in V_k:f\cdot v=0\}$. Applying this to all $U_m$, we obtain \cref{L-eL-ker-f}.

\begin{lem}\label{highest-weight-product}
	Let $L=S\ltimes R$ be as above, perfect and such that $L_i=\0$ for all $i>2$. Let $n\in\{1,2\}$ and let $*\in\cM(L)$ be such that $*_e=0$ and $*_h=n*$. If $n=1$ or $L^S=\0$, then
	\begin{enumerate}
		\item\label{hw-e} $e*L=\0$ and $[e,L*L]=\0$;
		\item\label{hw-h} $h*L\subseteq L^S$.
	\end{enumerate}
\end{lem}
\begin{proof}
	The condition $*_h=n*$ implies that $L_i*L_j\subseteq L_{i+j+n}$ for all $i,j\in\Z$. Indeed, if $a\in L_i$ and $b\in L_j$, then $n(a*b)=[h,a*b]-(i+j)(a*b)$ by \cref{x-dot-star}.

	\cref{hw-e} Since $*_e=0$, by \cref{x-dot-M1} and \cref{x-dot-M2} we have $e*[a,b]=[e,a*b]=[e*a,b]+[a,e*b]$ for all $a,b\in L$. In particular, taking $a=h$ and $b\in L_i$, we obtain
	\begin{align*}
		i(e*b)=[e*h,b]+[h,e*b]=[e*h,b]+(i+n+2)(e*b).
	\end{align*}
	But $e*h\in L_{n+2}=\0$, so $(n+2)(e*b)=0$, i.e. $e*b=0$. Thus, $e*L=\0$, whence $[e,L*L]=e*[L,L]=\0$.

	\cref{hw-h} We first prove that $h*f=0$. We have $h*f\in L_{n-2}$ and $[e,h*f]=0$ by \cref{hw-e}. If $n=1$, then $h*f=0$, because $n-2<0$. If $n=2$, then $h*f\in L_0$, so $h*f\in L^S=\0$.

	Let $a\in L_i$. Using \cref{M1} with $(h,e,a)$ and $e*L=\0$, we have $h*[e,a]=2(e*a)+i(e*a)=0$. Hence, as $L=[e,L]+\{a\in L:[f,a]=0\}$, it remains to consider $a$ such that $[f,a]=0$, in which case $i\le 0$ (for a non-zero $a$). By \cref{M1} with $(h,f,a)$ we have
	\begin{align*}
		0=[h,f]*a+[f,a]*h+[a,h]*f=(i-2)(f*a),
	\end{align*}
	so $f*a=0$. Then \cref{M2} with $(h,f,a)$ becomes $0=[h*f,a]+[f*a,h]+[a*h,f]=[f,h*a]$. Since also $[e,h*a]=0$ by \cref{hw-e} and $h=[e,f]$, we conclude that $h*a\in L^S$.
\end{proof}

\begin{lem}\label{small-perfect-centerless}
	Let $K$ be algebraically closed and $L$ a perfect centerless Lie algebra of dimension at most $10$ with the Levi decomposition $L=S\ltimes R$. If $R$ is not abelian, then $S\cong\slt$, $L_i=\0$ for all $i>2$, and one of the following holds:
	\begin{enumerate}
		\item\label{small-no-inv} $L^S=\0$;
		\item\label{small-inv} $R=W\oplus Kt\oplus Y$ as an $S$-module, where $W\cong V_1$ or $W\cong V_1\oplus V_1$, $t\in L^S$, $Y\cong V_1$, $[W,W]=Kt$, $[t,W]=Y$ and $[Y,R]=\0$.
	\end{enumerate}
\end{lem}
\begin{proof}
	We use the notation $R^k$ and $W=R/R^2$ introduced after \cref{nil-radical}. Recall that any $1$-dimensional $S$-module is trivial. By \cref{nil-radical} we have $S\ne\0$, the ideal $R$ is nilpotent, and $W$ has no non-zero trivial submodules. Let $C$ be the last non-zero term of the series $R=R^1\supset R^2\supset\dots$. We will use the following facts.
	\begin{enumerate}[label=(\alph*)]
		\item\label{C-no-inv} The module $C$ has no non-zero trivial submodules, and $C\subseteq R^2$. Indeed, $[R,C]=\0$ by the choice of $C$. So, the elements of $C^S$ commute with both $S$ and $R$, i.e. $C^S\subseteq Z(L)=\0$. Since $R$ is not abelian, $R^2\ne\0$, and hence $C\subseteq R^2$.
		\item\label{dims-ge-2} We have $\dim(W)\ge 2$ and $\dim(R^2)\ge\dim(C)\ge 2$, because the non-zero modules $W$ and $C$ have no trivial submodules.
		\item\label{quotients} By \cref{quotients-Rk} the module $R^2/R^3$ is a quotient of $W\wedge W$, and $R^{k+1}/R^{k+2}$ is a quotient of $W\ot(R^k/R^{k+1})$ for all $k\ge 1$. If $R^k\ne\0$, then $R^k/R^{k+1}\ne\0$ by the nilpotency of $R$.
		\item\label{trivial-quotient} If $R^k\ne\0$ and the module $R^k/R^{k+1}$ is trivial, then $\dim(R^{k+1})\ge 2$. Indeed, if $R^{k+1}=\0$, then $C=R^k$ is a trivial module, which contradicts \cref{C-no-inv}. So, $R^{k+1}\ne\0$, whence $C\subseteq R^{k+1}$, and it remains to use \cref{dims-ge-2}.
		\item\label{L-as-module} By Weyl's theorem $L\cong S\oplus W\oplus(R^2/R^3)\oplus(R^3/R^4)\oplus\cdots$ as an $S$-module.
	\end{enumerate}

	\textit{Step 1:} $S\cong\slt$. By \cref{dims-ge-2} we have $\dim(R)=\dim(W)+\dim(R^2)\ge 4$, so $\dim(S)\le 6$. Since the dimension of a simple Lie algebra over $K$ is either $3$ or at least $8$, we have $\dim(S)\in\{3,6\}$. Assume that $\dim(S)=6$. Then $\dim(R)=4$ and $\dim(W)=\dim(R^2)=2$. Hence, $\dim(W\wedge W)=1$, so $\dim(R^2/R^3)=1$ by \cref{quotients}. Thus, the module $R^2/R^3$ is trivial, and $\dim(R^3)\ge 2$ by \cref{trivial-quotient}. But $\dim(R^3)=\dim(R^2)-1=1$, a contradiction. So, $\dim(S)=3$, i.e. $S\cong\slt$.

	It follows that $\dim(R)\le 7$. Since $\dim(R^2)\ge 2$, we have $2\le\dim(W)\le 5$.

	\textit{Step 2: the possible $S$-modules $R^k/R^{k+1}$.} We will prove that either $L^S=\0$ or
	\begin{align}\label{exceptional-series}
		W\in\{V_1,V_1\oplus V_1\},\ R^2/R^3\cong V_0,\ R^3\cong V_1\text{ and }R^4=\0,
	\end{align}
	where the first condition is up to isomorphism. The decompositions of $W\wedge W$ and $W\ot(R^k/R^{k+1})$ below follow from \cref{sl2-modules}.

	\textit{Case 1:} $\dim(W)=2$. Then $W\cong V_1$, because $W$ has no trivial submodules. Since $W\wedge W\cong V_0$, we have $R^2/R^3\cong V_0$ by \cref{quotients}. Then $R^3\ne\0$ by \cref{trivial-quotient}, so $R^3/R^4$ is a non-zero quotient of $W\ot V_0\cong V_1$, i.e. $R^3/R^4\cong V_1$. It follows that
	\begin{align*}
		\dim(R^4)=\dim(R)-\dim(W)-\dim(R^2/R^3)-\dim(R^3/R^4)\le 7-2-1-2=2.
	\end{align*}
	Assume that $R^4\ne\0$. Then $R^4/R^5$ is a non-zero quotient of $W\ot V_1\cong V_2\oplus V_0$ of dimension at most $2$, so $R^4/R^5\cong V_0$. By \cref{trivial-quotient} we have $\dim(R^5)\ge 2$. But $\dim(R^5)=\dim(R^4)-1\le 1$, a contradiction. Hence, $R^4=\0$ and $R^3\cong V_1$, so \cref{exceptional-series} holds.

	\textit{Case 2:} $\dim(W)=3$. The modules of dimension $3$ are $V_2$, $V_1\oplus V_0$ and $V_0^3$. Since $W$ has no trivial submodules, $W\cong V_2$. Then $W\wedge W\cong V_2$ is irreducible, so $R^2/R^3\cong V_2$ by \cref{quotients}, and $\dim(R^3)\le 7-3-3=1$. If $R^3\ne\0$, then $C\subseteq R^3$, which contradicts $\dim(C)\ge 2$. Hence, $R^3=\0$. By \cref{L-as-module} we have $L\cong V_2\oplus V_2\oplus V_2$, so $L^S=\0$.

	\textit{Case 3:} $\dim(W)=4$. Then $\dim(R^2)\le 3$. The modules of dimension $4$ without trivial submodules are $V_3$ and $V_1\oplus V_1$.

	\textit{Case 3.1:} $W\cong V_3$. Then $W\wedge W\cong V_4\oplus V_0$. Since $\dim(V_4)=5>\dim(R^2)$, we have $R^2/R^3\cong V_0$ by \cref{quotients}. Hence, $R^3\ne\0$ by \cref{trivial-quotient}, and $R^3/R^4$ is a non-zero quotient of $W\ot V_0\cong V_3$, i.e. $R^3/R^4\cong V_3$. This is impossible, because $\dim(R^3)=\dim(R^2)-1\le 2$.

	\textit{Case 3.2:} $W\cong V_1\oplus V_1$. Then
	\begin{align}\label{W-wedge-W}
		W\wedge W\cong(V_1\wedge V_1)\oplus(V_1\wedge V_1)\oplus(V_1\ot V_1)\cong V_0\oplus V_0\oplus(V_2\oplus V_0).
	\end{align}
	Assume first that $R^2/R^3$ has a submodule isomorphic to $V_2$. Since $\dim(R^2)\le 3$, we have $R^2\cong V_2$ and $R^3=\0$. By \cref{L-as-module} we have $L\cong V_2\oplus V_1\oplus V_1\oplus V_2$, so $L^S=\0$. Now assume that $R^2/R^3$ has no submodules isomorphic to $V_2$. Then $R^2/R^3$ is a non-zero trivial module by \cref{W-wedge-W} and \cref{quotients}, so $\dim(R^3)\ge 2$ by \cref{trivial-quotient}. Together with $\dim(R^2)\le 3$ this implies $\dim(R^2/R^3)=1$ and $\dim(R^3)=2$. Since $C\subseteq R^3$ and $\dim(C)\ge 2$, we have $R^3=C$, whence $R^4=\0$. Moreover, $C$ is a $2$-dimensional module without trivial submodules, so $R^3\cong V_1$. Thus, \cref{exceptional-series} holds.

	\textit{Case 4:} $\dim(W)=5$. Then $\dim(R^2)\le 2$. Since $C\subseteq R^2$ and $\dim(C)\ge 2$, we have $R^2=C$ and $\dim(R^2)=2$. As above, this implies $R^3=\0$ and $R^2\cong V_1$. So, $V_1$ is a quotient of $W\wedge W$ by \cref{quotients}. The modules of dimension $5$ without trivial submodules are $V_4$ and $V_2\oplus V_1$. But $V_4\wedge V_4\cong V_6\oplus V_2$ has no quotients isomorphic to $V_1$, so $W\cong V_2\oplus V_1$. By \cref{L-as-module} we have $L\cong V_2\oplus V_2\oplus V_1\oplus V_1$, so $L^S=\0$.

	\textit{Step 3:} $L_i=\0$ for all $i>2$. In all the cases of Step 2, which are not contradictory, $L$ is a direct sum of $S$-modules isomorphic to $V_0$, $V_1$ and $V_2$ by \cref{L-as-module}. The eigenvalues of $h$ on these modules do not exceed $2$.

	\textit{Step 4: the structure of $R$.} If $L^S=\0$, then we have \cref{small-no-inv}. Otherwise, \cref{exceptional-series} holds by Step 2, and we need to prove \cref{small-inv}. Denote $Y=R^3$. By Weyl's theorem there are a complement of $R^2$ in $R$ and a complement of $Y$ in $R^2$ that are $S$-submodules. The first one is isomorphic to $R/R^2=W$, and we denote it again by $W$. The second one is isomorphic to $R^2/R^3\cong V_0$, so it is $Kt$ for some non-zero $t\in L^S$. Hence, $R=W\oplus Kt\oplus Y$ and $R^2=Kt\oplus Y$, where $Y\cong V_1$. Observe that $L^S=Kt$ in this case, because $S\cong V_2$, $W$ and $Y$ have no non-zero trivial submodules. It remains to find the commutators.
	\begin{itemize}
		\item We have $[Y,R]=R^4=\0$.
		\item The space $[W,W]$ is a homomorphic image of $W\wedge W$, which is $V_0$ for $W\cong V_1$, and is given by \cref{W-wedge-W} for $W\cong V_1\oplus V_1$. In both of the cases $W\wedge W$ is a direct sum of modules isomorphic to $V_0$ and $V_2$. On the other hand, $[W,W]\subseteq R^2\cong V_0\oplus V_1$, which has no submodules isomorphic to $V_2$. So, by Schur's lemma $[W,W]$ is a trivial submodule of $R^2$, i.e. $[W,W]\subseteq Kt$. Furthermore, $R=W+R^2$ implies $R^2=[R,R]\subseteq[W,W]+[R,R^2]=[W,W]+R^3$. Since $R^2\ne R^3$, we have $[W,W]\ne\0$, and thus $[W,W]=Kt$.
		\item Using $[Y,R]=\0$ and $[t,t]=0$, we obtain
		\begin{align*}
			Y=R^3=[R,R^2]=[W+Kt+Y,Kt+Y]=[W,t]=[t,W].
		\end{align*}
	\end{itemize}
	Thus, \cref{small-inv} holds.
\end{proof}

\begin{lem}\label{exceptional-10}
	Let $L$ be as in \cref{small-perfect-centerless}\cref{small-inv}. Then there are linear functionals $\alpha_1,\alpha_2,\tau\in L^*$, a basis $\{y_1,y_2\}$ of $Y$ with $y_1\in L_1$, $y_2\in L_{-1}$, and $\kappa\in K\setminus\0$ such that for all $a,b\in L$
	\begin{align}
		[t,b]&=\alpha_1(b)y_1+\alpha_2(b)y_2,\label{t-action}\\
		\tau([a,b])&=\kappa(\alpha_1(a)\alpha_2(b)-\alpha_2(a)\alpha_1(b)).\label{t-coefficient}
	\end{align}
\end{lem}
\begin{proof}
	The map $w\mapsto[t,w]$ is a surjective homomorphism of $S$-modules $W\to Y$. Let $W_0$ be its kernel and $W_1\cong V_1$ a complement of $W_0$ in $W$. Choose a basis $\{w_1,w_2\}$ of $W_1$ with $w_1\in L_1$ and $w_2\in L_{-1}$, and set $y_i=[t,w_i]$. Let $\alpha_i$ be the coefficient of $w_i$ and $\tau$ the coefficient of $t$ with respect to the decomposition $L=S\oplus W_1\oplus W_0\oplus Kt\oplus Y$. Then \cref{t-action} is clear, because $t$ commutes with $S$, $W_0$, $t$ and $Y$.

	Let $w,w'\in W_0$ and write $[w_2,w]=\beta t$, $[w,w_1]=\gamma t$ and $[w,w']=\delta t$. Since $[[w_1,w_2],w]\in K[t,w]=\0$, the Jacobi identity for $w_1,w_2,w$ gives $0=\beta[t,w_1]+\gamma[t,w_2]=\beta y_1+\gamma y_2$, so $\beta=\gamma=0$. Similarly, the Jacobi identity for $w,w',w_1$ gives $\delta y_1=0$, so $\delta=0$. Hence, $[W_0,W]=\0$ and $[w_1,w_2]=\kappa t$ for some $\kappa\ne 0$, because $[W,W]=Kt$. As $[a,b]$ has zero coefficient of $t$, whenever $a$ or $b$ belongs to $S\oplus Kt\oplus Y$, we obtain \cref{t-coefficient}.
\end{proof}

\begin{thrm}\label{min-perfect-centerless}
	Let $\operatorname{char}K=0$. If $L$ is a perfect centerless Lie algebra of dimension at most $10$, then the matching products on $L$ are exactly the products $a*b=N([a,b])$, where $N:L\to L$ is a linear map satisfying \cref{N-condition}. In particular, all of them are Lie brackets. Thus, $11$ is the smallest dimension of a perfect centerless Lie algebra with a matching product that is not of this form.
\end{thrm}
\begin{proof}
	In view of \cref{N-product-lemma,exm-11} it suffices to prove that $\sum_i a_i*b_i=0$ for all $*\in\cM(L)$ and $a_i,b_i\in L$ with $\sum_i[a_i,b_i]=0$, because then $N$ can be defined as in the proof of \cref{matching-H2}. Since \cref{M1} and \cref{M2} are linear in $*$, and an extension of scalars preserves perfect and centerless Lie algebras, we may assume that $K$ is algebraically closed. Let $L=S\ltimes R$ be the Levi decomposition of $L$. If $R$ is abelian, then the elements of $R^S$ commute with $S$ and $R$, so $R^S\subseteq Z(L)=\0$, and the result follows from \cref{matching-semidirect}. Otherwise, $L$ is as in \cref{small-perfect-centerless}.

	Assume that $\sum_i[a_i,b_i]=0$, but the ideal $I$ of \cref{values-ideal} is non-zero. If $[S,I]=\0$, then the centralizer $J$ of $I$ in $L$ is an ideal containing $S$, so $L/J$ is a quotient of $R$, i.e. it is solvable and perfect, whence $J=L$ and $I\subseteq Z(L)=\0$, a contradiction. Therefore, $I$ has a submodule isomorphic to $V_n$ for some $n\ge 1$, and $n\le 2$ because $L_i=\0$ for all $i>2$. Moreover, if $L$ is as in \cref{small-perfect-centerless}\cref{small-inv}, then we may take $n=1$. Indeed, this is clear if $I\subseteq R$, because then all the non-trivial irreducible submodules of $I$ are isomorphic to $V_1$. Otherwise, $(I+R)/R$ is a non-zero ideal of $L/R\cong S$. Hence, $I+R=L$, because $S$ is simple, so $L/I$ is solvable and perfect, i.e. $I=L$, which contains $Y\cong V_1$.

	By \cref{values-ideal} the map $*\mapsto\sum_i a_i*b_i$ is a surjective homomorphism of finite-dimensional $S$-modules $\cM(L)\to I$. So, by complete reducibility there is an $S$-submodule of $\cM(L)$ that is mapped isomorphically onto $V_n\subseteq I$. Taking its highest weight vector (i.e. the vector corresponding to a non-zero $z\in V_n$ with $[e,z]=0$ and $[h,z]=nz$), we obtain $*\in\cM(L)$ such that $*_e=0$, $*_h=n*$ and $z:=\sum_i a_i*b_i\ne 0$. By \cref{x-dot-M1} and \cref{x-dot-M2} we have
	\begin{align*}
		n(a*b)=a*_hb=[h,a*b]-h*[a,b]=[h*a,b]+[a,h*b]-h*[a,b]
	\end{align*}
	for all $a,b\in L$. Consequently, since $\sum_i[a_i,b_i]=0$, we have
	\begin{align}\label{nz}
		nz=\sum_i([h*a_i,b_i]+[a_i,h*b_i]).
	\end{align}

	If $L^S=\0$, then $h*L=\0$ by \cref{highest-weight-product}\cref{hw-h}, so $z=0$ by \cref{nz}, a contradiction.

	Let $L$ be as in \cref{small-perfect-centerless}\cref{small-inv}. Then $n=1$ and $L^S=Kt$, so by \cref{highest-weight-product}\cref{hw-h} there is $\theta\in L^*$ such that $h*a=\theta(a)t$ for all $a\in L$. Since $h*L_i\subseteq L_{i+1}$ and $t\in L_0$, then $\theta(L_i)=\0$ for all $i\ne -1$. Let $a,b\in L_{-1}$. Then $a*b\in L_{-1-1+1}=L_{-1}$ and $[e,a*b]=0$ by \cref{highest-weight-product}\cref{hw-e}, so $a*b=0$, because the non-zero elements of $L_i$ annihilated by $e$ exist only for $i\ge 0$. Hence, \cref{M2} with $(h,a,b)$ gives $\theta(a)[t,b]=\theta(b)[t,a]$, i.e. $\theta(a)\alpha_2(b)=\theta(b)\alpha_2(a)$ by \cref{t-action}, since $\alpha_1(L_{-1})=\0$. Choosing $b\in L_{-1}$ with $\alpha_2(b)=1$, we see that $\theta=\lambda\alpha_2$ on $L_{-1}$ for $\lambda=\theta(b)$, and thus on the whole $L$, since $\alpha_2(L_i)=\0$ for all $i\ne -1$. Now by \cref{nz}, \cref{t-action} and \cref{t-coefficient}
	\begin{align*}
		z&=\lambda\sum_i(\alpha_2(a_i)[t,b_i]-\alpha_2(b_i)[t,a_i])
		=\lambda\sum_i(\alpha_2(a_i)\alpha_1(b_i)-\alpha_2(b_i)\alpha_1(a_i))y_1\\
		&=-\lambda\kappa^{-1}\tau\left(\sum_i[a_i,b_i]\right)y_1=0,
	\end{align*}
	a contradiction.
\end{proof}

\section{Products on a finite-dimensional simple Lie algebra}\label{sec-simple}

\begin{thrm}\label{simple-int}
	Let $L$ be a simple Lie algebra. Then the interchangeable products on $L$ are exactly the totally compatible ones, and they are exactly the products determined by elements of $\Gamma(L)$. If, moreover, $L$ is finite-dimensional and $K$ is algebraically closed, then $\cI(L)=\cT(L)=K[\cdot,\cdot]$.
\end{thrm}

\begin{proof}
	Recall that a simple Lie algebra $L$ is non-abelian and has no ideals except $\0$ and $L$. Since $L^2$ is a non-zero ideal, $L^2=L$, i.e. $L$ is perfect. Since $Z(L)$ is an ideal different from $L$, we have $Z(L)=\0$, i.e. $L$ is centerless. So, the first statement follows from \cref{perfect-centerless}.

	Let $K$ be algebraically closed, $\dim(L)<\infty$ and $\vf\in\Gamma(L)$. Then $\vf$ has an eigenvalue $\lambda\in K$. Denote $\theta=\vf-\lambda\,\id$. Since $\id\in\Gamma(L)$, we have $\theta\in\Gamma(L)$. If $a\in\ker(\theta)$ and $b\in L$, then $\theta([a,b])=[\theta(a),b]=0$, so $\ker(\theta)$ is an ideal of $L$. It is non-zero, because it contains an eigenvector of $\vf$ corresponding to $\lambda$. Hence, $\ker(\theta)=L$, i.e. $\vf=\lambda\,\id$. Thus, $\Gamma(L)=K\,\id$, and the product determined by $\lambda\,\id$ is $\lambda[\cdot,\cdot]$.
\end{proof}

We now pass to matching products. In the rest of this section $K$ is an algebraically closed field of characteristic $0$ and $\g$ is a finite-dimensional semisimple Lie algebra over $K$.

\begin{lem}\label{N-exists}
	The matching products on $\g$ are exactly the products $a*b=N([a,b])$, where $N:\g\to\g$ is a linear map satisfying \cref{N-condition}. All of them are Lie brackets.
\end{lem}
\begin{proof}
	By the second Whitehead lemma (see~\cite[Corollary 7.8.12]{Weibel}) we have $H^2(\g,K)=\0$. Moreover, $\g^2=\g$, because $\g$ is semisimple. So, the result follows from \cref{matching-H2}.
\end{proof}

Thus, in order to describe $\cM(\g)$ we need to find all the linear maps $N$ satisfying \cref{N-condition}. We first do this for a simple Lie algebra of rank at least $2$.

Let $\g$ be simple of rank at least $2$. Fix a Cartan subalgebra $\h$ of $\g$ and let $\Phi$ be the corresponding root system, so that $\g=\h\oplus\bigoplus_{\alpha\in\Phi}Ke_\alpha$, where $e_\alpha\in\g_\alpha$. We will use the following standard facts (the references are to~\cite{Humphreys}).
\begin{enumerate}[label=(\alph*)]
	\item\label{root-action} We have $[\h,\h]=\0$ and $[h,e_\alpha]=\alpha(h)e_\alpha$ for all $h\in\h$ and $\alpha\in\Phi$. Moreover, $\h=\{a\in\g:[\h,a]=\0\}$ and $\dim(\g_\alpha)=1$ for all $\alpha\in\Phi$ (Propositions 8.2 and 8.4(a)).
	\item\label{root-products} Let $\alpha,\beta\in\Phi$ and $\alpha+\beta\ne 0$. If $\alpha+\beta\in\Phi$, then $[e_\alpha,e_\beta]$ is a non-zero multiple of $e_{\alpha+\beta}$, and otherwise $[e_\alpha,e_\beta]=0$ (Propositions 8.1 and 8.4(d)).
	\item\label{root-span} The set $\Phi$ spans $\h^*$, and the elements $h_\alpha=[e_\alpha,e_{-\alpha}]$, where $\alpha\in\Phi$, belong to $\h$ and span it (Proposition 8.3).
	\item\label{root-multiples} If $\alpha\in\Phi$, then the only multiples of $\alpha$ in $\Phi$ are $\pm\alpha$ (Proposition 8.4(b)).
	\item\label{root-strings} If $\alpha,\beta\in\Phi$, $\beta\ne\pm\alpha$ and $(\alpha,\beta)\ne 0$, then $\alpha+\beta\in\Phi$ or $\alpha-\beta\in\Phi$ (Lemma 9.4).
	\item\label{root-irreducible} The root system $\Phi$ is irreducible, i.e. it is not a disjoint union of two non-empty subsets $\Phi_1$ and $\Phi_2$ such that $(\alpha,\beta)=0$ for all $\alpha\in\Phi_1$ and $\beta\in\Phi_2$ (Proposition 14.1).
\end{enumerate}

It follows that for any $\alpha\in\Phi$ there is $\beta\in\Phi$ such that
\begin{align}\label{al+bt}
	\beta\ne\pm\alpha\text{ and }\alpha+\beta\in\Phi.
\end{align}
Indeed, the set $\Phi\setminus\{\pm\alpha\}$ is non-empty, because the rank of $\g$ is at least $2$. If all its elements were orthogonal to $\alpha$, then $\Phi$ would be the union of $\Phi_1=\{\pm\alpha\}$ and $\Phi_2=\Phi\setminus\{\pm\alpha\}$ as in \cref{root-irreducible}, a contradiction. So, there is $\beta\in\Phi$ with $\beta\ne\pm\alpha$ and $(\alpha,\beta)\ne 0$. By \cref{root-strings} we have $\alpha+\beta\in\Phi$ or $\alpha-\beta\in\Phi$. In the latter case we replace $\beta$ by $-\beta$.

\begin{lem}\label{N-roots}
	Let $N:\g\to\g$ be a linear map satisfying \cref{N-condition} such that $N(\h)\subseteq\h$ and $N(e_\alpha)=\nu_\alpha e_\alpha$ for all $\alpha\in\Phi$, where $\nu_\alpha\in K$. Then all $\nu_\alpha$ are equal.
\end{lem}

\begin{proof}
	\textit{Step 1.} We first prove that
	\begin{align}\label{nu-equal}
		\nu_\alpha=\nu_\beta=\nu_{\alpha+\beta}\text{ for all }\alpha,\beta\in\Phi\text{ with }\alpha+\beta\in\Phi.
	\end{align}
	Let $h\in\h$ and take $a=h$, $b=e_\alpha$ and $c=e_\beta$ in \cref{N-condition}. By \cref{root-products} the element $[e_\alpha,e_\beta]$ is a multiple of $e_{\alpha+\beta}$, so using \cref{root-action} we have
	\begin{align*}
		[h,N([e_\alpha,e_\beta])]&=\nu_{\alpha+\beta}[h,[e_\alpha,e_\beta]]=(\alpha+\beta)(h)\nu_{\alpha+\beta}[e_\alpha,e_\beta],\\
		[e_\alpha,N([e_\beta,h])]&=-\beta(h)[e_\alpha,N(e_\beta)]=-\beta(h)\nu_\beta[e_\alpha,e_\beta],\\
		[e_\beta,N([h,e_\alpha])]&=\alpha(h)[e_\beta,N(e_\alpha)]=-\alpha(h)\nu_\alpha[e_\alpha,e_\beta].
	\end{align*}
	The sum of these three elements is zero by \cref{N-condition}. Since $[e_\alpha,e_\beta]\ne 0$, we obtain
	\begin{align*}
		(\alpha+\beta)(h)\nu_{\alpha+\beta}-\beta(h)\nu_\beta-\alpha(h)\nu_\alpha=0.
	\end{align*}
	As $h\in\h$ is arbitrary, this means that $(\nu_{\alpha+\beta}-\nu_\alpha)\alpha+(\nu_{\alpha+\beta}-\nu_\beta)\beta=0$ in $\h^*$. Now, $\beta\ne\alpha$, because $2\alpha\not\in\Phi$ by \cref{root-multiples}, and $\beta\ne-\alpha$, because $0\not\in\Phi$. So, $\alpha$ and $\beta$ are linearly independent by \cref{root-multiples}, and \cref{nu-equal} follows.

	\textit{Step 2.} We now prove that $\nu_{-\alpha}=\nu_\alpha$ for all $\alpha\in\Phi$. Choose $\beta$ as in \cref{al+bt}. Then $\nu_\alpha=\nu_\beta$ by \cref{nu-equal}. The roots $-\alpha-\beta$ and $\beta$ also satisfy the condition of \cref{nu-equal}, because their sum is $-\alpha\in\Phi$. Hence, $\nu_\beta=\nu_{-\alpha}$, and thus $\nu_{-\alpha}=\nu_\beta=\nu_\alpha$.

	\textit{Step 3.} Let us show that $\nu_\alpha=\nu_\beta$ for all $\alpha,\beta\in\Phi$ with $(\alpha,\beta)\ne 0$. If $\beta=\pm\alpha$, then this is Step 2. Otherwise, by \cref{root-strings} we have $\alpha+\beta\in\Phi$ or $\alpha-\beta\in\Phi$. In the first case $\nu_\alpha=\nu_\beta$ by \cref{nu-equal}. In the second case $\nu_\alpha=\nu_{-\beta}$ by \cref{nu-equal}, and $\nu_{-\beta}=\nu_\beta$ by Step 2.

	Finally, fix $\alpha\in\Phi$ and denote $\Phi_1=\{\beta\in\Phi:\nu_\beta=\nu_\alpha\}$ and $\Phi_2=\Phi\setminus\Phi_1$. By Step 3 the elements of $\Phi_1$ are orthogonal to the elements of $\Phi_2$. Since $\alpha\in\Phi_1$, it follows from \cref{root-irreducible} that $\Phi_2=\emptyset$, i.e. all $\nu_\beta$ are equal to $\nu_\alpha$.
\end{proof}

\begin{lem}\label{N-cartan}
	Let $N:\g\to\g$ be a linear map satisfying \cref{N-condition} such that $N(\h)\subseteq\h$ and $N(e_\alpha)=0$ for all $\alpha\in\Phi$. Then $N=0$.
\end{lem}

\begin{proof}
	Since the elements $h_\alpha$ span $\h$ by \cref{root-span}, we only need to prove that $N(h_\alpha)=0$ for all $\alpha\in\Phi$. We have $N(h_\alpha)\in\h$, and $\Phi$ spans $\h^*$ by \cref{root-span}. So, it suffices to show that
	\begin{align}\label{beta-N-h_alpha}
		\beta(N(h_\alpha))=0
	\end{align}
	for all $\alpha,\beta\in\Phi$.

	Let first $\beta\ne\pm\alpha$. Take $a=e_\alpha$, $b=e_{-\alpha}$ and $c=e_\beta$ in \cref{N-condition}:
	\begin{align*}
		[e_\alpha,N([e_{-\alpha},e_\beta])]+[e_{-\alpha},N([e_\beta,e_\alpha])]+[e_\beta,N(h_\alpha)]=0.
	\end{align*}
	Since $\beta-\alpha\ne 0$ and $\beta+\alpha\ne 0$, by \cref{root-products} the elements $[e_{-\alpha},e_\beta]$ and $[e_\beta,e_\alpha]$ are either zero or multiples of $e_{\beta-\alpha}$ and $e_{\beta+\alpha}$, respectively. Hence, $N$ annihilates both of them. So, using \cref{root-action}, we obtain
	\begin{align*}
		0=[e_\beta,N(h_\alpha)]=-\beta(N(h_\alpha))e_\beta,
	\end{align*}
	which gives \cref{beta-N-h_alpha}.

	Now let $\beta=\pm\alpha$. Choose $\gamma\in\Phi$ such that $\gamma\ne\pm\alpha$ and $\alpha+\gamma\in\Phi$, which exists by \cref{al+bt}. Then $\alpha+\gamma\ne\alpha$, because $\gamma\ne 0$, and $\alpha+\gamma\ne-\alpha$, because $-2\alpha\not\in\Phi$ by \cref{root-multiples}. Hence, by what we have already proved, \cref{beta-N-h_alpha} holds for the roots $\gamma$ and $\alpha+\gamma$ in place of $\beta$. Consequently,
	\begin{align*}
		\alpha(N(h_\alpha))=(\alpha+\gamma)(N(h_\alpha))-\gamma(N(h_\alpha))=0,
	\end{align*}
	so \cref{beta-N-h_alpha} holds for $\beta=\pm\alpha$ too.
\end{proof}

\begin{lem}\label{rank-ge-2}
	Let $\g$ be simple of rank at least $2$ and $N:\g\to\g$ a linear map satisfying \cref{N-condition}. Then $N\in K\,\id$.
\end{lem}

\begin{proof}
	Denote by $\mathcal{S}$ the space of all linear maps $N:\g\to\g$ satisfying \cref{N-condition}. By the Jacobi identity $\id\in\mathcal{S}$. We need to prove that $\mathcal{S}=K\,\id$.

	\textit{Step 1:} $\mathcal{S}$ is a $\g$-module. The space $\End_K(\g)$ is a $\g$-module via
	\begin{align}\label{End-module}
		(x\cdot N)(a)=[x,N(a)]-N([x,a])
	\end{align}
	for all $x,a\in\g$ and $N\in\End_K(\g)$. We show that $\mathcal{S}$ is its submodule. Let $N\in\mathcal{S}$ and $x\in\g$. By \cref{N-product-lemma} the product $a*b=N([a,b])$ belongs to $\cM(\g)$. So, $*_x\in\cM(\g)$ by \cref{values-ideal}, and by \cref{x-dot-M1} we have
	\begin{align*}
		a*_xb=[x,a*b]-x*[a,b]=[x,N([a,b])]-N([x,[a,b]])=(x\cdot N)([a,b])
	\end{align*}
	for all $a,b\in\g$. Again by \cref{N-product-lemma} this means that $x\cdot N\in\mathcal{S}$.

	\textit{Step 2:} the subspace of $\mathcal{S}$ of weight $0$ is $K\,\id$. By \cref{End-module} we have $x\cdot\id=0$ for all $x\in\g$, so $\id$ is of weight $0$. Conversely, let $N\in\mathcal{S}$ be of weight $0$, i.e. $h\cdot N=0$ for all $h\in\h$. By \cref{End-module} this means that $[h,N(a)]=N([h,a])$ for all $h\in\h$ and $a\in\g$. Taking $a\in\h$, we obtain $[h,N(a)]=0$ for all $h\in\h$. So, $N(\h)\subseteq\h$ by \cref{root-action}. Taking $a=e_\alpha$, we obtain $[h,N(e_\alpha)]=\alpha(h)N(e_\alpha)$ for all $h\in\h$, so $N(e_\alpha)\in\g_\alpha=Ke_\alpha$. Therefore, by \cref{N-roots} there is $\nu\in K$ such that $N(e_\alpha)=\nu e_\alpha$ for all $\alpha\in\Phi$. The map $N-\nu\,\id\in\mathcal{S}$ sends $\h$ to $\h$ and annihilates all $e_\alpha$. Hence, $N-\nu\,\id=0$ by \cref{N-cartan}, i.e. $N=\nu\,\id$.

	\textit{Step 3:} any non-zero irreducible submodule $\mathcal{S}'$ of $\mathcal{S}$ has a non-zero vector of weight $0$. The space $\End_K(\g)$ has a basis consisting of the linear maps sending one element of a basis of $\g$, which consists of $e_\alpha$ and elements of $\h$, to another one (or to itself) and annihilating the remaining ones. By \cref{End-module} the weight of such a map is the difference of two elements of $\Phi\cup\{0\}$. So, all the weights of $\End_K(\g)$ belong to the root lattice, i.e. to the subgroup of $\h^*$ generated by $\Phi$. In particular, so does the highest weight $\lambda$ of $\mathcal{S}'$. It is dominant (see~\cite[Section 21.1]{Humphreys}), and any dominant weight is a linear combination of simple roots with non-negative rational coefficients (see~\cite[Exercise 13.8]{Humphreys}). For $\lambda$ these coefficients are integers, because $\lambda$ belongs to the root lattice. Thus, $\lambda$ is a sum of simple roots, i.e. $0\prec\lambda$ or $\lambda=0$. Since $0$ is fixed by the Weyl group, it is a weight of $\mathcal{S}'$ by~\cite[Proposition 21.3]{Humphreys}.

	Finally, by Weyl's theorem $\mathcal{S}$ is a direct sum of irreducible submodules. By Step 3 each of them has a non-zero vector of weight $0$, and by Step 2 such vectors span a $1$-dimensional space. Hence, there is only one summand, i.e. $\mathcal{S}$ is irreducible. But $K\,\id$ is a non-zero submodule of $\mathcal{S}$, because $x\cdot\id=0$ for all $x\in\g$. So, $\mathcal{S}=K\,\id$.
\end{proof}

\begin{lem}\label{sl2-lemma}
	Let $\{e,f,h\}$ be the basis of $\slt$ with $[e,f]=h$, $[h,e]=2e$ and $[h,f]=-2f$. A linear map $N:\slt\to\slt$ satisfies \cref{N-condition} if and only if
	\begin{align}\label{N-sl2}
		N(e)=\alpha e+\beta f+\gamma h,\ N(f)=\delta e+\alpha f+\varepsilon h,\ N(h)=2\varepsilon e+2\gamma f+\zeta h
	\end{align}
	for some $\alpha,\beta,\gamma,\delta,\varepsilon,\zeta\in K$. Equivalently, $N$ is self-adjoint with respect to the Killing form of $\slt$.
\end{lem}

\begin{proof}
	By \cref{alternating} applied to the product $a*b=N([a,b])$ the left-hand side of \cref{N-condition} is an alternating trilinear map of $(a,b,c)$. So, it suffices to consider \cref{N-condition} for $(a,b,c)=(e,f,h)$. Since $[f,h]=2f$, $[h,e]=2e$ and $[e,f]=h$, it becomes
	\begin{align}\label{N-efh}
		2[e,N(f)]+2[f,N(e)]+[h,N(h)]=0.
	\end{align}
	Write $N(e)=\alpha e+\beta f+\gamma h$, $N(f)=\delta e+\alpha'f+\varepsilon h$ and $N(h)=\lambda e+\mu f+\zeta h$. Then
	\begin{align*}
		2[e,N(f)]&=2\alpha'[e,f]+2\varepsilon[e,h]=2\alpha'h-4\varepsilon e,\\
		2[f,N(e)]&=2\alpha[f,e]+2\gamma[f,h]=-2\alpha h+4\gamma f,\\
		[h,N(h)]&=\lambda[h,e]+\mu[h,f]=2\lambda e-2\mu f,
	\end{align*}
	so the left-hand side of \cref{N-efh} equals
	\begin{align*}
		(2\lambda-4\varepsilon)e+(4\gamma-2\mu)f+(2\alpha'-2\alpha)h.
	\end{align*}
	Hence, \cref{N-efh} is equivalent to $\lambda=2\varepsilon$, $\mu=2\gamma$ and $\alpha'=\alpha$, i.e. to \cref{N-sl2}.

	Let $\kappa$ be the Killing form of $\slt$. Then $\kappa(e,f)=4$, $\kappa(h,h)=8$ and the other values of $\kappa$ on the pairs of basis elements are zero (up to the order). The map $N$ is self-adjoint if and only if $\kappa(N(u),v)=\kappa(u,N(v))$ for all $u,v\in\slt$. By linearity it suffices to consider basis elements $u$ and $v$. As $\kappa$ is symmetric, the equality is trivial for $u=v$, and it does not change if we interchange $u$ and $v$. So, we only need to consider $(u,v)\in\{(e,f),(e,h),(f,h)\}$, for which we have
	\begin{align*}
		\kappa(N(e),f)&=4\alpha,&\kappa(e,N(f))&=4\alpha',\\
		\kappa(N(e),h)&=8\gamma,&\kappa(e,N(h))&=4\mu,\\
		\kappa(N(f),h)&=8\varepsilon,&\kappa(f,N(h))&=4\lambda.
	\end{align*}
	Thus, $N$ is self-adjoint if and only if $\alpha'=\alpha$, $\mu=2\gamma$ and $\lambda=2\varepsilon$, which is again \cref{N-sl2}.
\end{proof}

\begin{thrm}\label{simple-matching}
	Let $K$ be an algebraically closed field of characteristic $0$ and $\g$ a finite-dimensional simple Lie algebra over $K$.
	\begin{enumerate}
		\item\label{simple-not-sl2} If $\g\not\cong\slt$, then $\cM(\g)=\cI(\g)=\cT(\g)=K[\cdot,\cdot]$.
		\item\label{simple-sl2} If $\g\cong\slt$, then $\cI(\g)=\cT(\g)=K[\cdot,\cdot]$, while $\cM(\g)$ consists of the products $a*b=N([a,b])$, where $N:\g\to\g$ is self-adjoint with respect to the Killing form. In particular, $\dim(\cM(\g))=6$.
	\end{enumerate}
	In both of the cases all the products from $\cM(\g)$ are Lie brackets.
\end{thrm}

\begin{proof}
	By \cref{simple-int} we have $\cI(\g)=\cT(\g)=K[\cdot,\cdot]$ in both of the cases. By \cref{N-exists} all the products from $\cM(\g)$ are Lie brackets, and they are exactly the products $a*b=N([a,b])$, where $N:\g\to\g$ is a linear map satisfying \cref{N-condition}.

	\cref{simple-not-sl2} If $\g\not\cong\slt$, then the rank of $\g$ is at least $2$, because $\slt$ is, up to isomorphism, the only simple Lie algebra of rank $1$. So, $N=\nu\,\id$ for some $\nu\in K$ by \cref{rank-ge-2}, i.e. $a*b=\nu[a,b]$ for all $a,b\in\g$. Thus, $\cM(\g)=K[\cdot,\cdot]$.

	\cref{simple-sl2} If $\g\cong\slt$, then by \cref{sl2-lemma} the maps $N$ satisfying \cref{N-condition} are exactly the self-adjoint ones. By \cref{N-sl2} they form a vector space of dimension $6$, whose elements are determined by the parameters $\alpha,\beta,\gamma,\delta,\varepsilon,\zeta$. Since $\g=[\g,\g]$, the map $N$ is uniquely determined by the product $a*b=N([a,b])$. Hence, $\dim(\cM(\g))=6$.
\end{proof}

\begin{cor}\label{semisimple-matching}
	Let $K$ be an algebraically closed field of characteristic $0$ and $\g=\bigoplus_{i=1}^n\g_i$ a finite-dimensional semisimple Lie algebra, where $\g_1,\dots,\g_n$ are simple ideals of $\g$. Then $\cM(\g)=\bigoplus_{i=1}^n\cM(\g_i)$ and $\cI(\g)=\cT(\g)=\bigoplus_{i=1}^n\cT(\g_i)$, where a product on $\g_i$ is extended to $\g$ by zero.
\end{cor}

\begin{proof}
	Simple Lie algebras are perfect and centerless. So, by \cref{matching-direct-sum} a product $*$ on $\g$ belongs to $\cM(\g)$ if and only if $\g_i*\g_i\subseteq\g_i$, $\g_i*\g_j=\0$ for all $i\ne j$, and the restriction $*_i$ of $*$ to $\g_i$ belongs to $\cM(\g_i)$ for all $i$. In this case $*$ is the sum of the products $*_i$ extended to $\g$ by zero. This proves the description of $\cM(\g)$.

	Now, $\g$ is centerless, so $\cI(\g)=\cT(\g)\subseteq\cM(\g)$ by \cref{int-is-tot}. Let $*\in\cM(\g)$ and $*_i$ be as above. We need to show that $*\in\cI(\g)$ if and only if $*_i\in\cI(\g_i)$ for all $i$. The ``only if'' part is obvious. For the ``if'' part we verify \cref{I} for $a\in\g_i$, $b\in\g_j$ and $c\in\g_k$. If $i=j=k$, then it holds by assumption. If $i\ne j$, then $[a,b]=a*b=0$, so both sides of \cref{I} are zero. If $i=j\ne k$, then $[a,b],a*b\in\g_i$, so $[a,b]*c=0$ and $[a*b,c]=0$. Thus, $*\in\cI(\g)$.
\end{proof}

\begin{cor}\label{simple-converse}
	Let $K$ be an algebraically closed field of characteristic $0$ and $\g$ a finite-dimensional semisimple Lie algebra over $K$. Then all the matching products on $\g$ are interchangeable if and only if $\g$ has no ideals isomorphic to $\slt$. In particular, $\slt$ is, up to isomorphism, the only finite-dimensional simple Lie algebra over $K$ with a matching product that is not interchangeable.
\end{cor}

\begin{proof}
	Let $\g=\bigoplus_{i=1}^n\g_i$, where $\g_1,\dots,\g_n$ are simple ideals of $\g$. By \cref{semisimple-matching} we have $\cM(\g)=\cI(\g)$ if and only if $\cM(\g_i)=\cI(\g_i)$ for all $i$. By \cref{simple-matching} the latter means that $\g_i\not\cong\slt$ for all $i$. It remains to observe that any simple ideal of $\g$ coincides with one of $\g_i$. The last statement is the case $n=1$.
\end{proof}

\begin{exm}\label{exm-sl2-not-int}
	The multiplication $*$ on $\slt$ whose only non-zero product of basis elements is $e*f=h$ (up to anti-commutativity) is of the form $a*b=N([a,b])$, where $N(e)=N(f)=0$ and $N(h)=h$. Indeed, $N([e,f])=N(h)=h$, $N([h,e])=2N(e)=0$ and $N([h,f])=-2N(f)=0$. The map $N$ is of the form \cref{N-sl2} with $\zeta=1$ and $\alpha=\beta=\gamma=\delta=\varepsilon=0$, so $*$ is a matching structure on $\slt$ by \cref{sl2-lemma,N-exists}. It is not interchangeable by \cref{simple-matching}, because $N\not\in K\,\id$.
\end{exm}

The matching products on $\slt$ and on finite-dimensional semisimple Lie algebras are classified up to isomorphism in \cref{iso-sl2,iso-semisimple}.

\section{Products on the Witt algebra}\label{sec-witt}

In this section $\operatorname{char}K=0$. Recall that the \textit{Witt algebra} $W$ is the Lie algebra with a basis $\{e_n:n\in\Z\}$, where
\begin{align}\label{witt}
	[e_m,e_n]=(n-m)e_{m+n}
\end{align}
for all $m,n\in\Z$. It is the derivation algebra of $K[t,t^{-1}]$, where $e_n=t^{n+1}\frac{d}{dt}$. In particular, $W$ is a $K[t,t^{-1}]$-module and $t^r\cdot e_n=e_{n+r}$ for all $r,n\in\Z$.

Let $*$ be an anti-commutative product on $W$. For any $r\in\Z$ denote by $*_r$ the bilinear product on $W$ such that $e_m*_re_n$ is the component of $e_m*e_n$ in $Ke_{m+n+r}$. Since $W$ is $\Z$-graded, $*\in\cM(W)$ if and only if $*_r\in\cM(W)$ for all $r\in\Z$. We write
\begin{align}\label{witt-mu}
	e_m*_re_n=\mu(m,n)e_{m+n+r},
\end{align}
where $\mu(m,n)\in K$ and $\mu(n,m)=-\mu(m,n)$.

\begin{lem}\label{witt-shift}
	For any $r\in\Z$ the product
	\begin{align}\label{witt-shift-product}
		(a,b)\mapsto t^r\cdot[a,b]
	\end{align}
	belongs to $\cM(W)$.
\end{lem}

\begin{proof}
	Condition \cref{M1} for the product \cref{witt-shift-product} means that $\cycsum t^r\cdot[[a,b],c]=0$, which is true by the Jacobi identity. To prove \cref{M2}, take $a=e_i$, $b=e_j$ and $c=e_k$, and denote $T=i+j+k+r$. Then
	\begin{align*}
		\cycsum[t^r\cdot[a,b],c]&=\cycsum(j-i)(k-i-j-r)e_T=\cycsum(j-i)(2k-T)e_T\\
		&=\left(2\cycsum(j-i)k-T\cycsum(j-i)\right)e_T=0,
	\end{align*}
	as needed.
\end{proof}

\begin{lem}\label{witt-relations}
	Let $*_r\in\cM(W)$ be of the form \cref{witt-mu}. For $n\ne 0$ denote $\nu_n=n^{-1}\mu(0,n)$. Then
	\begin{align}
		\mu(j,k)&=(k-j)\nu_{j+k},&\text{ if }&j+k\ne 0,\label{witt-nu}\\
		(j+k+r)(k-j)\nu_{j+k}&=j(k-j-r)\nu_j+k(k-j+r)\nu_k,&\text{ if }&j,k,j+k\ne 0.\label{witt-main-eq}
	\end{align}
\end{lem}

\begin{proof}
	Taking $a=e_0$, $b=e_j$ and $c=e_k$ in \cref{M1}, we obtain $(j+k)\mu(j,k)=(k-j)\mu(0,j+k)$, which gives \cref{witt-nu}. The same substitution in \cref{M2} gives
	\begin{align*}
		(j+k+r)\mu(j,k)=(k-j-r)\mu(0,j)+(k-j+r)\mu(0,k).
	\end{align*}
	Using \cref{witt-nu} and $\mu(0,n)=n\nu_n$ for $n\ne 0$, we come to \cref{witt-main-eq}.
\end{proof}

\begin{lem}\label{witt-positive}
	Under the conditions of \cref{witt-relations} assume that $r\ge 0$ and $\nu_1=0$. Then $\nu_k=0$ for all $k\ne 0$.
\end{lem}

\begin{proof}
	Equality \cref{witt-main-eq} with $j=1$ becomes
	\begin{align}\label{witt-rec}
		(k+1+r)(k-1)\nu_{k+1}=k(k-1+r)\nu_k,\text{ if }k\not\in\{0,-1\}.
	\end{align}
	Writing it for $k\in\{2,3,4\}$, we have
	\begin{align*}
		\nu_3=\frac{2(1+r)}{3+r}\nu_2,\ \nu_4=\frac{3(2+r)}{2(4+r)}\nu_3,\ \nu_5=\frac{4(3+r)}{3(5+r)}\nu_4,
	\end{align*}
	whence
	\begin{align*}
		(5+r)\nu_5=\frac{4(1+r)(2+r)}{4+r}\nu_2.
	\end{align*}
	On the other hand, \cref{witt-main-eq} with $j=2$ and $k=3$ gives
	\begin{align*}
		(5+r)\nu_5=2(1-r)\nu_2+3(1+r)\nu_3=\left(2(1-r)+\frac{6(1+r)^2}{3+r}\right)\nu_2.
	\end{align*}
	Comparing these two equalities and multiplying by $(3+r)(4+r)$, we come to
	\begin{align*}
		\big(4(1+r)(2+r)(3+r)-2(1-r)(3+r)(4+r)-6(1+r)^2(4+r)\big)\nu_2=0.
	\end{align*}
	The expression in the brackets equals $-24$, so $\nu_2=0$. Since $r\ge 0$, it follows from \cref{witt-rec} that $\nu_k=0$ for all $k\ge 1$.

	Let $k\le -1$ and choose $j>r-k$. Then $j\ge 1$, $j+k\ge 1$ and $k-j+r<0$, so \cref{witt-main-eq} yields $\nu_k=0$.
\end{proof}

\begin{lem}\label{witt-homogeneous}
	Let $r\in\Z$ and $*_r\in\cM(W)$ be of the form \cref{witt-mu}. Then $*_r$ is a multiple of \cref{witt-shift-product}.
\end{lem}

\begin{proof}
	The automorphism $e_n\mapsto-e_{-n}$ of $W$ transforms the products of the form \cref{witt-mu} into the products of the same form with $-r$ in place of $r$, and it maps \cref{witt-shift-product} to the corresponding product for $-r$. So, we may assume that $r\ge 0$. Subtracting from $*_r$ a multiple of \cref{witt-shift-product}, we may also assume that $\nu_1=0$. Then $\mu(j,k)=0$, whenever $j+k\ne 0$, by \cref{witt-nu} and \cref{witt-positive}.

	It remains to prove that $\mu(j,-j)=0$ for all $j\ne 0$. Choose $k\not\in\{j,-j,r\}$ and take $a=e_j$, $b=e_{-j}$ and $c=e_k$ in \cref{M2}. Since $\mu(-j,k)=\mu(k,j)=0$, we have $\mu(j,-j)(k-r)=0$, whence $\mu(j,-j)=0$.
\end{proof}

\begin{thrm}\label{witt-main}
	Let $\operatorname{char}K=0$ and $W$ be the Witt algebra over $K$.
	\begin{enumerate}
		\item\label{witt-matching} The matching products on $W$ are exactly the products
		\begin{align}\label{witt-h}
			a*b=h\cdot[a,b],
		\end{align}
		where $h\in K[t,t^{-1}]$. All of them are Lie brackets.
		\item\label{witt-int} The interchangeable products on $W$ are exactly the totally compatible ones, and they are exactly the multiples of $[\cdot,\cdot]$.
	\end{enumerate}
	In particular, $\cT(W)=\cI(W)\subsetneq\cM(W)$.
\end{thrm}

\begin{proof}
	\labelcref{witt-matching} Any product \cref{witt-h} belongs to $\cM(W)$ by \cref{witt-shift}. Conversely, let $*\in\cM(W)$. By \cref{witt-homogeneous} for any $r\in\Z$ there is $\lambda_r\in K$ such that $a*_rb=\lambda_rt^r\cdot[a,b]$ for all $a,b\in W$. Since $e_0*e_1=\sum_{r\in\Z}\lambda_re_{r+1}$ is a finite linear combination of the basis elements, only a finite number of $\lambda_r$ are non-zero. Hence, \cref{witt-h} holds with $h=\sum_{r\in\Z}\lambda_rt^r$.

	Given \cref{witt-h}, multiplying \cref{M2} by $h$, we obtain $\cycsum h\cdot[a*b,c]=0$, which is the Jacobi identity for $*$.

	\labelcref{witt-int} Let $a=\sum_{n}\alpha_ne_n\in Z(W)$. Then $0=[e_0,a]=\sum_n n\alpha_ne_n$, so $a=\alpha_0e_0$. But $[a,e_1]=\alpha_0e_1$, whence $a=0$. So, $W$ is centerless, and $\cI(W)=\cT(W)\subseteq\cM(W)$ by \cref{int-is-tot}. Let $*\in\cI(W)$ be of the form \cref{witt-h} with $h=\sum_{r\in\Z}\lambda_rt^r$. Taking $a=e_{-1}$, $b=e_1$ and $c=e_0$ in \cref{I}, we have $[e_{-1},e_1]*e_0=2e_0*e_0=0$ and $[e_{-1}*e_1,e_0]=2\sum_{r}\lambda_r[e_r,e_0]=-2\sum_{r}r\lambda_re_r$. Thus, $\lambda_r=0$ for all $r\ne 0$, i.e. $*=\lambda_0[\cdot,\cdot]$.
\end{proof}

The matching products on $W$ are classified up to isomorphism in \cref{iso-witt}.

\section{Matching products up to isomorphism}\label{sec-iso}

In this section we describe the matching products on some Lie algebras up to isomorphism.

\begin{defn}
	Let $*$ and $*'$ be anti-commutative products on a Lie algebra $L$. We say that $*$ and $*'$ are \textit{isomorphic}, if there is $\phi\in\operatorname{Aut}(L)$ such that
	\begin{align}\label{iso-star}
		\phi(a*b)=\phi(a)*'\phi(b)
	\end{align}
	for all $a,b\in L$. In this case we also say that $\phi$ is an isomorphism from $*$ to $*'$.
\end{defn}

In other words, $\phi$ is an isomorphism between the vector spaces with two products $(L,[\cdot,\cdot],*)$ and $(L,[\cdot,\cdot],*')$. Clearly, if $*$ is matching, interchangeable, totally compatible or a Lie bracket, then so is any product isomorphic to $*$.

\begin{lem}\label{iso-N}
	Let $L$ be a Lie algebra and $\phi\in\operatorname{Aut}(L)$.
	\begin{enumerate}
		\item\label{iso-N-perfect} Let $L$ be perfect and $a*b=N([a,b])$, $a*'b=N'([a,b])$, where $N,N':L\to L$ are linear maps. Then $\phi$ is an isomorphism from $*$ to $*'$ if and only if $N'=\phi N\phi^{-1}$.
		\item\label{iso-lambda} If $L$ is non-abelian, then the products $\lambda[\cdot,\cdot]$ and $\lambda'[\cdot,\cdot]$, where $\lambda,\lambda'\in K$, are isomorphic if and only if $\lambda=\lambda'$.
	\end{enumerate}
\end{lem}
\begin{proof}
	\cref{iso-N-perfect} The left-hand side of \cref{iso-star} is $\phi(N([a,b]))$ and the right-hand side is $N'([\phi(a),\phi(b)])=N'(\phi([a,b]))$. Since $L=[L,L]$, they are equal for all $a,b\in L$ if and only if $\phi N=N'\phi$.

	\cref{iso-lambda} If $\phi$ is an isomorphism, then $\lambda\phi([a,b])=\lambda'[\phi(a),\phi(b)]=\lambda'\phi([a,b])$ for all $a,b\in L$, and it remains to choose $a,b$ with $[a,b]\ne 0$.
\end{proof}

In particular, if $\cI(L)=\cT(L)=K[\cdot,\cdot]\ne\0$, then the interchangeable products $\lambda[\cdot,\cdot]$ with different $\lambda\in K$ are pairwise non-isomorphic. So, below we deal only with matching products.

\subsection{The non-abelian \texorpdfstring{$2$}{2}-dimensional Lie algebra}

Let $L$ be the Lie algebra with a basis $\{e_1,e_2\}$, where $[e_1,e_2]=e_2$. By \cref{min-compatible} any anti-commutative product on $L$ is matching.

\begin{prop}\label{iso-dim-2}
	Any matching product on $L$ is isomorphic to exactly one of the following products:
	\begin{enumerate}
		\item\label{iso-dim-2-beta} $\beta[\cdot,\cdot]$, where $\beta\in K$;
		\item\label{iso-dim-2-e_1} the product given by $e_1*e_2=e_1$ (up to anti-commutativity).
	\end{enumerate}
\end{prop}
\begin{proof}
	Let $e_1*e_2=\alpha e_1+\beta e_2$, where $\alpha,\beta\in K$. If $\alpha=0$, then $*=\beta[\cdot,\cdot]$. Let $\alpha\ne 0$ and denote by $*'$ the product from \cref{iso-dim-2-e_1}. Consider the linear map $\phi:L\to L$ given by $\phi(e_1)=e_1-\beta e_2$ and $\phi(e_2)=\alpha e_2$. It is bijective and $[\phi(e_1),\phi(e_2)]=\alpha e_2=\phi([e_1,e_2])$, so $\phi\in\operatorname{Aut}(L)$. Moreover,
	\begin{align*}
		\phi(e_1*e_2)=\alpha(e_1-\beta e_2)+\beta\alpha e_2=\alpha e_1=(e_1-\beta e_2)*'(\alpha e_2)=\phi(e_1)*'\phi(e_2).
	\end{align*}
	Hence, $\phi$ is an isomorphism from $*$ to $*'$.

	The products from \cref{iso-dim-2-beta} are pairwise non-isomorphic by \cref{iso-N}\cref{iso-lambda}. They are interchangeable, while the product from \cref{iso-dim-2-e_1} is not by \cref{min-matching}. So, they are not isomorphic to it.
\end{proof}

For $\operatorname{char}K\ne 2$ this also follows from the classification of $2$-dimensional compatible Lie algebras~\cite[Theorem 4.1]{GLCL26}.

\subsection{The Lie algebra \texorpdfstring{$\slt$}{sl2}}

Until the end of the subsection $K$ is an algebraically closed field of characteristic $0$. We will need the following well-known fact, whose proof we give for the reader's convenience.

Let $V$ be a finite-dimensional vector space with a non-degenerate symmetric bilinear form $(\cdot,\cdot)$. For any linear map $P:V\to V$ denote by $P^*$ the adjoint map, i.e. $(P(u),v)=(u,P^*(v))$ for all $u,v\in V$. A linear map $\phi:V\to V$ is \textit{orthogonal} if $\phi^*\phi=\id$.

\begin{lem}\label{orthogonally-similar}
	Let $N,N':V\to V$ be self-adjoint linear maps. If $N'=PNP^{-1}$ for some invertible linear map $P:V\to V$, then $N'=\phi N\phi^{-1}$ for some orthogonal linear map $\phi:V\to V$.
\end{lem}
\begin{proof}
	We have $N'P=PN$. Taking the adjoint maps, we obtain $P^*N'=NP^*$. Let $S=P^*P$. Then
	\begin{align*}
		SN=P^*PN=P^*N'P=NP^*P=NS,
	\end{align*}
	so $S$ commutes with $N$. Moreover, $S$ is invertible and self-adjoint.

	We claim that there is a polynomial $g\in K[x]$ such that $g(S)^2=S$. Let $\prod_i(x-\mu_i)^{m_i}$ be the minimal polynomial of $S$, where $\mu_i$ are pairwise distinct. All $\mu_i$ are non-zero, because $S$ is invertible. By the Chinese remainder theorem it suffices to find for each $i$ a polynomial $g_i$ such that $g_i^2-x$ is divisible by $(x-\mu_i)^{m_i}$. Write $x=\mu_i(1+y)$, where $y=\mu_i^{-1}(x-\mu_i)$. Then we can take $g_i=\sqrt{\mu_i}\sum_{j=0}^{m_i-1}\binom{1/2}jy^j$.

	Set $Q=g(S)$. Then $Q$ is invertible, self-adjoint and commutes with $N$, because so does $S$. For $\phi=PQ^{-1}$ we have $\phi^*\phi=Q^{-1}P^*PQ^{-1}=Q^{-1}Q^2Q^{-1}=\id$ and $\phi N\phi^{-1}=PQ^{-1}NQP^{-1}=PNP^{-1}=N'$.
\end{proof}

Let $\{e,f,h\}$ be the basis of $\slt$ from \cref{sl2-lemma} and $\kappa$ the Killing form of $\slt$.

\begin{lem}\label{aut-sl2}
	The automorphisms of $\slt$ are exactly the linear maps $\phi:\slt\to\slt$ that are orthogonal with respect to $\kappa$ and satisfy $\det(\phi)=1$.
\end{lem}
\begin{proof}
	The form $T(a,b,c)=\kappa([a,b],c)$ is trilinear, and it is alternating by the invariance of $\kappa$. Since $\dim(\slt)=3$, for any linear map $\phi:\slt\to\slt$ we have
	\begin{align}\label{T-det}
		\kappa([\phi(a),\phi(b)],\phi(c))=\det(\phi)\kappa([a,b],c)
	\end{align}
	for all $a,b,c\in\slt$. If $\phi\in\operatorname{Aut}(\slt)$, then $\phi$ is orthogonal, because the Killing form is invariant under automorphisms. Hence, the left-hand side of \cref{T-det} is $\kappa(\phi([a,b]),\phi(c))=\kappa([a,b],c)$. As $T\ne 0$, we have $\det(\phi)=1$. Conversely, if $\phi$ is orthogonal and $\det(\phi)=1$, then the right-hand side of \cref{T-det} is $\kappa([a,b],c)=\kappa(\phi([a,b]),\phi(c))$. Since $\phi$ is surjective and $\kappa$ is non-degenerate, $[\phi(a),\phi(b)]=\phi([a,b])$.
\end{proof}

By \cref{simple-matching} the matching products on $\slt$ are the products $a*b=N([a,b])$, where $N$ is self-adjoint with respect to $\kappa$. Denote by $J_m(\lambda)$ the Jordan block of size $m$ with the eigenvalue $\lambda$.

\begin{thrm}\label{iso-sl2}
	Two matching products $a*b=N([a,b])$ and $a*'b=N'([a,b])$ on $\slt$ are isomorphic if and only if $N$ and $N'$ have the same Jordan normal form (up to the order of the blocks). Any matching product on $\slt$ is isomorphic to one of the following products, where $\alpha,\beta,\zeta,\lambda,\mu\in K$:
	\begin{enumerate}
		\item\label{sl2-diag} $e*f=\zeta h$, $h*e=2\alpha e+2\beta f$, $h*f=-2\beta e-2\alpha f$, in which case the Jordan normal form of $N$ is $\diag(\alpha+\beta,\alpha-\beta,\zeta)$;
		\item\label{sl2-J2} $e*f=\mu h$, $h*e=2\lambda e$, $h*f=-2e-2\lambda f$, in which case the Jordan normal form of $N$ is $J_2(\lambda)\oplus J_1(\mu)$;
		\item\label{sl2-J3} $e*f=2e+\lambda h$, $h*e=2\lambda e$, $h*f=-2\lambda f-2h$, in which case the Jordan normal form of $N$ is $J_3(\lambda)$.
	\end{enumerate}
	The products from different items are not isomorphic. Different products from \cref{sl2-J2} or from \cref{sl2-J3} are not isomorphic, and two products from \cref{sl2-diag} are isomorphic if and only if the corresponding multisets $\{\alpha+\beta,\alpha-\beta,\zeta\}$ coincide.
\end{thrm}
\begin{proof}
	If $*$ and $*'$ are isomorphic, then $N$ and $N'$ are similar by \cref{iso-N}\cref{iso-N-perfect}, so they have the same Jordan normal form. Conversely, let $N$ and $N'$ have the same Jordan normal form. Then they are similar, so by \cref{orthogonally-similar} there is $\phi:\slt\to\slt$ orthogonal with respect to $\kappa$ such that $N'=\phi N\phi^{-1}$. We have $\det(\phi)=\pm 1$. Since $-\phi$ is also orthogonal, $(-\phi)N(-\phi)^{-1}=N'$ and $\det(-\phi)=-\det(\phi)$, we may assume that $\det(\phi)=1$. Then $\phi\in\operatorname{Aut}(\slt)$ by \cref{aut-sl2}, and $*$ and $*'$ are isomorphic by \cref{iso-N}\cref{iso-N-perfect}.

	It remains to show that the products from \cref{sl2-diag,sl2-J2,sl2-J3} are matching and to find the Jordan normal forms of the corresponding maps $N$, since any $3\times 3$ matrix over $K$ is similar to one of these forms. As $N([e,f])=N(h)$, $N([h,e])=2N(e)$ and $N([h,f])=-2N(f)$, the maps $N$ are the following.
	\begin{itemize}
		\item For \cref{sl2-diag} we have $N(e)=\alpha e+\beta f$, $N(f)=\beta e+\alpha f$ and $N(h)=\zeta h$. Then $e+f$, $e-f$ and $h$ are eigenvectors of $N$ with the eigenvalues $\alpha+\beta$, $\alpha-\beta$ and $\zeta$.
		\item For \cref{sl2-J2} we have $N(e)=\lambda e$, $N(f)=e+\lambda f$ and $N(h)=\mu h$. Then $N-\lambda\,\id$ maps $f$ to $e$ and $e$ to $0$.
		\item For \cref{sl2-J3} we have $N(e)=\lambda e$, $N(f)=\lambda f+h$ and $N(h)=2e+\lambda h$. Then $N-\lambda\,\id$ maps $f$ to $h$, $h$ to $2e$ and $e$ to $0$.
	\end{itemize}
	All these maps are of the form \cref{N-sl2}, so they are self-adjoint by \cref{sl2-lemma}. The last statement is clear.
\end{proof}

\subsection{The Lie algebra with the cross product}

Let $L=K^3$ be the Lie algebra from \cref{min-matching-perfect}, i.e. $[\cdot,\cdot]$ is the usual cross product. We identify linear maps $L\to L$ with their matrices in the standard basis. Let $a\cdot b=\sum_i a_ib_i$ be the standard dot product on $L$. By \cref{min-matching-perfect} the matching products on $L$ are the products $a*b=N([a,b])$, where $N$ is symmetric.

\begin{prop}\label{iso-cross}
	Let $K$ be an arbitrary field.
	\begin{enumerate}
		\item\label{aut-cross} We have $\operatorname{Aut}(L)=\{A\in M_3(K):A^TA=I,\ \det(A)=1\}$.
		\item\label{iso-cross-SO} The matching products $a*b=N([a,b])$ and $a*'b=N'([a,b])$ are isomorphic if and only if $N'=ANA^T$ for some $A\in M_3(K)$ with $A^TA=I$ and $\det(A)=1$.
		\item\label{iso-cross-closed} If $K$ is algebraically closed of characteristic $0$, then these products are isomorphic if and only if $N$ and $N'$ have the same Jordan normal form.
		\item\label{iso-cross-R} If $K=\mathbb{R}$, then any matching product on $L$ is isomorphic to exactly one product of the form
		\begin{align*}
			e_2*e_3=\lambda_1e_1,\ e_3*e_1=\lambda_2e_2,\ e_1*e_2=\lambda_3e_3,\text{ where }\lambda_1\ge\lambda_2\ge\lambda_3.
		\end{align*}
	\end{enumerate}
\end{prop}
\begin{proof}
	\cref{aut-cross} Since $[a,b]\cdot c$ is the determinant of the matrix with the columns $a,b,c$, for any $A\in M_3(K)$ we have $[Aa,Ab]\cdot Ac=\det(A)[a,b]\cdot c$ for all $a,b,c\in L$, i.e.
	\begin{align}\label{cross-A}
		A^T[Aa,Ab]=\det(A)[a,b].
	\end{align}
	If $A^TA=I$ and $\det(A)=1$, then multiplying \cref{cross-A} by $A=(A^T)^{-1}$, we obtain $[Aa,Ab]=A[a,b]$, so $A\in\operatorname{Aut}(L)$. Conversely, if $A\in\operatorname{Aut}(L)$, then \cref{cross-A} becomes $A^TA[a,b]=\det(A)[a,b]$. As $L$ is perfect, $A^TA=\det(A)I$. Taking the determinants, we have $\det(A)^2=\det(A)^3$, whence $\det(A)=1$ and $A^TA=I$.

	\cref{iso-cross-SO} This is \cref{iso-N}\cref{iso-N-perfect} combined with \cref{aut-cross}.

	\cref{iso-cross-closed} The ``only if'' part is obvious. For the ``if'' part, by \cref{orthogonally-similar} applied to the dot product there is $A\in M_3(K)$ such that $A^TA=I$ and $N'=ANA^T$. Replacing $A$ by $-A$, if necessary, we may assume that $\det(A)=1$.

	\cref{iso-cross-R} By the spectral theorem $ANA^T=\diag(\lambda_1,\lambda_2,\lambda_3)$ for some real matrix $A$ with $A^TA=I$, where $\lambda_1\ge\lambda_2\ge\lambda_3$ are the eigenvalues of $N$. Again, we may assume that $\det(A)=1$. The numbers $\lambda_1,\lambda_2,\lambda_3$ are uniquely determined by $N$.
\end{proof}

\begin{rem}
	Over an arbitrary field the Jordan normal form is not sufficient to distinguish matching products on $L$ up to isomorphism. For example, let $K=\mathbb{Q}$ and let $N$ and $N'$ be the matrices of the orthogonal projections onto $Ke_1$ and $K(e_1+e_2)$, i.e.
	\begin{align*}
		N=\begin{pmatrix}1&0&0\\0&0&0\\0&0&0\end{pmatrix}\text{ and }
		N'=\frac 12\begin{pmatrix}1&1&0\\1&1&0\\0&0&0\end{pmatrix}.
	\end{align*}
	Both of them are similar to $\diag(1,0,0)$. Assume that $N'=ANA^T$, where $A^TA=I$. Then $N'(Ae_1)=ANe_1=Ae_1$, so $Ae_1=c(e_1+e_2)$ for some $c\in\mathbb{Q}$. But $1=e_1\cdot e_1=Ae_1\cdot Ae_1=2c^2$, a contradiction.
\end{rem}

\subsection{Semisimple Lie algebras}

Let $K$ be an algebraically closed field of characteristic $0$ and $\g=\bigoplus_{i=1}^n\g_i$ a finite-dimensional semisimple Lie algebra, where $\g_1,\dots,\g_n$ are simple ideals of $\g$. By \cref{semisimple-matching} any $*\in\cM(\g)$ is determined by its restrictions $*_i\in\cM(\g_i)$. We associate with $*$ the following data. If $\g_i\cong\slt$, then $a*_ib=N_i([a,b])$ for a unique linear map $N_i:\g_i\to\g_i$, and we denote by $J_i(*)$ the Jordan normal form of $N_i$ (up to the order of the blocks). If $\g_i\not\cong\slt$, then $*_i=\lambda_i[\cdot,\cdot]$ for a unique $\lambda_i\in K$ by \cref{simple-matching}, and we set $J_i(*)=\lambda_i$.

\begin{prop}\label{iso-semisimple}
	Two products $*,*'\in\cM(\g)$ are isomorphic if and only if there is a permutation $\sigma$ of $\{1,\dots,n\}$ such that $\g_i\cong\g_{\sigma(i)}$ and $J_i(*)=J_{\sigma(i)}(*')$ for all $i$.
\end{prop}
\begin{proof}
	Let $\phi$ be an isomorphism from $*$ to $*'$. Since $\phi$ maps simple ideals of $\g$ to simple ideals, there is a permutation $\sigma$ such that $\phi(\g_i)=\g_{\sigma(i)}$ for all $i$. In particular, $\g_i\cong\g_{\sigma(i)}$. Denote by $\phi_i:\g_i\to\g_{\sigma(i)}$ the restriction of $\phi$. It follows from \cref{iso-star} that $\phi_i(a*_ib)=\phi_i(a)*'_{\sigma(i)}\phi_i(b)$ for all $a,b\in\g_i$. As in the proof of \cref{iso-N}, this means that $N'_{\sigma(i)}=\phi_iN_i\phi_i^{-1}$, if $\g_i\cong\slt$, and $\lambda'_{\sigma(i)}=\lambda_i$ otherwise. In both of the cases $J_i(*)=J_{\sigma(i)}(*')$.

	Conversely, let $\sigma$ be as in the proposition. For each $i$ choose an isomorphism of Lie algebras $\psi_i:\g_i\to\g_{\sigma(i)}$. If $\g_i\not\cong\slt$, then set $\phi_i=\psi_i$. If $\g_i\cong\slt$, then the map $\psi_iN_i\psi_i^{-1}$ defines a matching product on $\g_{\sigma(i)}$ and has the same Jordan normal form as $N'_{\sigma(i)}$. So, by \cref{iso-sl2} there is $\theta_i\in\operatorname{Aut}(\g_{\sigma(i)})$ such that $N'_{\sigma(i)}=\theta_i\psi_iN_i\psi_i^{-1}\theta_i^{-1}$, and we set $\phi_i=\theta_i\psi_i$. Then the linear map $\phi:\g\to\g$, whose restriction to $\g_i$ is $\phi_i$ for all $i$, is an isomorphism from $*$ to $*'$, because $\g_i*\g_j=\g_i*'\g_j=[\g_i,\g_j]=\0$ for all $i\ne j$.
\end{proof}

\subsection{The Witt algebra}

Let $\operatorname{char}K=0$ and let $W$ be the Witt algebra from \cref{sec-witt}. The automorphism group of $W$ is known to be isomorphic to $\{\pm 1\}\ltimes K^*$, where $K^*=K\setminus\0$ (see~\cite{Bavula16}). We give a short proof to make the paper self-contained.

\begin{lem}\label{aut-witt}
	The automorphisms of $W$ are exactly the linear maps $\phi_{c,\varepsilon}$, where $c\in K^*$ and $\varepsilon\in\{1,-1\}$, given by
	\begin{align}\label{phi_c-eps}
		\phi_{c,\varepsilon}(e_n)=\varepsilon c^ne_{\varepsilon n}
	\end{align}
	for all $n\in\Z$.
\end{lem}
\begin{proof}
	Clearly, $\phi_{c,\varepsilon}$ is bijective. By \cref{witt} we have
	\begin{align*}
		[\phi_{c,\varepsilon}(e_m),\phi_{c,\varepsilon}(e_n)]=c^{m+n}[e_{\varepsilon m},e_{\varepsilon n}]=c^{m+n}(\varepsilon n-\varepsilon m)e_{\varepsilon(m+n)}=(n-m)\phi_{c,\varepsilon}(e_{m+n}),
	\end{align*}
	so $\phi_{c,\varepsilon}\in\operatorname{Aut}(W)$.

	Conversely, let $\phi\in\operatorname{Aut}(W)$. We say that $x\in W$ is \textit{locally finite}, if for any $y\in W$ the elements $\ad_x^k(y)$, $k\ge 0$, span a finite-dimensional space. For example, $e_0$ is locally finite, because $\ad_{e_0}(e_n)=ne_n$. We show that the locally finite elements are exactly the multiples of $e_0$. Let $x=\sum_{i=p}^q\alpha_ie_i$, where $\alpha_p\ne 0$ and $\alpha_q\ne 0$. Assume that $q>0$ and take $n>q$. Then by \cref{witt} the coefficient of $e_{n+kq}$ in $\ad_x^k(e_n)$ is
	\begin{align*}
		\alpha_q^k\prod_{j=0}^{k-1}(n+jq-q)\ne 0,
	\end{align*}
	and the coefficients of $e_i$ with $i>n+kq$ are zero. Hence, the elements $\ad_x^k(e_n)$, $k\ge 0$, are linearly independent, and $x$ is not locally finite. Similarly, $x$ is not locally finite, if $p<0$. So, if $x$ is locally finite, then $p=q=0$, i.e. $x\in Ke_0$.

	Since $\phi$ maps locally finite elements to locally finite ones, $\phi(e_0)=\varepsilon e_0$ for some $\varepsilon\in K^*$. The set of the eigenvalues of $\ad_{e_0}$ is $\Z$, so the same is true for $\ad_{\phi(e_0)}=\varepsilon\ad_{e_0}$. Hence, $\varepsilon\Z=\Z$, i.e. $\varepsilon\in\{1,-1\}$. Applying $\phi$ to $[e_0,e_n]=ne_n$, we get $[e_0,\phi(e_n)]=\varepsilon n\phi(e_n)$, so $\phi(e_n)\in Ke_{\varepsilon n}$. Write $\phi(e_n)=\varepsilon\gamma_ne_{\varepsilon n}$, where $\gamma_n\in K^*$ and $\gamma_0=1$. Then applying $\phi$ to \cref{witt}, we obtain
	\begin{align}\label{gamma-multiplicative}
		\gamma_m\gamma_n=\gamma_{m+n},\text{ if }m\ne n.
	\end{align}
	Let $c=\gamma_1$. By \cref{gamma-multiplicative} we have $\gamma_n\gamma_{-n}=\gamma_0=1$ for all $n\ne 0$. In particular, $\gamma_{-1}=c^{-1}$. Now, $\gamma_2\gamma_{-1}=\gamma_1$ gives $\gamma_2=c^2$, and $\gamma_{n+1}=\gamma_n\gamma_1$ for $n\ge 2$ gives $\gamma_n=c^n$ for all $n\ge 1$ by induction. Then $\gamma_{-n}=\gamma_n^{-1}=c^{-n}$. Thus, $\phi=\phi_{c,\varepsilon}$.
\end{proof}

By \cref{witt-main} the matching products on $W$ are the products $a*b=g\cdot[a,b]$, where $g\in K[t,t^{-1}]$.

\begin{thrm}\label{iso-witt}
	Let $g_1,g_2\in K[t,t^{-1}]$. The matching products $a*b=g_1\cdot[a,b]$ and $a*'b=g_2\cdot[a,b]$ on $W$ are isomorphic if and only if there is $c\in K^*$ such that $g_2(t)=g_1(ct)$ or $g_2(t)=g_1(ct^{-1})$.
\end{thrm}
\begin{proof}
	Let $\phi=\phi_{c,\varepsilon}$. For all $r,n\in\Z$ we have
	\begin{align*}
		\phi(t^r\cdot e_n)=\phi(e_{n+r})=\varepsilon c^{n+r}e_{\varepsilon n+\varepsilon r}=c^rt^{\varepsilon r}\cdot\phi(e_n)=(ct^\varepsilon)^r\cdot\phi(e_n).
	\end{align*}
	By linearity $\phi(g(t)\cdot x)=g(ct^\varepsilon)\cdot\phi(x)$ for all $g\in K[t,t^{-1}]$ and $x\in W$. So, for all $a,b\in W$
	\begin{align*}
		\phi(a*b)=g_1(ct^\varepsilon)\cdot\phi([a,b])\text{ and }\phi(a)*'\phi(b)=g_2(t)\cdot\phi([a,b]).
	\end{align*}
	Since $W=[W,W]$ and $\phi$ is surjective, $\phi$ is an isomorphism from $*$ to $*'$ if and only if $g_1(ct^\varepsilon)\cdot x=g_2(t)\cdot x$ for all $x\in W$, i.e. $g_2(t)=g_1(ct^\varepsilon)$. It remains to use \cref{aut-witt}.
\end{proof}

\begin{exm}
	Let $K$ be algebraically closed. Then any product $a*b=\lambda t^r\cdot[a,b]$, where $\lambda\in K^*$ and $r\in\Z\setminus\0$, is isomorphic to $t^{|r|}\cdot[\cdot,\cdot]$. Indeed, it suffices to take $c\in K$ with $c^r=\lambda^{-1}$. The products $t^r\cdot[\cdot,\cdot]$ with different $r\ge 1$ are not isomorphic, and neither are the products $\lambda[\cdot,\cdot]$ with different $\lambda\in K$.
\end{exm}

\subsection{The semidirect product of \texorpdfstring{$\slt$}{sl2} and its natural module}

Our last example is a perfect centerless Lie algebra that is not semisimple. Let $\operatorname{char}K=0$ and $L=\slt\ltimes V$, where $V=\spn_K\{p,q\}$ is the natural $\slt$-module, regarded as an abelian ideal. Thus, $L$ has a basis $\{e,f,h,p,q\}$ with the products
\begin{align*}
	&[e,f]=h,\ [h,e]=2e,\ [h,f]=-2f,\\
	&[h,p]=p,\ [h,q]=-q,\ [e,q]=p,\ [f,p]=q,
\end{align*}
where the remaining products of basis elements are zero (up to anti-commutativity). We identify $\slt$ with the Lie algebra of the linear maps $V\to V$ of trace $0$, so that $[x,v]=x(v)$ for all $x\in\slt$ and $v\in V$.

\begin{prop}\label{matching-sl2-V}
	The matching products on $L$ are exactly the products $a*b=\lambda[a,b]+T([a,b])$, where $\lambda\in K$ and $T:L\to L$ is a linear map such that $T(V)=\0$ and
	\begin{align}\label{T-sl2-V}
		T(e)=\alpha p+\beta q,\ T(f)=\gamma p+\delta q,\ T(h)=-2\delta p+2\alpha q
	\end{align}
	for some $\alpha,\beta,\gamma,\delta\in K$. In particular, $\dim(\cM(L))=5$.
\end{prop}
\begin{proof}
	By \cref{matching-semidirect} the matching products on $L$ are the products $a*b=N([a,b])$, where $N:L\to L$ satisfies \cref{N-condition}. Moreover, it was shown in the proof of \cref{matching-semidirect} that $N(V)\subseteq V$ for any such $N$. So, there are linear maps $M:V\to V$, $D:\slt\to\slt$ and $T:\slt\to V$ such that $N(v)=M(v)$ and $N(x)=D(x)+T(x)$ for all $v\in V$ and $x\in\slt$.

	Consider \cref{N-condition} for $(a,b,c)=(x,y,v)$, where $x,y\in\slt$ and $v\in V$. Since $[v,T([x,y])]=0$, it becomes
	\begin{align}\label{xMy-yMx}
		xM(y(v))-yM(x(v))=D([x,y])(v),\text{ i.e. }xMy-yMx=D([x,y])
	\end{align}
	as linear maps $V\to V$. The trace of the right-hand side is zero, and the trace of the left-hand side is $\operatorname{tr}(Myx)-\operatorname{tr}(Mxy)=-\operatorname{tr}(M[x,y])$. Since $\slt=[\slt,\slt]$, we have $\operatorname{tr}(Mz)=0$ for all $z\in\slt$. Taking $z\in\{e,f,h\}$, we see that $M=\lambda\,\id$ for some $\lambda\in K$. Then \cref{xMy-yMx} means that $D([x,y])=\lambda[x,y]$ for all $x,y\in\slt$, i.e. $D=\lambda\,\id$.

	Thus, $N=\lambda\,\id+T$, where $T$ is extended to $L$ by $T(V)=\0$. As $\lambda\,\id$ satisfies \cref{N-condition}, it remains to find out when $T$ does. If at least one of the elements $a,b,c$ belongs to $V$, then all the terms of \cref{N-condition} for $T$ are zero, because $T(V)=[V,V]=\0$ and $T(\slt)\subseteq V$. So, by \cref{alternating} it suffices to consider $(a,b,c)=(e,f,h)$. Write $T(e)=\alpha p+\beta q$, $T(f)=\gamma p+\delta q$ and $T(h)=\eta p+\theta q$. Then as in \cref{N-efh} we have
	\begin{align*}
		0=2[e,T(f)]+2[f,T(e)]+[h,T(h)]=2\delta p+2\alpha q+\eta p-\theta q,
	\end{align*}
	i.e. $\eta=-2\delta$ and $\theta=2\alpha$, which is \cref{T-sl2-V}.
\end{proof}

It turns out that the maps $T$ from \cref{matching-sl2-V} correspond to binary cubic forms. Let $\omega$ be the alternating bilinear form on $V$ with $\omega(p,q)=1$. For any $v\in V$ let $s_v:V\to V$ be the linear map given by $s_v(w)=\omega(v,w)v$ for all $w\in V$. Its trace is $\omega(v,v)=0$, so $s_v\in\slt$. Given $T$ as in \cref{matching-sl2-V}, define the function $C_T:V\to K$ by
\begin{align*}
	C_T(v)=\omega(T(s_v),v).
\end{align*}
Let $v=xp+yq$, where $x,y\in K$. Then $s_v(p)=-y(xp+yq)$ and $s_v(q)=x(xp+yq)$, i.e. $s_v=x^2e-y^2f-xyh$. Hence, by \cref{T-sl2-V}
\begin{align*}
	T(s_v)=(\alpha x^2+2\delta xy-\gamma y^2)p+(\beta x^2-2\alpha xy-\delta y^2)q,
\end{align*}
and
\begin{align}\label{cubic-form}
	C_T(v)=(\alpha x^2+2\delta xy-\gamma y^2)y-(\beta x^2-2\alpha xy-\delta y^2)x=-\beta x^3+3\alpha x^2y+3\delta xy^2-\gamma y^3.
\end{align}
So, $T\mapsto C_T$ is an isomorphism between the space of the maps $T$ from \cref{matching-sl2-V} and the space of the binary cubic forms on $V$.

\begin{lem}\label{iso-cubic}
	The matching products $a*b=\lambda[a,b]+T([a,b])$ and $a*'b=\lambda'[a,b]+T'([a,b])$ on $L$ are isomorphic if and only if $\lambda=\lambda'$ and there are an invertible linear map $g:V\to V$ and $\mu\in K^*$ such that
	\begin{align}\label{equivalent-cubics}
		C_{T'}(v)=\mu C_T(g^{-1}(v))
	\end{align}
	for all $v\in V$.
\end{lem}
\begin{proof}
	We first describe the automorphisms of $L$. For any invertible linear map $g:V\to V$ define the linear map $\phi_g:L\to L$ by $\phi_g(x)=gxg^{-1}$ for $x\in\slt$ and $\phi_g(v)=g(v)$ for $v\in V$. Since $[\phi_g(x),\phi_g(v)]=gxg^{-1}(g(v))=g(x(v))=\phi_g([x,v])$, we have $\phi_g\in\operatorname{Aut}(L)$. Now, let $\phi\in\operatorname{Aut}(L)$. As $V$ is the radical of $L$, we have $\phi(V)=V$. Let $g$ be the restriction of $\phi$ to $V$. For $x\in\slt$ write $\phi(x)=x'+\rho(x)$, where $x'\in\slt$ and $\rho(x)\in V$. Applying $\phi$ to $[x,v]=x(v)$, we have $g(x(v))=[x'+\rho(x),g(v)]=x'(g(v))$ for all $v\in V$, so $x'=gxg^{-1}$. Therefore, $\phi=\psi\phi_g$, where $\psi=\phi\phi_g^{-1}\in\operatorname{Aut}(L)$ is the identity on $V$ and $\psi(x)-x\in V$ for all $x\in\slt$.

	By \cref{iso-N}\cref{iso-N-perfect} the map $\phi$ is an isomorphism from $*$ to $*'$ if and only if $\lambda'\,\id+T'=\phi(\lambda\,\id+T)\phi^{-1}=\lambda\,\id+\phi T\phi^{-1}$. The map $\phi T\phi^{-1}$ annihilates $V$, so $\lambda'=\lambda$ and $T'=\phi T\phi^{-1}$. Observe that $\psi T''\psi^{-1}=T''$ for any $T''$ as in \cref{matching-sl2-V}. Indeed, for $x\in\slt$ we have $\psi^{-1}(x)-x\in V$, so $T''(\psi^{-1}(x))=T''(x)\in V$, and $\psi$ is the identity on $V$. Moreover, $\phi_gT\phi_g^{-1}$ is as in \cref{matching-sl2-V}, because the corresponding product is matching. Consequently, $T'=\phi T\phi^{-1}$ if and only if $T'=\phi_gT\phi_g^{-1}$. So, $*$ and $*'$ are isomorphic if and only if $\lambda=\lambda'$ and $T'=\phi_gT\phi_g^{-1}$ for some invertible $g$.

	Let us express the latter condition in terms of $C_T$ and $C_{T'}$. For all $u,w\in V$ we have $\omega(g(u),g(w))=\det(g)\omega(u,w)$. Hence, for all $v,w\in V$
	\begin{align*}
		(g^{-1}s_vg)(w)=\omega(v,g(w))g^{-1}(v)=\det(g)\omega(g^{-1}(v),w)g^{-1}(v)=\det(g)s_{g^{-1}(v)}(w),
	\end{align*}
	i.e. $\phi_g^{-1}(s_v)=\det(g)s_{g^{-1}(v)}$. So, for $T'=\phi_gT\phi_g^{-1}$ we have
	\begin{align}\label{C_T'}
		C_{T'}(v)&=\omega(g(T(\phi_g^{-1}(s_v))),v)=\det(g)\omega(T(\phi_g^{-1}(s_v)),g^{-1}(v))\notag\\
		&=\det(g)^2\omega(T(s_{g^{-1}(v)}),g^{-1}(v))=\det(g)^2C_T(g^{-1}(v)),
	\end{align}
	which is \cref{equivalent-cubics} with $\mu=\det(g)^2$. Conversely, let \cref{equivalent-cubics} hold for some $g$ and $\mu$. Take $c=\mu\det(g)^{-2}$ and $g_0=cg$. Then $\det(g_0)=c^2\det(g)$. Since $C_T$ is a cubic form, by \cref{C_T'} we have
	\begin{align*}
		C_{\phi_{g_0}T\phi_{g_0}^{-1}}(v)=c^4\det(g)^2C_T(c^{-1}g^{-1}(v))=c\det(g)^2C_T(g^{-1}(v))=\mu C_T(g^{-1}(v))=C_{T'}(v)
	\end{align*}
	for all $v\in V$, so $T'=\phi_{g_0}T\phi_{g_0}^{-1}$.
\end{proof}

\begin{thrm}\label{iso-sl2-V}
	Let $K$ be an algebraically closed field of characteristic $0$ and $L=\slt\ltimes V$ be as above. Any matching product on $L$ is isomorphic to exactly one of the form $a*b=\lambda[a,b]+a\diamond b$, where $\lambda\in K$ and $\diamond$ is one of the following four anti-commutative operations, given by their non-zero values on the basis elements (up to anti-commutativity):
	\begin{enumerate}
		\item\label{cubic-0} $a\diamond b=0$ for all $a,b\in L$;
		\item\label{cubic-x3} $h\diamond e=2q$;
		\item\label{cubic-x2y} $e\diamond f=2q$, $h\diamond e=2p$;
		\item\label{cubic-x3+y3} $h\diamond e=2q$, $h\diamond f=-2p$.
	\end{enumerate}
\end{thrm}
\begin{proof}
	In view of \cref{iso-cubic} we need to classify the binary cubic forms $C$ on $V$ up to an invertible linear change of variables and multiplication by a non-zero scalar. Since $K$ is algebraically closed, any non-zero $C$ is a product of three linear forms. Up to the equivalence, there are the following possibilities.
	\begin{itemize}
		\item All the three linear forms are proportional. Taking one of them as a new variable, we may assume that $C=x^3$.
		\item Exactly two of them are proportional. Taking two non-proportional forms as new variables, we may assume that $C=x^2y$.
		\item They are pairwise non-proportional. Any three pairwise non-proportional linear forms $l_1,l_2,l_3$ in two variables satisfy $l_3=\nu_1l_1+\nu_2l_2$ for some $\nu_1,\nu_2\in K^*$. Taking $\nu_1l_1$ and $\nu_2l_2$ as new variables, we see that $C$ is equivalent to $xy(x+y)$. In particular, all such $C$ are equivalent. One of them is $x^3+y^3$.
	\end{itemize}
	The forms from different items are not equivalent, and none of them is equivalent to $0$. By \cref{cubic-form} the forms $-x^3$, $3x^2y$ and $-(x^3+y^3)$ are $C_T$ for the maps $T$ from \cref{T-sl2-V}, where the only non-zero parameters are $\beta=1$, $\alpha=1$ and $\beta=\gamma=1$, respectively. Finally, for $a\diamond b=T([a,b])$ we have $e\diamond f=T(h)$, $h\diamond e=2T(e)$ and $h\diamond f=-2T(f)$, which gives \cref{cubic-x3,cubic-x2y,cubic-x3+y3}.
\end{proof}

\begin{rem}\label{rem-sl2-V-not-int}
	The products from \cref{iso-sl2-V} with $\diamond\ne 0$ are not interchangeable. Indeed, otherwise $\lambda\,\id+T\in\Gamma(L)$ by \cref{perfect-centerless}, so $T\in\Gamma(L)$. Then the restriction of $T$ to $\slt$ is a homomorphism of $\slt$-modules $\slt\to V$, which is zero by Schur's lemma, a contradiction.
\end{rem}

\section{Open problems}

\begin{prob}\label{prob-perfect}
	Let $L$ be a perfect centerless Lie algebra. Is it true that any matching product on $L$ is a Lie bracket?
\end{prob}

By \cref{N-product-lemma} the answer is positive, if all the matching products on $L$ are of the form $a*b=N([a,b])$. This is the case, if $H^2(L,K)=\0$ by \cref{perfect-centerless-matching}, or $L=S\ltimes V$ as in \cref{matching-semidirect}, or $\operatorname{char}K=0$ and $\dim(L)\le 10$ by \cref{min-perfect-centerless}, as well as for the Witt algebra by \cref{witt-main}, where $N(e_n)=h\cdot e_n$. It is not the case for the algebra from \cref{exm-11}, but all the matching products on it are still Lie brackets, as mentioned in \cref{dim(M(L))-and-dim-products-N([a_b])}. By \cref{min-non-Lie,exm-non-Lie-perfect} none of the assumptions that $L$ is perfect and that $L$ is centerless can be omitted.

\begin{prob}
	Let $\operatorname{char}K=p>0$. Find the smallest dimension of a perfect Lie algebra with a totally compatible structure that is not determined by an element of the centroid.
\end{prob}

\begin{prob}
	Let $\operatorname{char}K=p>0$. Describe the matching products on finite-dimensional simple Lie algebras over $K$.
\end{prob}

\section*{Acknowledgements}

This paper was written with substantial use of artificial intelligence. The author proposed the topic, the definition of $(\sigma,\tau)$-matching products and many of the questions studied in the paper, starting from his previous work on associative algebras~\cite{Khr2024,Khr2024b,Khr2025}. The first versions of some of the other definitions and results, including those on the Witt algebra and on the Lie algebra from \cref{min-matching-perfect}, together with their proofs, were obtained with Aristotle (Harmonic), which also produced formal proofs of a part of them in Lean~4. The present text was then prepared in a dialogue with Claude (Anthropic). Claude proposed and proved many of the further results, constructed examples, drafted most of the text, searched the literature and verified most of the examples and some of the formulas by computer. The author chose the directions of the research, corrected and edited parts of the text, asked for more detailed proofs where they were needed, and checked all the proofs. Gemini (Google) was used to double-check some parts of the paper. ChatGPT (OpenAI) was used to review the paper. It pointed out the relations with Hom-Lie algebras (see \cref{rem-Hom-Lie}) and with leveled matching operads (see \cref{known-notions}), and suggested the description of $\cM(L)$ in terms of $2$-cocycles in \cref{M1-cocycle}, the second part of \cref{matching-mod-center} and \cref{exm-lifting}. The calculation in \cref{dim(M(L))-and-dim-products-N([a_b])} was suggested by ChatGPT and performed independently by ChatGPT and Claude. The proofs in the present form have not been formally verified. The author takes full responsibility for the content of the paper.

This work was supported in part by a grant of access to OpenAI models through the ChatGPT for Academic Researchers program.

\bibliographystyle{acm}
\bibliography{bibl}

\end{document}